\documentclass[12pt]{amsart}
\usepackage[margin=1in]{geometry}
\usepackage{amsmath,amssymb,mathtools}
\usepackage[T1]{fontenc}
\usepackage{lmodern}
\usepackage{microtype}
\usepackage[dvipsnames]{xcolor}
\usepackage{hyperref}
\hypersetup{
  colorlinks = true,
  allcolors=blue!40!black,
  pdftitle={Classification of Complex Zero Strip Decreasing Operators Defined by Laguerre-Polya Functions},
  pdfauthor  = {David A. Cardon}
}

\theoremstyle{plain}
\newtheorem{theorem}{Theorem}[section]
\newtheorem{proposition}[theorem]{Proposition}
\newtheorem{corollary}[theorem]{Corollary}
\newtheorem{lemma}[theorem]{Lemma}
\theoremstyle{definition}
\newtheorem{definition}[theorem]{Definition}
\newtheorem{question}[theorem]{Question}
\newtheorem{example}[theorem]{Example}
\theoremstyle{remark}
\newtheorem{remark}[theorem]{Remark}
\numberwithin{equation}{section}
\newcommand{\R}{\mathbb{R}}
\newcommand{\Z}{\mathbb{Z}}
\newcommand{\C}{\mathbb{C}}
\DeclareMathOperator{\im}{Im}

\DeclareMathOperator{\re}{Re}
\newcommand{\LP}{\mathcal{LP}}
\newcommand{\LPone}{\mathcal{LP}_{1}}

\begin{document}

\title[Complex Zero Strip Decreasing Operators]{Classification of Complex
Zero Strip Decreasing Operators Defined by Laguerre-P\'olya Functions}

\author{David A. Cardon}

\address{Department of Mathematics, Brigham Young University, Provo, UT
84602}

\email{cardon@mathematics.byu.edu}



\date{December 14, 2026}

\begin{abstract}
Let $\phi$ be a function in the Laguerre-P\'olya class, and let $D$ denote
differentiation. For $r > 0$ let $\rho_{\phi,\min}(r)$ be the half-width
of the smallest strip $|\operatorname{Im} z| \leq \rho$ that contains the
zeros of all the nonzero images $\phi(D)p$ of the real polynomials $p$
whose zeros satisfy $|\operatorname{Im} z| \leq r$. The operator $\phi(D)$
is a complex zero strip decreasing operator if $\rho_{\phi,\min}(r) < r$
for every $r > 0$. Let $\kappa_{\phi}^{2}$ be the infimum of
$-(\phi'/\phi)'(x)$ over the real $x$ with $\phi(x) \neq 0$. We prove that
$\phi(D)$ is a complex zero strip decreasing operator if and only if
$\kappa_{\phi} > 0$. More precisely, if
$\phi(z) = e^{-\beta^{2}z^{2}/2}\phi_{1}(z)$, where $\beta \geq 0$ and
$\phi_{1}$ has genus at most $1$, then
$\sqrt{(r^{2} - \beta^{2} - \kappa_{\phi_{1}}^{2})_{+}} \leq \rho_{\phi,\min}(r) \leq \sqrt{(r^{2} - \beta^{2} - \kappa_{\phi_{1}}^{2}/3)_{+}}$,
where $u_{+} = \max\{u, 0\}$. The same minimal half-width is obtained when
the polynomials are replaced by the nonzero functions $f$ that are uniform
limits on compact sets of such polynomials and satisfy $\beta\gamma < 1$,
where $e^{-\gamma^{2}z^{2}/2}$ is the Gaussian factor of $f$. When
$\beta = 0$, we obtain the sharp bound
$\liminf_{R \to \infty} n(R)/R \geq 2\kappa_{\phi}/\pi$, where $n(R)$
counts the zeros of $\phi$ in $[-R, R]$ with multiplicity. We apply the
classification to the Bessel functions $J_{n}$ and construct a function of
order $3/2$ whose zeros have arbitrarily long gaps. Its operator narrows
every strip uniformly on polynomials, on all nonzero uniform limits on
compact sets of such polynomials, and on the Fourier transforms considered
by de Bruijn, although the function has no representation of the form
considered by Br\"and\'en and Chasse.
\end{abstract}

\maketitle

\tableofcontents

\section{Introduction} \label{sec:intro}

The differential operators studied in this paper have their origin in the
following example. Let $D = d/dz$ denote differentiation. For $a > 0$ let
$\cos(aD) = \tfrac{1}{2}(e^{aiD} + e^{-aiD})$ denote the operator that
takes a polynomial $p$ to the polynomial
$\frac{1}{2}\bigl(p(z + ia) + p(z - ia)\bigr)$.
P\'olya~\cite[Hilfssatz~II, p.~316]{Polya1926}, in a study of the integral
representation of the $\xi$-function, proved that if $G$ is an entire
function of genus $0$ or $1$ that is real on the real axis and has only
real zeros, and at least one zero, then $G(z + ia) + G(z - ia)$ has only
real zeros. For polynomials this says that $\cos(aD)$ preserves the
reality of the zeros of a real polynomial having only real zeros, and
P\'olya notes that the statement for polynomials is a special case of a
theorem of Biehler~\cite[p.~316]{Polya1926}. De Bruijn discovered that
these operators do more. If $r > 0$ and the zeros of a real polynomial
lie in the strip $|\im z| \leq r$, then the zeros of its image under
$\cos(aD)$ lie in the narrower strip
$|\im z| \leq \sqrt{(r^{2} - a^{2})_{+}}$~\cite[Thm.~5, pp.~201--202]{deBruijn1950},
where $u_{+} = \max\{u, 0\}$ for a real number $u$. Similarly, for
$\beta > 0$ the Gaussian operator $e^{-\beta^{2}D^{2}/2}$ maps real
polynomials with zeros in the strip $|\im z| \leq r$ to polynomials with
zeros in the narrower strip $|\im z| \leq \sqrt{(r^{2} - \beta^{2})_{+}}$
(Proposition~\ref{prop:gaussianpoly}). The amount of narrowing depends
only on the operator and not on the polynomial, and this uniformity is
what makes the operators useful. It underlies de Bruijn's bound
$\Lambda \leq 1/2$ for the constant now called the de Bruijn-Newman
constant~\cite[Thm.~13, p.~205]{deBruijn1950} (see
also~\cite[Thm.~3 and Rem.~2, p.~247]{Newman1976}), where the Riemann
hypothesis is the statement $\Lambda \leq 0$.

These examples raise the question that the present paper answers. Which
operators $\phi(D)$ narrow every strip by an amount that does not depend
on the function on which they act? The author called such operators
complex zero strip decreasing
operators~\cite[Def.~1.4, p.~408]{Cardon2015} and asked for their complete
classification~\cite[Prob.~6.1, p.~422]{Cardon2015}.

We determine which functions $\phi$ in the Laguerre-P\'olya class have the
following property. For every $r > 0$ there is a number $\rho$ with
$0 \leq \rho < r$ such that, for every real polynomial $p$ with zeros in
the strip $|\im z| \leq r$, the polynomial
$[\phi(D)p](z) = \sum_{k = 0}^{\infty}\phi^{(k)}(0)p^{(k)}(z)/k!$ is
either the zero polynomial or has zeros only in the narrower strip
$|\im z| \leq \rho$. For nonzero differential operators with constant real
coefficients, the restriction to the Laguerre-P\'olya class is no loss of
generality (Corollary~\ref{cor:realseries}).

Theorem~\ref{thm:classificationpolynomials} in
\S\ref{subsec:theorempolynomials} gives the classification and bounds for
the smallest possible $\rho$.
Theorem~\ref{thm:classificationentirefunctions} in
\S\ref{subsec:theorementirefunctions} gives the same bounds for entire
functions on the natural domain of $\phi(D)$.

\subsection{The main result for polynomials}
\label{subsec:theorempolynomials}

We begin with some definitions.

\begin{definition} \label{def:basicnotions} \leavevmode
  \begin{enumerate}
    \item[(a)] The \textit{Laguerre-P\'olya class}, denoted $\LP$, is the
      set of entire functions whose Weierstrass product representation is
      of the form
      \begin{equation} \label{eqn:weierstrass}
        \phi(z) = cz^{m}e^{\alpha z - \beta^{2}z^{2}/2}
        \prod_{k}\Bigl(1 - \frac{z}{\alpha_{k}}\Bigr)e^{z/\alpha_{k}},
      \end{equation}
      where $c, \alpha, \beta, \alpha_{k} \in \R$, $c \neq 0$,
      $\beta \geq 0$, $m$ is a nonnegative integer, the $\alpha_{k}$ are
      the nonzero zeros of $\phi$ repeated according to multiplicity, and
      $\sum_{k}\alpha_{k}^{-2} < \infty$. The product may be finite,
      infinite, or empty. By the theorem of Laguerre and
      P\'olya~\cite[Thms.~3 and~4, pp.~331--335]{Levin1980}, the class
      $\LP$ is precisely the set of nonzero entire functions obtained as
      uniform limits on compact sets of real polynomials having only real
      zeros.
    \item[(b)] The number $\beta$ in \eqref{eqn:weierstrass} is called the
      \textit{Gaussian parameter} of $\phi$.
    \item[(c)] The class $\LPone$ is the subclass of $\LP$ consisting of
      the functions with Gaussian parameter $0$. Thus $\LPone$ consists of
      the functions in $\LP$ of genus $0$ or $1$.
    \item[(d)] For $r \geq 0$, we write
      $S(r) \coloneqq \{z \in \C \colon |\im z| \leq r\}$ for the closed
      horizontal strip of half-width $r$.
    \item[(e)] For $r \geq 0$, $\mathcal{R}(r)$ is the set of polynomials
      in $\R[z]$ having zeros only in $S(r)$. The zero polynomial does not
      belong to $\mathcal{R}(r)$, and the nonzero real constants do.
    \item[(f)] For a real number $u$, we write
      $u_{+} \coloneqq \max\{u, 0\}$.
    \item[(g)] For $\phi \in \LP$ and a polynomial $p$, we define
      $\phi(D)p = \sum_{k = 0}^{\infty}\phi^{(k)}(0)p^{(k)}/k!$, which is
      a finite sum.
    \item[(h)] For $\phi \in \LP$ and $r > 0$, we write
      $\rho_{\phi,\min}(r)$ for the smallest number $\rho \geq 0$ such
      that $\phi(D)p \in \mathcal{R}(\rho) \cup \{0\}$ for every
      $p \in \mathcal{R}(r)$, where $0$ denotes the zero polynomial. We
      say that $\phi(D)$ is a \textit{complex zero strip decreasing
      operator}, or CZSDO, if $\rho_{\phi,\min}(r) < r$ for every $r > 0$.
  \end{enumerate}
\end{definition}

The Laguerre-P\'olya class contains $\cos(z)$, $\sin(z)$, $e^{z}$,
$e^{-z^{2}}$, the nonzero real polynomials having only real zeros, and the
reciprocal of the $\Gamma$-function. Riemann's $\Xi$-function belongs to
$\LP$ if and only if the Riemann hypothesis is
true~\cite[p.~329]{CsordasVarga1990}.

The smallest number in Definition~\ref{def:basicnotions}(h) exists and is
at most $r$. In fact, $\phi(D)$ maps $\mathcal{R}(r)$ into
$\mathcal{R}(r) \cup \{0\}$ by Proposition~\ref{prop:operatordomain}(b),
and $\rho_{\phi,\min}(r)$ is the supremum of the numbers $|\im z|$, where
$z$ ranges over the zeros of the nonzero polynomials $\phi(D)p$ with
$p \in \mathcal{R}(r)$, or $0$ if these polynomials have no zeros.

We determine the complex zero strip decreasing operators in terms of the
derivative of the logarithmic derivative of $\phi$. Let $\phi \in \LP$
have the representation \eqref{eqn:weierstrass}, and let $x$ be a real
number with $\phi(x) \neq 0$. By logarithmic differentiation of
\eqref{eqn:weierstrass}, the number $-(\phi'/\phi)'(x)$ is equal to the
last expression in the following equation, which is nonnegative. So we may
define a nonnegative number $\kappa_{\phi}(x)$ by
\begin{equation} \label{eqn:kappadef}
  \kappa_{\phi}(x)^{2}
  \coloneqq -\Bigl(\frac{\phi'}{\phi}\Bigr)'(x)
  = \frac{\phi'(x)^{2} - \phi(x)\phi''(x)}{\phi(x)^{2}}
  = \beta^{2} + \frac{m}{x^{2}} + \sum_{k}\frac{1}{(x - \alpha_{k})^{2}},
\end{equation}
where the term $m/x^{2}$ is omitted when $m = 0$, and an empty sum is $0$.

\begin{definition} \label{def:laguerreconstant}
  Let $\phi \in \LP$. The \textit{Laguerre constant} of $\phi$ is
  \begin{equation} \label{eqn:laguerreconstant}
    \kappa_{\phi}
    \coloneqq \inf\{\kappa_{\phi}(x) \colon x \in \R \text{ and } \phi(x) \neq 0\}.
  \end{equation}
  The symbol $\kappa_{\phi}$ without an argument always denotes this
  infimum.
\end{definition}

The main result of this paper, stated for polynomials, is the following
theorem.

\begin{theorem}[Classification for polynomials] \label{thm:classificationpolynomials}
  Let $\phi \in \LP$ have Gaussian parameter $\beta$, and write
  $\phi(z) = e^{-\beta^{2}z^{2}/2}\phi_{1}(z)$, where
  $\phi_{1} \in \LPone$. The operator $\phi(D)$ is a complex zero strip
  decreasing operator if and only if $\kappa_{\phi} > 0$. Furthermore, for
  every $r > 0$,
  \[
    \sqrt{\bigl(r^{2} - \beta^{2} - \kappa_{\phi_{1}}^{2}\bigr)_{+}}
    \leq \rho_{\phi,\min}(r)
    \leq \sqrt{\Bigl(r^{2} - \beta^{2} -
      \frac{\kappa_{\phi_{1}}^{2}}{3}\Bigr)_{+}}.
  \]
\end{theorem}

Laguerre's inequality says that $\phi'(x)^{2} - \phi(x)\phi''(x) \geq 0$
for every $\phi \in \LP$ and every real $x$
(see~\cite[Eq.~(1.6), p.~242]{CravenCsordas1989}
and~\cite[Ex.~5.6, p.~420]{Cardon2015}). The condition $\kappa_{\phi} > 0$
is a strengthened form of this inequality. By \eqref{eqn:kappadef}, the
Laguerre constant $\kappa_{\phi}$ is the largest number $a \geq 0$ such
that $\phi'(x)^{2} - \phi(x)\phi''(x) \geq a^{2}\phi(x)^{2}$ for every
real $x$, because at a zero of $\phi$ this inequality holds for every $a$.

Csordas, Smith, and Varga~\cite[p.~378]{CsordasSmithVarga1992} call the
numerator $(\phi')^{2} - \phi\phi''$ in \eqref{eqn:kappadef} the Laguerre
expression of $\phi$, and we call $\kappa_{\phi}(x)^{2}$ the
\textit{normalized Laguerre expression} of $\phi$ at $x$. It has a
geometric meaning. By \eqref{eqn:kappadef}, the number
$\kappa_{\phi}(x)^{2} - \beta^{2}$ is the sum of the reciprocals of the
squared distances from $x$ to the zeros of $\phi$, including a zero at
$0$, repeated according to multiplicity. The condition $\kappa_{\phi} > 0$
says that
$\frac{d^{2}}{dx^{2}}\log|\phi(x)| = -\kappa_{\phi}(x)^{2} \leq -\kappa_{\phi}^{2} < 0$
at every real $x$ with $\phi(x) \neq 0$, so that $\log|\phi(x)|$ is
strongly concave on every real interval that contains no zero of $\phi$.

For example, $\kappa_{\phi} = |a|$ for $\phi(z) = \cos(az + b)$ with
$a \neq 0$ (Lemma~\ref{lem:cosine}), and $\kappa_{\phi} = \beta$ for
$\phi(z) = e^{-\beta^{2}z^{2}/2}$. For a polynomial in $\LP$ and for
$\phi(z) = ce^{\alpha z}$ with $c \neq 0$ and $\alpha$ real we have
$\kappa_{\phi} = 0$ (Lemma~\ref{lem:onesided}).

In Theorem~\ref{thm:classificationpolynomials} the function $\phi_{1}$ has
the representation \eqref{eqn:weierstrass} of $\phi$ with $0$ in place of
$\beta$. Since $\phi'/\phi = -\beta^{2}z + \phi_{1}'/\phi_{1}$, formula
\eqref{eqn:kappadef} gives
$\kappa_{\phi}(x)^{2} = \beta^{2} + \kappa_{\phi_{1}}(x)^{2}$ at every
real point $x$ where $\phi$ is not zero. Taking the infimum gives
\begin{equation} \label{eqn:kappasplit}
  \kappa_{\phi}^{2} = \beta^{2} + \kappa_{\phi_{1}}^{2}.
\end{equation}
So the lower bound in the theorem is
$\sqrt{(r^{2} - \kappa_{\phi}^{2})_{+}}$, and the theorem determines the
decrease of the squared half-width up to a factor $3$ in the contribution
of $\phi_{1}$. If $\kappa_{\phi} > 0$, the upper bound is less than $r$
for every $r > 0$, and if $\kappa_{\phi} = 0$, the lower bound is $r$ for
every $r > 0$. In particular, an operator $\phi(D)$ that narrows one strip
narrows every strip. That is, if $\rho_{\phi,\min}(r) < r$ for a single
number $r > 0$, then $\phi(D)$ is a complex zero strip decreasing
operator. Theorem~\ref{thm:classificationentirefunctions} in
\S\ref{subsec:theorementirefunctions} extends
Theorem~\ref{thm:classificationpolynomials} from polynomials to a larger
domain of entire functions.

\subsection{The main result for entire functions}
\label{subsec:theorementirefunctions}

In the applications that motivate this question, the operators $\phi(D)$
act on entire functions and not only on polynomials. To state the question
precisely for entire functions, we need the classes of entire functions
whose zeros lie in a strip and the definition of the operators $\phi(D)$
on these classes.

\begin{definition} \label{def:extendedLPclass} \leavevmode
  \begin{enumerate}
    \item[(a)] For an entire function $f$ we write
      $f^{*}(z) = \overline{f(\bar{z})}$, and we say that $f$ is
      \textit{real} if $f^{*} = f$, that is, if $f$ takes real values on
      the real axis.
    \item[(b)] For $r \geq 0$, the \textit{extended Laguerre-P\'olya
      class} $\LP(r)$ is the set of real entire functions whose
      Weierstrass product representation is of the form
      \begin{equation} \label{eqn:weierstrassextended}
        f(z) = cz^{m}e^{\alpha z - \beta^{2}z^{2}/2}
        \prod_{k}\Bigl(1 - \frac{z}{\alpha_{k}}\Bigr)e^{z/\alpha_{k}},
      \end{equation}
      where $c, \alpha, \beta \in \R$, $c \neq 0$, $\beta \geq 0$, $m$ is
      a nonnegative integer, the $\alpha_{k}$ are the nonzero zeros of $f$
      repeated according to multiplicity, $\alpha_{k} \in S(r)$ for all
      $k$, and $\sum_{k}|\alpha_{k}|^{-2} < \infty$. Since $f$ is real,
      $\alpha_{k}$ is a zero of $f$ if and only if $\bar{\alpha}_{k}$ is a
      zero of $f$ of the same multiplicity. The functions in $\LP(r)$ are
      precisely the nonzero entire functions obtained as uniform limits on
      compact sets of polynomials in $\mathcal{R}(r)$. For $r = 0$ the
      representation \eqref{eqn:weierstrassextended} is the representation
      \eqref{eqn:weierstrass}, so $\LP(0) = \LP$.
  \end{enumerate}
\end{definition}

The equivalence of the two descriptions of $\LP(r)$ is the real case of a
theorem of Korevaar~\cite[Thm.~7.2, pp.~589--590]{Korevaar1951}, as
restated for horizontal strips by Br\"and\'en and
Chasse~\cite[Prop.~4.1, p.~202]{BrandenChasse2017}. De
Bruijn~\cite[\S3, p.~202]{deBruijn1950} proved that the real entire
functions with such a representation are uniform limits on compact sets of
real polynomials whose zeros lie in $S(r)$ and conjectured the converse.
Korevaar's theorem proves de Bruijn's conjecture, as observed
in~\cite[p.~590]{Korevaar1951}. For $r = 0$ the two descriptions are those
of $\LP$ in Definition~\ref{def:basicnotions}(a).

We exclude the zero function from the classes defined by the location of
zeros, and the nonzero real constants belong to all of them.

\begin{definition} \label{def:domainclasses}
  Let $r \geq 0$, and let $f \in \LP(r)$.
  \begin{enumerate}
    \item[(a)] Write the representation \eqref{eqn:weierstrassextended} of
      $f$ with $\gamma$ in place of $\beta$. The number $\gamma \geq 0$ is
      the \textit{Gaussian parameter} of $f$, and we say that $f$ has a
      \textit{Gaussian factor} when $\gamma > 0$.
    \item[(b)] We write $\LPone(r)$ for the set of functions in $\LP(r)$
      with Gaussian parameter $0$. Thus $\LPone(r)$ is the subclass of
      $\LP(r)$ consisting of the functions of genus $0$ or $1$. Note that
      $\LPone(0) = \LPone$.
    \item[(c)] For a number $\beta \geq 0$, the class $\LP^{\beta}(r)$
      consists of the functions in $\LP(r)$ whose Gaussian parameter
      $\gamma$ satisfies $\beta\gamma < 1$.
  \end{enumerate}
\end{definition}

The subscript in $\LPone$ refers to the genus of the canonical
factorization, which is at most $1$ for the functions in these classes.
This is the notation of \cite[Defs.~1.1 and~1.2, p.~407]{Cardon2015}. In
the notation $\LP^{\beta}(r)$ the superscript is always the Gaussian
parameter of the function $\phi \in \LP$ that defines the operator
$\phi(D)$ acting on the class, and $\gamma$ denotes the Gaussian parameter
of a function on which the operator acts.
In~\cite[Def.~1.4, p.~408]{Cardon2015} this class is denoted
$\LP^{\beta^{2}/2}(r)$, because the superscript there is the coefficient
of $-z^{2}$ in the exponent of the Gaussian factor of $\phi$. Since
$0 \cdot \gamma < 1$ for every $\gamma \geq 0$, we have
$\LP^{0}(r) = \LP(r)$.

\begin{definition} \label{def:operator}
  Let $\phi \in \LP$ have Gaussian parameter $\beta$. For an entire
  function $f$ we define
  \[
    \phi(D)f = \sum_{k}\frac{\phi^{(k)}(0)f^{(k)}}{k!}
  \]
  whenever the series converges uniformly on compact sets. For $r \geq 0$
  we call $\LP^{\beta}(r)$ the \textit{natural domain} of $\phi(D)$ for
  the strip $S(r)$.
\end{definition}

For $\phi(z) = \cos(az)$ with $a > 0$, Taylor's formula gives
$[\phi(D)f](z) = \frac{1}{2}\bigl(f(z + ia) + f(z - ia)\bigr)$, so
$\phi(D)$ is the operator $\cos(aD)$ considered at the beginning of the
introduction. The name natural domain is justified by a theorem of Levin
(Proposition~\ref{prop:operatordomain}(b)). For every
$f \in \LP^{\beta}(r)$ the series $\phi(D)f$ converges uniformly on
compact sets to an entire function, and $\phi(D)f \in \LP(r) \cup \{0\}$,
where $0$ denotes the zero function. For the convergence, see also Craven
and Csordas~\cite[Lem.~3.1, p.~806]{CravenCsordas1994}. Their hypothesis
on the Gaussian factors is the condition $\beta\gamma < 1$ in our
notation. The series can diverge when $\beta\gamma \geq 1$. For
$\phi(z) = e^{-\beta^{2}z^{2}/2}$ and $f(z) = e^{-\gamma^{2}z^{2}/2}$, the
value of the series $\phi(D)f$ at $z = 0$ is
$\sum_{k \geq 0}\binom{2k}{k}(\beta\gamma/2)^{2k}$, which diverges when
$\beta\gamma \geq 1$ because $\binom{2k}{k} \geq 4^{k}/(2k + 1)$. This is
the example in the remark following that
lemma~\cite[p.~806]{CravenCsordas1994}.

We can now state the question precisely for entire functions. It asks for
which functions $\phi \in \LP$ with Gaussian parameter $\beta$ the
operator $\phi(D)$ has the following property. For each $r > 0$ there is a
number $\rho$ with $0 \leq \rho < r$, independent of $f$, such that
$\phi(D)f \in \LP(\rho) \cup \{0\}$ for every $f \in \LP^{\beta}(r)$. The
following theorem is the general form of the main result. Its first
assertion, which we prove in Theorem~\ref{thm:polytesting}, shows that the
operators with this property are the complex zero strip decreasing
operators of Definition~\ref{def:basicnotions}(h). So the question of
which operators $\phi(D)$ are complex zero strip decreasing operators
concerns real polynomials, and the condition $\beta\gamma < 1$ plays no
role in the answer. The other assertions of the theorem are
Theorem~\ref{thm:classificationpolynomials}.

\begin{theorem}[Classification for entire functions] \label{thm:classificationentirefunctions}
  Let $\phi \in \LP$ have Gaussian parameter $\beta$, and write
  $\phi(z) = e^{-\beta^{2}z^{2}/2}\phi_{1}(z)$, where
  $\phi_{1} \in \LPone$. For every $r > 0$, the number
  $\rho_{\phi,\min}(r)$ is the smallest number $\rho \geq 0$ such that
  $\phi(D)f \in \LP(\rho) \cup \{0\}$ for every $f$ in the natural domain
  $\LP^{\beta}(r)$. The operator $\phi(D)$ is a complex zero strip
  decreasing operator if and only if $\kappa_{\phi} > 0$. Furthermore, for
  every $r > 0$,
  \[
    \sqrt{\bigl(r^{2} - \beta^{2} - \kappa_{\phi_{1}}^{2}\bigr)_{+}}
    \leq \rho_{\phi,\min}(r)
    \leq \sqrt{\Bigl(r^{2} - \beta^{2} -
      \frac{\kappa_{\phi_{1}}^{2}}{3}\Bigr)_{+}}.
  \]
\end{theorem}

By \eqref{eqn:kappasplit}, the lower bound is the bound
\eqref{eqn:quadraticlowerbound} given by the quadratic test of
\S\ref{subsec:quadratictest}. The Gaussian factor contributes its full
$\beta^{2}$ to both bounds, and the two bounds differ only by the factor
$3$ that divides $\kappa_{\phi_{1}}^{2}$. When $\phi \in \LPone$, we have
$\beta = 0$ and $\phi_{1} = \phi$, so the bounds become
\[
  \sqrt{(r^{2} - \kappa_{\phi}^{2})_{+}}
  \leq \rho_{\phi,\min}(r)
  \leq \sqrt{(r^{2} - \kappa_{\phi}^{2}/3)_{+}}.
\]

We can now dispense with the assumption that $\phi$ belongs to the
Laguerre-P\'olya class. For a formal power series
$\phi(z) = \sum_{k \geq 0}a_{k}z^{k}$ with real coefficients and a
polynomial $p$, let $\phi(D)p = \sum_{k \geq 0}a_{k}p^{(k)}$, which is a
finite sum. Br\"and\'en and
Chasse~\cite[Cor.~3.17, p.~200]{BrandenChasse2017} proved that if $\phi$
is not the zero series and $r \geq 0$, then $\phi(D)$ maps
$\mathcal{R}(r)$ into $\mathcal{R}(r) \cup \{0\}$ if and only if $\phi$ is
the Taylor series of a function in $\LP$. Together with
Theorem~\ref{thm:classificationpolynomials}, their theorem gives the
following corollary.

\begin{corollary} \label{cor:realseries}
  Let $\phi$ be a formal power series with real coefficients that is not
  the zero series. The following are equivalent.
  \begin{enumerate}
    \item[(a)] For every $r > 0$ there is a number $\rho$ with
      $0 \leq \rho < r$ such that
      $\phi(D)p \in \mathcal{R}(\rho) \cup \{0\}$ for every
      $p \in \mathcal{R}(r)$.
    \item[(b)] There are numbers $r > 0$ and $\rho$ with $0 \leq \rho < r$
      such that $\phi(D)p \in \mathcal{R}(\rho) \cup \{0\}$ for every
      $p \in \mathcal{R}(r)$.
    \item[(c)] The series $\phi$ is the Taylor series of a function in
      $\LP$ whose Laguerre constant is positive.
  \end{enumerate}
\end{corollary}

\begin{proof}
Statement (b) is a special case of (a). Suppose that (b) holds. Since
$\mathcal{R}(\rho) \subseteq \mathcal{R}(r)$, the operator $\phi(D)$ maps
$\mathcal{R}(r)$ into $\mathcal{R}(r) \cup \{0\}$, so $\phi$ is the Taylor
series of a function in $\LP$ by the theorem of Br\"and\'en and Chasse.
For this function we have $\rho_{\phi,\min}(r) \leq \rho < r$, and the
lower bound in Theorem~\ref{thm:classificationpolynomials} gives
$\kappa_{\phi} > 0$. So (c) holds. Finally, (c) implies (a) by
Theorem~\ref{thm:classificationpolynomials}.
\end{proof}

Thus Theorem~\ref{thm:classificationpolynomials} classifies the complex
zero strip decreasing operators among all the nonzero operators
$\sum_{k \geq 0}a_{k}D^{k}$ with real coefficients $a_{k}$.

\subsection{The Laguerre constant and the quadratic test}
\label{subsec:quadratictest}

The Laguerre constant enters the problem through the following test, which
gives the lower bound in Theorem~\ref{thm:classificationentirefunctions}.
Let $r > 0$. The polynomial $z^{2} + r^{2}$ has two zeros on the boundary
of $S(r)$. Multiplying it by $e^{tz}$ with $t$ real leaves these zeros at
$\pm ir$ and allows us to evaluate $\phi$ and its derivatives at any real
point $t$. The reason is the following identity, which we prove in
Lemma~\ref{lem:exponentialshift}. Let $\phi$ be an entire function, let
$p$ be a polynomial of degree $n$, and let $w$ be a complex number. Then
$\phi(D)[e^{wz}p(z)]$ converges uniformly on compact sets, and
\begin{equation} \label{eqn:exponentialshift}
  \phi(D)\bigl[e^{wz}p(z)\bigr]
  = e^{wz}\sum_{j = 0}^{n}\frac{\phi^{(j)}(w)}{j!}p^{(j)}(z).
\end{equation}

Now let $\phi \in \LP$. We apply \eqref{eqn:exponentialshift} with $w = t$
real and $p(z) = z^{2} + r^{2}$. Three terms remain, and
\[
  \phi(D)\bigl[e^{tz}(z^{2} + r^{2})\bigr]
  = e^{tz}\bigl(\phi(t)(z^{2} + r^{2}) + 2\phi'(t)z + \phi''(t)\bigr).
\]
Suppose that $\phi(t) \neq 0$. Completing the square and using
\eqref{eqn:kappadef}, we obtain
\begin{equation} \label{eqn:quadratictest}
  \phi(D)\bigl[e^{tz}(z^{2} + r^{2})\bigr]
  = e^{tz}\phi(t)\left[
    \left(z + \frac{\phi'(t)}{\phi(t)}\right)^{2}
    + r^{2} - \kappa_{\phi}(t)^{2}\right].
\end{equation}
The zeros of this function are real if and only if
$r \leq \kappa_{\phi}(t)$, and otherwise their imaginary parts are
$\pm\sqrt{r^{2} - \kappa_{\phi}(t)^{2}}$. We call this computation the
\textit{quadratic test}. The uniformity in the definition of a CZSDO
requires the same strip for every real $t$, and the infimum of the numbers
$\kappa_{\phi}(t)$ is $\kappa_{\phi}$. Consequently
\begin{equation} \label{eqn:quadraticlowerbound}
  \rho_{\phi,\min}(r) \geq \sqrt{(r^{2} - \kappa_{\phi}^{2})_{+}}
  \qquad \text{for every } r > 0.
\end{equation}
To see this, note that the function $e^{tz}(z^{2} + r^{2})$ is not a
polynomial unless $t = 0$, so Definition~\ref{def:basicnotions}(h) does
not apply to it directly. However, for every positive integer $N$ the
polynomial $(1 + tz/N)^{N}(z^{2} + r^{2})$ belongs to $\mathcal{R}(r)$,
because $(1 + tz/N)^{N}$ has only real zeros. So its image under $\phi(D)$
is the zero polynomial or has no zeros in the open half-plane
$\im z > \rho_{\phi,\min}(r)$. By Lemma~\ref{lem:exponentiallimit}, these
images converge uniformly on compact sets to
$\phi(D)[e^{tz}(z^{2} + r^{2})]$ as $N \to \infty$. So by Hurwitz's
theorem~\cite[Thm.~2, p.~178]{Ahlfors1979}, the limit is identically zero
or has no zeros in this half-plane. If $\kappa_{\phi}(t) < r$, then by
\eqref{eqn:quadratictest} the limit is not identically zero and has a zero
with imaginary part $\sqrt{r^{2} - \kappa_{\phi}(t)^{2}}$, so that
$\rho_{\phi,\min}(r) \geq \sqrt{r^{2} - \kappa_{\phi}(t)^{2}}$. If
$r \leq \kappa_{\phi}$, the right side of \eqref{eqn:quadraticlowerbound}
is $0$. If $r > \kappa_{\phi}$, the infimum of the numbers
$\kappa_{\phi}(t)$ with $\kappa_{\phi}(t) < r$ is $\kappa_{\phi}$, and
this gives \eqref{eqn:quadraticlowerbound}.

In particular, if $\kappa_{\phi} = 0$, then $\rho_{\phi,\min}(r) = r$ for
every $r > 0$, and $\phi(D)$ is not a CZSDO. The case $t = 0$ of the
quadratic test occurs in Example~5.6 of~\cite[p.~420]{Cardon2015}. The
test was applied to a particular canonical product, with the functions
$e^{-tz}(z^{2} + r^{2})$ and $t \to \infty$, in the remark following
Conjecture~5.4 of~\cite[pp.~16--17]{Cardon2026a}. In the present paper we
apply the test to every $\phi \in \LP$, and we prove that the resulting
necessary condition $\kappa_{\phi} > 0$ is also sufficient.

The quadratic test uses a single conjugate pair of zeros, and it does not
give the exact value of $\rho_{\phi,\min}(r)$ in general. For
$\phi_{\theta}(z) = \cos(z) + \cos(\theta)$ with $0 < \theta < \pi/2$ we
have $\kappa_{\phi_{\theta}}^{2} = 1/(1 + \cos(\theta)) > 1/2$, but the
largest number $\delta^{2}$ such that
$\rho_{\phi_{\theta},\min}(r) \leq \sqrt{(r^{2} - \delta^{2})_{+}}$ for
every $r > 0$ is $1/2$ (Example~\ref{ex:cosplusconstant}). The reason is
that the polynomials $(z^{2} + r^{2})^{n}$, in which one conjugate pair is
repeated, give a larger lower bound for $\rho_{\phi_{\theta},\min}(r)$
than the quadratic test does. So the lower bound in
Theorem~\ref{thm:classificationentirefunctions} is not attained in
general. We do not know the best constant that can replace $1/3$ in the
upper bound. It lies between $1/3$ and $1/2$
(Question~\ref{que:universal}).

\subsection{Outline of the proof} \label{subsec:outline}

The upper bound in Theorem~\ref{thm:classificationentirefunctions} is not
a routine consequence of the quadratic test, because the degree of the
polynomial on which $\phi(D)$ acts is arbitrary and $\phi$ is not a
polynomial. Two natural approaches fail. The first is to approximate
$\phi$ by the partial products of \eqref{eqn:weierstrass}. When
$\beta = 0$, a partial product is a polynomial times a real exponential,
so its Laguerre constant is $0$, and the approximation discards exactly
the hypothesis that we need. The second is to write
$\phi(z) = h(z)e^{i\lambda z} + h^{*}(z)e^{-i\lambda z}$ as in the theorem
of Br\"and\'en and Chasse (Proposition~\ref{prop:bcrepresentation}). Such
a representation forces the zeros of $\phi$ to have bounded gaps
(Lemma~\ref{lem:gapbound}), whereas Example~\ref{ex:longgaps} has
$\kappa_{\phi} > 0$ and arbitrarily long gaps between its zeros. So we
must keep the canonical product of $\phi$ whole. The proof has the
following four parts.

\begin{enumerate}
  \item[(a)] The main step is Theorem~\ref{thm:thinstripreality}. If
    $\phi \in \LPone$ satisfies $\kappa_{\phi} > 0$ and all zeros of the
    real polynomial $p$ lie in the strip $S(\kappa_{\phi}/\sqrt{3})$, then
    $\phi(D)p$ has only real zeros or vanishes identically.
    Theorem~\ref{thm:classificationentirefunctions} follows from this
    statement by three extensions, which are carried out in
    \S\ref{sec:mainproofandmu}. The cosine operators of P\'olya and de
    Bruijn extend it from one thin strip to every strip
    (Theorem~\ref{thm:everystrip}), the Gaussian operator extends it from
    $\LPone$ to $\LP$ (Proposition~\ref{prop:gaussianpoly}), and an
    approximation argument extends it from polynomials to the natural
    domain $\LP^{\beta}(r)$ (Theorem~\ref{thm:polytesting}).
  \item[(b)] To prove Theorem~\ref{thm:thinstripreality} we exchange the
    roles of $\phi$ and $p$. A real polynomial $q$ defines the
    differential operator $q(D)$, which we apply to $\phi$. By the duality
    identity of \S\ref{subsec:duality} and a continuity argument
    (Lemma~\ref{lem:stripduality}), Theorem~\ref{thm:thinstripreality}
    follows once we know that $q(D)\phi$ is not identically zero and has
    only real zeros for every nonzero real polynomial $q$ whose zeros lie
    in the strip $S(\kappa_{\phi}/\sqrt{3})$.
  \item[(c)] The operator $q(D)$ is a product of a nonzero real constant,
    of linear factors, one for each real zero of $q$, and of quadratic
    factors $(D - u)^{2} + s^{2}$, one for each pair $u \pm is$ of
    conjugate zeros of $q$. We apply these factors to $\phi$ one at a
    time, and we follow the Laguerre constant through the proof. If no
    factor decreases the Laguerre constant, then every factor is applied
    to a function in $\LPone$ whose Laguerre constant is at least
    $\kappa_{\phi}$, and the factors can be applied in turn.
  \item[(d)] A linear factor never decreases the Laguerre constant
    (Theorem~\ref{thm:laguerreineq}). A quadratic factor with
    $s < \kappa_{\phi}$ keeps the zeros real and leaves a Laguerre
    constant of at least $\kappa_{\phi}/\sqrt{3}$
    (Theorem~\ref{thm:quadraticbound}(a)). The constant $1/3$ comes from
    the inequality between the arithmetic and geometric means
    (Corollary~\ref{cor:nearestzero}). Since the degree of $q$ is
    arbitrary, we cannot allow such a loss at every quadratic factor. Read
    through duality, the quadratic test gives a criterion for the Laguerre
    constant (Lemma~\ref{lem:quadraticcriterion}). A function
    $\psi \in \LPone$ satisfies $\kappa_{\psi} \geq K$ if and only if
    every quadratic factor $(D - u)^{2} + s^{2}$ with $0 \leq s < K$ takes
    $\psi$ to a function in $\LP$. We use this criterion to show that a
    quadratic factor with $s \leq \kappa_{\phi}/\sqrt{3}$ does not
    decrease the Laguerre constant at all
    (Theorem~\ref{thm:quadraticbound}(b)). To test the image of $\phi$
    under a factor with $s < \kappa_{\phi}/\sqrt{3}$ against a second
    quadratic factor with $s_{1} < \kappa_{\phi}$, we apply the second
    factor first. It leaves a Laguerre constant of at least
    $\kappa_{\phi}/\sqrt{3}$, which is enough to apply the factor with
    $s < \kappa_{\phi}/\sqrt{3}$. The case $s = \kappa_{\phi}/\sqrt{3}$
    then follows by continuity. So the factor $3$ is lost only once, and
    the constant $1/3$ in Theorem~\ref{thm:classificationentirefunctions}
    does not depend on the degree of the polynomial.
\end{enumerate}

Of the results of \S\ref{sec:thinstripreality}, the proof of
Theorem~\ref{thm:classificationentirefunctions} in
\S\ref{sec:mainproofandmu} uses only Theorem~\ref{thm:thinstripreality}.
The proof does not use the theorem of Br\"and\'en and Chasse.

\subsection{Earlier results} \label{subsec:earlier}

De Bruijn's bound $\Lambda \leq 1/2$ for the de Bruijn-Newman constant,
which was mentioned at the beginning of the introduction, has been
improved several times, and Platt and
Trudgian~\cite[Cor.~2]{PlattTrudgian2021} lowered it to
$\Lambda \leq 0.2$.

Two parts of the classification were known. The
author~\cite[Thms.~1.5 and~1.6, p.~408]{Cardon2015} proved that
$\beta > 0$ implies the CZSDO property and that a function in $\LPone$ of
order less than $1$, or of order $1$ and minimal type, cannot define a
CZSDO. By \eqref{eqn:kappadef}, the first conclusion is contained in
Theorem~\ref{thm:classificationentirefunctions}. For the second, let
$\beta = 0$ and let $n(R)$ count the zeros of $\phi$ in $[-R, R]$ with
multiplicity. We prove in Theorem~\ref{thm:density} that
\[
  \liminf_{R \to \infty}\frac{n(R)}{R}
  \geq \frac{2}{\pi}\,\kappa_{\phi},
\]
with equality for $\phi(z) = \sin(az)$, $a > 0$. Thus a positive Laguerre
constant forces positive lower density of the zeros, which excludes both
growth conditions (Corollary~\ref{cor:slowgrowth}).

Craven and Csordas~\cite[Prob.~4.8(2), p.~819]{CravenCsordas1994} viewed
de Bruijn's theorem for $\cos(aD)$~\cite[Thm.~8, p.~203]{deBruijn1950} as
an analog of Jensen's theorem on the location of the nonreal zeros of the
derivative of a polynomial. They asked whether a similar result holds for
$\phi(aD)$ when $\phi$ is a more general function in $\LP$. They later
asked the same question for an arbitrary function in $\LP$ other than one
of the form $ce^{bz}$~\cite[Prob.~3.29, p.~152]{CravenCsordas2004}. The
same question, with $\phi$ a more general transcendental entire function,
is Problem~32 in the summary of the 2007 workshop of the American
Institute of Mathematics on P\'olya-Schur-Lax problems, which was
organized by Borcea, Br\"{a}nd\'{e}n, Csordas, and
Vinnikov~\cite[Prob.~32, pp.~13--14]{BBCV2007}.

For uniform narrowing of horizontal strips, the answer to the question of
Craven and Csordas follows from
Theorems~\ref{thm:classificationpolynomials}
and~\ref{thm:classificationentirefunctions}, together with
Corollary~\ref{cor:conjecture}. Let $\phi \in \LP$ and $a > 0$. Then
$\phi(aD)$ narrows every strip uniformly if and only if
$\kappa_{\phi} > 0$. In this case, for every $r > 0$ and every
$f \in \LPone(r)$, the function $\phi(aD)f$ vanishes identically or has
all its zeros in
\[
  S\left(\sqrt{\Bigl(r^{2} -
    \Bigl(\beta^{2} + \frac{\kappa_{\phi_{1}}^{2}}{3}\Bigr)a^{2}
    \Bigr)_{+}}\,\right),
\]
where $\beta$ and $\phi_{1}$ are as in
Theorem~\ref{thm:classificationentirefunctions}. The real entire functions
of order less than $2$ with zeros in $S(r)$ considered by Craven and
Csordas belong to $\LPone(r)$, since they have genus at most
$1$~\cite[Thm.~13, p.~24]{Levin1980}. Conversely, if $\kappa_{\phi} = 0$,
then $\phi(az)$ has Laguerre constant $0$ by
Lemma~\ref{lem:symmetries}(b). Thus, for every $r > 0$, the lower bound in
Theorem~\ref{thm:classificationpolynomials} shows that no smaller strip
suffices even for the polynomials in $\mathcal{R}(r)$.

Borcea and Br\"and\'en~\cite[Thm.~5, p.~472]{BorceaBranden2009}
characterized the linear operators on real polynomials that preserve the
property of having only real zeros, and they listed the corresponding
problem for a strip as open~\cite[p.~489]{BorceaBranden2009}. Br\"and\'en
and Chasse~\cite[Thms.~1.2 and~4.3]{BrandenChasse2017} characterized the
linear operators that preserve certain spaces of entire functions whose
zeros lie in a closed strip. They also asked which linear operators move
the zeros of a real entire function closer to the real
axis~\cite[p.~177]{BrandenChasse2017}. The operators $\phi(D)$ that
preserve a strip have long been known.
P\'olya~\cite[pp.~413--414]{Polya1926b} announced that, for a power series
$\phi$ and a horizontal strip, the operator $\phi(D)$ takes every
polynomial with zeros in the strip to a polynomial with zeros in the strip
if and only if $\phi$ is a polynomial with only real zeros or an entire
function that is a limit of such polynomials.
Benz~\cite[Satz~4, pp.~264--266]{Benz1934} proved this theorem. In this
statement $\phi$ is not the zero series, and the zero polynomial is
allowed as an image. Theorem~\ref{thm:classificationentirefunctions} gives
the additional condition for uniform narrowing, namely $\kappa_{\phi} > 0$
(Corollary~\ref{cor:realseries}). Br\"and\'en and Chasse also proved that
$\phi(D)$ takes $\mathcal{R}(r)$ into
$\mathcal{R}\bigl(\sqrt{(r^{2} - \lambda^{2})_{+}}\,\bigr) \cup \{0\}$
when $\phi(z) = h(z)e^{i\lambda z} + h^{*}(z)e^{-i\lambda z}$, where
$\lambda > 0$ and $h$ is a uniform limit on compact sets of polynomials
whose zeros lie in the closed upper half-plane
(Proposition~\ref{prop:bcrepresentation}).

The author~\cite[Thm.~1.3]{Cardon2026b} proved that a function in $\LP$
has such a representation for some $\lambda > 0$ if and only if its zeros
have bounded gaps, that is, if and only if every closed real interval of
some fixed length $L > 0$ contains a zero. In this case one can take
$\lambda = \pi/(2L)$. We compare the resulting strip bound
of~\cite[Cor.~1.6]{Cardon2026b} with Theorem~\ref{thm:boundedgaps} in
Remark~\ref{rem:dmax}.

Example~\ref{ex:longgaps} shows how multiplicities allow $\phi(D)$ to
narrow strips even when the zeros of $\phi$ have arbitrarily long gaps.
Br\"and\'en and Chasse~\cite[item~(3), p.~211]{BrandenChasse2017} asked
whether uniform narrowing forces the representation of
Proposition~\ref{prop:bcrepresentation} when $\phi$ has order less than
$2$. Theorem~\ref{thm:bcquestion} and Corollary~\ref{cor:bcquestion} give
a negative answer on polynomials, on the classes $\LP(r)$, and on the
Fourier transforms considered by de Bruijn. The question for the kernel
class specified by Br\"and\'en and Chasse is separate (see the discussion
after Corollary~\ref{cor:bcquestion}). The proofs of the classification
theorem and of this counterexample are independent of the results
of~\cite{Cardon2026b}. For operators that narrow sectors,
see~\cite{CardonForgacs2018}.

After the preliminaries in \S\ref{sec:prelim}, we prove
Theorem~\ref{thm:thinstripreality} in \S\ref{sec:thinstripreality} and use
it in \S\ref{sec:mainproofandmu} to prove
Theorem~\ref{thm:classificationentirefunctions}. There we introduce the
constant $\mu_{\phi}$ that measures the narrowing uniformly in $r$. In
\S\ref{sec:kappaandzeros} we relate $\kappa_{\phi}$ to the zeros of $\phi$
and apply the classification to the Bessel functions. In
\S\ref{sec:narrowing} we prove Conjecture~5.7 of~\cite[p.~421]{Cardon2015}
in the form stated in~\cite[Conj.~5.7]{Cardon2026a}. We also show that
$\mu_{\phi}$ can be strictly smaller than $\kappa_{\phi}$, pose two
questions, and find $\mu_{\phi}$ for products of cosines $\cos(a_{k}z)$.

\section{Preliminaries} \label{sec:prelim}

\subsection{Consequences of the product representation}
\label{subsec:representations}

Let $r \geq 0$, and let $\phi \in \LP(r)$. The product in
\eqref{eqn:weierstrassextended} is determined by the zeros of $\phi$, so
the numbers $c$, $\alpha$, and $\beta$ are determined by $\phi$. In
particular, the Gaussian parameter of a function in $\LP(r)$ is well
defined. We use the following immediate consequences of
Definition~\ref{def:extendedLPclass}. The classes $\LP$ and $\LP(r)$ are
closed under multiplication, and a uniform limit on compact sets of
functions in $\LP(r) \cup \{0\}$ is identically zero or belongs to
$\LP(r)$. A polynomial belongs to $\LP(r)$ if and only if it belongs to
$\mathcal{R}(r)$. Multiplication by $e^{az}$ with $a$ real preserves
$\LP(r)$ and the Gaussian parameter. If $f \in \LP(r)$ and $\rho \geq 0$,
then $f \in \LP(\rho)$ if and only if every zero of $f$ lies in $S(\rho)$.
The zeros of a function in $\LP(r)$ are real or occur in complex conjugate
pairs, because the function is real.

The class $\LPone$ is not closed under uniform limits on compact sets. For
example, the polynomials $(1 - z^{2}/n)^{n}$ belong to $\LPone$, and they
converge to $e^{-z^{2}}$. In \S\ref{sec:thinstripreality} we apply
differential operators $p(D)$ to a function $\phi \in \LPone$, and we need
to know that the resulting functions remain in $\LPone$ when their zeros
are real. In other words, the operator $p(D)$ must not introduce a
Gaussian factor. The polynomial $p$ may have nonreal zeros, as
$z^{2} + s^{2}$ with $s > 0$ does, so Levin's theorem on the operators
$\phi(D)$ (Proposition~\ref{prop:operatordomain}) does not apply to
$p(D)$. The following lemma shows that $p(D)$ does not introduce a
Gaussian factor. We apply it to the polynomials $z - a$ with $a$ real and
$z^{2} + s^{2}$ with $s \geq 0$. For an entire function $f$ we write
$M_{f}(R) = \max_{|z| = R}|f(z)|$.

\begin{lemma} \label{lem:genus}
  Let $\phi \in \LPone$, let $p$ be a real polynomial, and let
  $\psi = p(D)\phi$. If $\psi$ is not identically zero, then
  $\log M_{\psi}(R) = o(R^{2})$ as $R \to \infty$. If, in addition, $\psi$
  has only real zeros, then $\psi \in \LPone$.
\end{lemma}

\begin{proof}
Write $p(z) = \sum_{j = 0}^{n}a_{j}z^{j}$, so that
$\psi = \sum_{j = 0}^{n}a_{j}\phi^{(j)}$. The function $\psi$ is real
because $p$ and $\phi$ are real. Let $R > 0$, and let $z$ be a complex
number with $|z| = R$. Every point of the circle of radius $1$ about $z$
has absolute value at most $R + 1$, so the absolute value of $\phi$ on
this circle is at most $M_{\phi}(R + 1)$ by the maximum principle.
Cauchy's estimate~\cite[Eq.~(25), p.~122]{Ahlfors1979} on this circle
therefore gives $|\phi^{(j)}(z)| \leq j!\,M_{\phi}(R + 1)$ for every
$j \geq 0$, and
\[
  M_{\psi}(R) \leq \Bigl(\sum_{j = 0}^{n}j!\,|a_{j}|\Bigr)M_{\phi}(R + 1).
\]
Since $\phi$ has genus at most $1$, its canonical product gives
$\log M_{\phi}(R) = o(R^{2})$ as
$R \to \infty$~\cite[Chap.~I, \S4, Lem.~3 and the proof of Thm.~4, pp.~11--13]{Levin1980}.
It follows that $\log M_{\psi}(R) = o(R^{2})$ as $R \to \infty$ whenever
$\psi$ is not identically zero.

Suppose now that $\psi$ is not identically zero and has only real zeros.
Let $m$ be the multiplicity of the zero of $\psi$ at $0$, with $m = 0$ if
$\psi(0) \neq 0$, and let the $\alpha_{k}$ be the nonzero zeros of $\psi$,
repeated according to multiplicity. By the bound just proved, $\psi$ has
order at most $2$. If $\psi$ has order less than $2$, Hadamard's theorem
gives genus at most $1$~\cite[Thm.~13, p.~24]{Levin1980}.

Suppose that $\psi$ has order $2$. Then it has minimal type. If the
canonical product of $\psi$ had genus $2$, the series
$\sum_{k}|\alpha_{k}|^{-2}$ would diverge. Since all the $\alpha_{k}$ are
real, we would have
\[
  \lim_{R \to \infty}\sum_{|\alpha_{k}| < R}\frac{1}{\alpha_{k}^{2}}
  = \infty.
\]
By Lindel\"of's theorem~\cite[Thm.~15(a), pp.~28--30]{Levin1980}, the
function $\psi$ would then have maximal type. Thus the canonical product
has genus at most $1$. In this case the proof of part~(b) of the same
theorem~\cite[Thm.~15, p.~30]{Levin1980} gives the type of $\psi$ as the
absolute value of the coefficient of $z^{2}$ in the polynomial in the
exponent of its Hadamard factorization. Since $\psi$ has minimal type,
this coefficient vanishes.

Hence $\psi$ has genus at most $1$ in both cases. In particular,
$\sum_{k}|\alpha_{k}|^{-2} < \infty$. If the canonical product has genus
$0$, the series $\sum_{k}1/\alpha_{k}$ converges absolutely, and we may
insert the factors $e^{z/\alpha_{k}}$ by changing the coefficient of $z$
in the exponent. So we may write
\[
  \psi(z) = c z^{m} e^{\alpha z}
  \prod_{k}\Bigl(1 - \frac{z}{\alpha_{k}}\Bigr)e^{z/\alpha_{k}}.
\]
The numbers $c \neq 0$ and $\alpha$ are real because $\psi$ and the
product are real. This is a representation \eqref{eqn:weierstrass} with
$\beta = 0$, so $\psi \in \LPone$. This proves the lemma.
\end{proof}

\subsection{The operators \texorpdfstring{$\phi(D)$}{phi(D)}}
\label{subsec:operators}

The following proposition shows that the operator $\phi(D)$ of
Definition~\ref{def:operator} is defined on its natural domain and that it
does not move zeros out of the strip. Part (a) concerns the class $P^{*}$
of Levin, which consists of the uniform limits on compact sets of
polynomials without zeros in the open lower half-plane. In particular, the
zero function belongs to $P^{*}$. For the equivalent description of the
nonzero functions of $P^{*}$ by a Weierstrass product, see
Levin~\cite[Thm.~4, pp.~334--335]{Levin1980} and the theorem of
Kre\u{\i}n~\cite[Thm.~6, p.~318]{Levin1980}. We use $P^{*}$ in
\S\ref{subsec:bcrepresentation}.

\begin{proposition}[Levin] \label{prop:operatordomain}
  Let $\phi \in \LP$ have Gaussian parameter $\beta$.
  \begin{enumerate}
    \item[(a)] If $f \in P^{*}$ has genus at most $1$, then the series
      $\phi(D)f = \sum_{k}\phi^{(k)}(0)f^{(k)}/k!$ converges uniformly on
      compact sets, and its sum belongs to $P^{*}$. So $\phi(D)f$ is
      identically zero or has no zeros in the open lower half-plane.
    \item[(b)] Let $r \geq 0$, and let $f \in \LP^{\beta}(r)$. Then the
      series $\phi(D)f = \sum_{k}\phi^{(k)}(0)f^{(k)}/k!$ converges
      uniformly on compact sets, and $\phi(D)f \in \LP(r) \cup \{0\}$.
  \end{enumerate}
\end{proposition}

Part (a) is a case of a theorem of
Levin~\cite[Thm.~8, pp.~360--361]{Levin1980}. In Levin's theorem the
function that defines the operator may be any function in $P^{*}$, and the
coefficients of the operator are the complex conjugates of its Taylor
coefficients. For the real function $\phi$ the conjugation has no effect.
In Levin's statement the words genus one mean genus at most $1$, as in the
definition of the class $P^{*}$~\cite[p.~334]{Levin1980}. Levin's theorem
also allows the function on which the operator acts to have a Gaussian
factor $e^{-\gamma^{2}z^{2}/2}$ with $\beta\gamma < 1$, and part (b)
follows directly from it, as we now show. The author stated part (b)
in~\cite[Lem.~1.3, p.~407]{Cardon2015}.

\begin{proof}[Proof of Proposition~\ref{prop:operatordomain}(b)]
Let $f \in \LP^{\beta}(r)$ have Gaussian parameter $\gamma$. A translate
of an entire function of genus at most $1$ has genus at most $1$. By
\eqref{eqn:weierstrassextended}, $f(z) = e^{-\gamma^{2}z^{2}/2}f_{1}(z)$
with $f_{1}$ of genus at most $1$, so
\[
  f(z - ir)
  = e^{-\gamma^{2}z^{2}/2}e^{i\gamma^{2}rz + \gamma^{2}r^{2}/2}f_{1}(z - ir)
\]
is the product of $e^{-\gamma^{2}z^{2}/2}$ and a function of genus at most
$1$. The function $f(z - ir)$ is a uniform limit on compact sets of
polynomials whose zeros lie in the closed upper half-plane, so it belongs
to $P^{*}$. By Levin's theorem, the series $\phi(D)[f(z - ir)]$ converges
uniformly on compact sets, and its sum belongs to $P^{*}$. Since $\phi(D)$
commutes with translation, the series $\phi(D)f$ converges uniformly on
compact sets to a real entire function $g$ such that $g(z - ir)$ belongs
to $P^{*}$. Suppose that $g$ is not identically zero. Then $g$ has no
zeros in the open half-plane $\im z < -r$, and its zeros lie in $S(r)$
because $g$ is real. Every nonzero function in $P^{*}$ is the product of a factor
$e^{-\delta^{2}z^{2}/2}$ with $\delta \geq 0$ and an entire function of
genus at most $1$~\cite[p.~334]{Levin1980}. Translating back, we find that
$g(z)$ is the product of $e^{-\delta^{2}z^{2}/2}$ and an entire function
of genus at most $1$. So $g$ has a representation
\eqref{eqn:weierstrassextended} with Gaussian parameter $\delta$. Its
constants $c$ and $\alpha$ are real because $g$ and its canonical product
are real. Hence $g \in \LP(r)$. This proves part (b).
\end{proof}

On a polynomial $p$ the series $\phi(D)p$ is a finite sum, and no question
of convergence arises. In particular, if $\phi$ and $\psi$ are entire
functions, then
\begin{equation} \label{eqn:operatorproduct}
  (\phi\psi)(D)p = \psi(D)\bigl[\phi(D)p\bigr],
\end{equation}
because both sides are the finite sum of the terms
$a_{k}b_{j}p^{(j + k)}$, where $\phi(w) = \sum_{k}a_{k}w^{k}$ and
$\psi(w) = \sum_{j}b_{j}w^{j}$.

The following lemma is the identity \eqref{eqn:exponentialshift}, which we
used for the quadratic test in \S\ref{subsec:quadratictest}.

\begin{lemma} \label{lem:exponentialshift}
  Let $\phi$ be an entire function, let $p$ be a polynomial of degree $n$,
  and let $w$ be a complex number. Then the series $\phi(D)[e^{wz}p(z)]$
  converges uniformly on compact sets, and
  \[
    \phi(D)\bigl[e^{wz}p(z)\bigr]
    = e^{wz}\sum_{j = 0}^{n}\frac{\phi^{(j)}(w)}{j!}p^{(j)}(z).
  \]
\end{lemma}

\begin{proof}
Since $D[e^{wz}p(z)] = e^{wz}(w + D)p(z)$, the binomial theorem gives
\[
  D^{k}\bigl[e^{wz}p(z)\bigr] = e^{wz}(w + D)^{k}p(z)
  = e^{wz}\sum_{j = 0}^{\min\{k, n\}}\binom{k}{j}w^{k - j}p^{(j)}(z)
\]
for every $k \geq 0$. We multiply by $\phi^{(k)}(0)/k!$ and sum over $k$.
Since $\binom{k}{j}/k! = 1/(j!\,(k - j)!)$, the coefficient of
$e^{wz}p^{(j)}(z)/j!$ in the result is the series
\[
  \sum_{k \geq j}\frac{\phi^{(k)}(0)}{(k - j)!}w^{k - j},
\]
which is the Taylor series of $\phi^{(j)}$ about the origin, evaluated at
$w$, and so converges to $\phi^{(j)}(w)$. There are only $n + 1$ of these
series, and each function $e^{wz}p^{(j)}(z)$ is bounded on every compact
set. So the series $\phi(D)[e^{wz}p(z)]$ converges uniformly on compact
sets, and its sum is the right side of \eqref{eqn:exponentialshift}.
\end{proof}

In \S\ref{subsec:quadratictest} and in the proof of
Theorem~\ref{thm:polytesting} we pass from polynomials to the functions
$e^{tz}p(z)$ with $t$ real. The following lemma allows this.

\begin{lemma} \label{lem:exponentiallimit}
  Let $\phi$ be an entire function, let $p$ be a polynomial, and let $w$
  be a complex number. Then, as $N \to \infty$, the polynomials
  $\phi(D)\bigl[(1 + wz/N)^{N}p(z)\bigr]$ converge uniformly on compact
  sets to $\phi(D)[e^{wz}p(z)]$.
\end{lemma}

\begin{proof}
Let $n$ be the degree of $p$, and let $N$ be a positive integer. We expand
$D^{k}\bigl[(1 + wz/N)^{N}p(z)\bigr]$ by Leibniz's rule, multiply by
$\phi^{(k)}(0)/k!$, and sum over $k$, as in the proof of
Lemma~\ref{lem:exponentialshift}. Since the derivatives of
$(1 + wz/N)^{N}$ of order greater than $N$ vanish, we obtain
\[
  \phi(D)\bigl[(1 + wz/N)^{N}p(z)\bigr]
  = \sum_{j = 0}^{n}\frac{p^{(j)}(z)}{j!}
  \sum_{i = 0}^{N}\frac{\phi^{(i + j)}(0)}{i!}\,
  D^{i}\bigl[(1 + wz/N)^{N}\bigr],
\]
and for $0 \leq i \leq N$ we have
\[
  D^{i}\bigl[(1 + wz/N)^{N}\bigr]
  = \frac{N!}{(N - i)!\,N^{i}}\,w^{i}(1 + wz/N)^{N - i}.
\]
Let $R > 0$. As $N \to \infty$, the term of the inner sum with index $i$
tends to $\phi^{(i + j)}(0)w^{i}e^{wz}/i!$, uniformly for $|z| \leq R$.
For $|z| \leq R$ its absolute value is at most
$|\phi^{(i + j)}(0)||w|^{i}e^{|w|R}/i!$, because $N! \leq (N - i)!\,N^{i}$
and $|1 + wz/N|^{N - i} \leq (1 + |w|R/N)^{N} \leq e^{|w|R}$. These bounds
do not depend on $N$, and their sum over $i$ is finite, because
$\sum_{i}\phi^{(i + j)}(0)w^{i}/i!$ is the Taylor series of $\phi^{(j)}$
about the origin, evaluated at $w$, which converges absolutely. Hence, by
dominated convergence, the inner sum converges to $e^{wz}\phi^{(j)}(w)$,
uniformly for $|z| \leq R$. So the polynomials
$\phi(D)\bigl[(1 + wz/N)^{N}p(z)\bigr]$ converge uniformly on compact sets
to $e^{wz}\sum_{j = 0}^{n}\phi^{(j)}(w)p^{(j)}(z)/j!$, which is
$\phi(D)[e^{wz}p(z)]$ by Lemma~\ref{lem:exponentialshift}.
\end{proof}

\subsection{The Laguerre constant} \label{subsec:laguerreconstant}

For $\phi$ and $\psi$ in $\LP$, logarithmic differentiation gives
\begin{equation} \label{eqn:productkappa}
  \kappa_{\phi\psi}(x)^{2} = \kappa_{\phi}(x)^{2} + \kappa_{\psi}(x)^{2}
  \quad\text{and}\quad
  \kappa_{\phi\psi}^{2} \geq \kappa_{\phi}^{2} + \kappa_{\psi}^{2}.
\end{equation}
The equality holds at real points $x$ where $\phi(x)\psi(x) \neq 0$.

The next lemma records how the Laguerre constant and the Gaussian
parameter behave under multiplication by a nonzero real constant,
multiplication by $e^{bz}$ for real $b$, real translation, and positive
dilation of the argument.

\begin{lemma} \label{lem:symmetries}
  Let $\phi \in \LP$ have Gaussian parameter $\beta$, let $b$ and $t$ be
  real, and let $a > 0$.
  \begin{enumerate}
    \item[(a)] Every nonzero real multiple of $\phi(z)$, and the functions
      $e^{bz}\phi(z)$ and $\phi(z + t)$, belong to $\LP$, have Gaussian
      parameter $\beta$, and have Laguerre constant $\kappa_{\phi}$.
    \item[(b)] The function $\phi(az)$ belongs to $\LP$, has Gaussian
      parameter $a\beta$, and has Laguerre constant $a\kappa_{\phi}$.
  \end{enumerate}
\end{lemma}

\begin{proof}
These assertions follow immediately from
Definition~\ref{def:basicnotions}, the Weierstrass product representation
\eqref{eqn:weierstrass}, and the definition \eqref{eqn:laguerreconstant}
of the Laguerre constant.
\end{proof}

The next lemma shows that a Laguerre constant larger than the Gaussian
parameter forces the zeros to be unbounded in both directions.

\begin{lemma} \label{lem:onesided}
  Let $\phi \in \LP$ have Gaussian parameter $\beta$. Then
  $\kappa_{\phi} \geq \beta$. If the zeros of $\phi$ are bounded above or
  bounded below, then $\kappa_{\phi} = \beta$. In particular, if
  $\kappa_{\phi} > \beta$, then the zeros of $\phi$ are unbounded above
  and below.
\end{lemma}

\begin{proof}
The inequality follows from \eqref{eqn:kappadef}. Suppose that every zero
of $\phi$ is at most $a$. For $x \geq a + 1$ each term of the sum in
\eqref{eqn:kappadef}, and the term $m/x^{2}$, is at most its value at
$a + 1$. These values have a finite sum, and each term tends to $0$ as
$x \to +\infty$. By dominated convergence
$\kappa_{\phi}(x)^{2} \to \beta^{2}$, so that $\kappa_{\phi} \leq \beta$,
and therefore $\kappa_{\phi} = \beta$. The same argument applies when the
zeros are bounded below.
\end{proof}

For example, the zeros of a polynomial in $\LP$ are bounded, and the
function $ce^{\alpha z}$ with $c \neq 0$ and $\alpha$ real has no zeros.
Both functions have Gaussian parameter $0$, so their Laguerre constants
are $0$. The reciprocal of the $\Gamma$-function is in $\LPone$ and its
zeros are $0, -1, -2, \ldots$, which are bounded above. So
$\kappa_{1/\Gamma} = 0$. Hence $1/\Gamma(D)$ is not a CZSDO.

Next we compute the Laguerre constant of the cosine functions.

\begin{lemma} \label{lem:cosine}
  Let $a$ and $b$ be real with $a \neq 0$, and let
  $\phi(z) = \cos(az + b)$. Then $\phi \in \LP$ with Gaussian parameter
  $0$, and $\kappa_{\phi}(x)^{2} = a^{2}\sec^{2}(ax + b)$ at every real
  $x$ with $\phi(x) \neq 0$. In particular, $\kappa_{\phi} = |a|$.
\end{lemma}

\begin{proof}
The representation
$\cos(az + b) = \tfrac{1}{2}\bigl(e^{i(az + b)} + e^{-i(az + b)}\bigr)$
shows that $\phi$ has only real zeros and has order $1$. So
$\phi \in \LPone$ and has Gaussian parameter $0$. Since
$\phi'(z)/\phi(z) = -a\tan(az + b)$, we have
$\kappa_{\phi}(x)^{2} = a^{2}\sec^{2}(ax + b) \geq a^{2}$, with equality
where $\sec^{2}(ax + b) = 1$. So $\kappa_{\phi} = |a|$.
\end{proof}

\section{Reality in a thin strip} \label{sec:thinstripreality}

In this section $\phi$ denotes a function in $\LPone$ with
$\kappa_{\phi} > 0$ unless otherwise indicated. By Lemma~\ref{lem:onesided}
the zeros of such a function are unbounded above and below, and by
\eqref{eqn:kappadef} its normalized Laguerre expression at a real point
where $\phi$ is nonzero is the sum of the
reciprocals of the squared distances from that point to the zeros. The
following theorem is the main step in the proof of
Theorem~\ref{thm:classificationentirefunctions}.

\begin{theorem}[Reality in a thin strip] \label{thm:thinstripreality}
  Let $\phi \in \LPone$ satisfy $\kappa_{\phi} > 0$. If
  $p \in \mathcal{R}(\kappa_{\phi}/\sqrt{3})$, then
  $\phi(D)p \in \mathcal{R}(0) \cup \{0\}$.
\end{theorem}

The nonreal zeros of a real polynomial $q$ that is not identically zero
occur in conjugate pairs $u \pm is$ with $u$ real and $s > 0$. We call $s$
the \textit{height} of the pair. The differential operator $q(D)$ is the
product of a nonzero real constant, of the linear factors $D - a$ for the
real zeros $a$ of $q$, and of the quadratic factors $(D - u)^{2} + s^{2}$
for the conjugate pairs $u \pm is$ of zeros of $q$, where each factor is
repeated according to the multiplicity of the zero. We also call $s$ the
height of the quadratic factor $(D - u)^{2} + s^{2}$.

Theorem~\ref{thm:thinstripreality} says that if all the conjugate pairs of
zeros of the real polynomial $p$ have height at most
$\kappa_{\phi}/\sqrt{3}$, then $\phi(D)p$ has only real zeros or vanishes
identically. For a quadratic polynomial, the quadratic test of
\S\ref{subsec:quadratictest} allows the larger height $\kappa_{\phi}$. The
difficulty is that the degree of $p$ is arbitrary.

We will prove Theorem~\ref{thm:thinstripreality} in four steps, which
carry out parts (b), (c), and (d) of the outline in
\S\ref{subsec:outline}. First, we use duality to replace the polynomials
$\phi(D)p$ by the functions $q(D)\phi$, where $q$ is a real polynomial and
$D$ differentiates $\phi$ (\S\ref{subsec:duality}). Second, we show that a
linear factor $D - a$ does not decrease the Laguerre constant
(\S\ref{subsec:linearfactors}). Third, we show that a quadratic factor of
height at most $\kappa_{\phi}/\sqrt{3}$ does not decrease it either
(\S\ref{subsec:quadraticfactors}). Finally, we combine these results
(\S\ref{subsec:thinstripproof}).

\subsection{Duality} \label{subsec:duality}

Let $\phi$ be an entire function, let $p$ be a polynomial, and let $w$ and
$z$ be complex numbers. We define
\begin{equation} \label{eqn:shiftedoperator}
  [\phi(w + D)p]
  (z) = \sum_{j = 0}^{\deg p}\frac{\phi^{(j)}(w)p^{(j)}(z)}{j!}.
\end{equation}
Thus $\phi(w + D)$ is the operator $\sum_{j}\phi^{(j)}(w)D^{j}/j!$ given
by the Taylor expansion of $\phi$ at $w$, and for $w = 0$ it is the
operator $\phi(D)$. In the same way, the Taylor expansion of $p$ at $z$
gives the operator $p(z + D) = \sum_{j}p^{(j)}(z)D^{j}/j!$, which we apply
to $\phi$ and evaluate at $w$. The two definitions give the same sum, so
\begin{equation} \label{eqn:duality}
  [\phi(w + D)p]
  (z) = [p(z + D)\phi](w).
\end{equation}
On the left, $D$ differentiates $p$ with respect to $z$. On the right, it
differentiates $\phi$ with respect to $w$. The polynomial and the entire
function have exchanged roles. We call \eqref{eqn:duality} the
\textit{duality identity}.

We will use one further fact about these operators. It describes
$p(z + D)$. By Taylor's formula, $p(z + D) = q(D)$ for the polynomial
$q(w) = p(z + w)$, whose zeros are the zeros of $p$ translated by $-z$.
Suppose that $p$ is real and that $z = x$ is real. Then $q$ is real, and
the translation does not change the heights of the conjugate pairs. So
$p(x + D)$ is the product of the leading coefficient of $p$, of the linear
factors $D + x - a$ for the real zeros $a$ of $p$, and of the quadratic
factors $(D + x - u)^{2} + s^{2}$ for the conjugate pairs $u \pm is$ of
zeros of $p$.

The identity \eqref{eqn:duality} equates two values, whereas
Theorem~\ref{thm:thinstripreality} concerns the location of all the zeros
of $\phi(D)p$. Suppose that $p$ is a real polynomial and that for every
real $x$ the function $p(x + D)\phi$ is not identically zero and has only
real zeros. Let $w$ be a complex number with $\im w > 0$. By
\eqref{eqn:duality} and the hypothesis on $p(x + D)\phi$,
\[
  [\phi(w + D)p](x) = [p(x + D)\phi](w) \neq 0
  \qquad \text{for every real } x.
\]
Thus the polynomial $\phi(w + D)p$ has no real zeros. This alone does not
imply that $\phi(D)p$ has only real zeros
(Remark~\ref{rem:translatestest}). For this reason the hypothesis of
Lemma~\ref{lem:stripduality} concerns not only $p$ but every polynomial
obtained from $p$ by multiplying its zeros by a number $h$ with
$0 \leq h \leq 1$.

We use the following lemma twice. In the proof of
Lemma~\ref{lem:quadraticcriterion} we apply it to quadratic polynomials to
obtain a lower bound for the Laguerre constant. In the proof of
Theorem~\ref{thm:thinstripreality} we apply it to polynomials of arbitrary
degree to show that $\phi(D)p$ has only real zeros or vanishes
identically.

\begin{lemma}[Duality] \label{lem:stripduality}
  Let $\phi \in \LP$, and let $p(z) = \sum_{j = 0}^{m}c_{j}z^{j}$ be a
  real polynomial of degree $m \geq 1$. For $0 \leq h \leq 1$ let
  \[
    p_{h}(z) = \sum_{j = 0}^{m}c_{j}h^{m - j}z^{j},
  \]
  so that $p_{1} = p$, $p_{0}(z) = c_{m}z^{m}$, and the zeros of $p_{h}$
  are the zeros of $p$ multiplied by $h$. Suppose that the function
  $p_{h}(x + D)\phi$ is not identically zero and has only real zeros for
  every real $x$ and every $h$ with $0 \leq h \leq 1$. Then for every real
  $t$, the polynomial $\phi(t + D)p$ has only real zeros or vanishes
  identically.
\end{lemma}

\begin{proof}
Let $w$ be a complex number with $\im w > 0$, and for $0 \leq h \leq 1$
let
\[
  F_{h}(z) = [\phi(w + D)p_{h}](z).
\]
We will show that all the zeros of the polynomial $F_{1} = \phi(w + D)p$
lie in the open upper half-plane, and we will then let $w$ tend to $t$.

By \eqref{eqn:shiftedoperator}, $F_{h}$ is a polynomial of degree $m$ with
leading coefficient $c_{m}\phi(w)$, which is not zero because $\phi$ has
only real zeros, and the coefficients of $F_{h}$ are continuous functions
of $h$. Let $x$ be real. By the duality identity \eqref{eqn:duality},
\[
  F_{h}(x) = [p_{h}(x + D)\phi](w) \neq 0,
\]
because the function $p_{h}(x + D)\phi$ is not identically zero and has
only real zeros. Thus no polynomial $F_{h}$ has a real zero.

We first consider $h = 0$. The function $e^{wz}z^{m}$ is the limit,
uniformly on compact sets, of the polynomials $z^{m}(1 + wz/N)^{N}$, whose
zeros $0$ and $-N/w$ lie in the closed upper half-plane because
$\im(-N/w) = N\im w/|w|^{2} > 0$. So $e^{wz}z^{m}$ belongs to $P^{*}$, and
it has genus at most $1$. By Lemma~\ref{lem:exponentialshift} and
\eqref{eqn:shiftedoperator},
\[
  \phi(D)\bigl[e^{wz}c_{m}z^{m}\bigr] = e^{wz}F_{0}(z).
\]
By Proposition~\ref{prop:operatordomain}(a), this function is identically
zero or has no zeros in the open lower half-plane. Since $F_{0}$ is not
identically zero and has no real zeros, all the zeros of $F_{0}$ lie in
the open upper half-plane.

We now let $h$ increase from $0$ to $1$. The polynomials
$F_{h}/(c_{m}\phi(w))$ are monic, and there is a number $M$ such that
their other coefficients have absolute value at most $M$ for
$0 \leq h \leq 1$. Since
$|z|^{m} > M\bigl(1 + |z| + \cdots + |z|^{m - 1}\bigr)$ for
$|z| \geq 1 + M$, all the zeros of all the polynomials $F_{h}$ lie in the
disk $|z| < 1 + M$. None of these polynomials vanishes on the boundary of
the half-disk $\{z \colon |z| < 1 + M \text{ and } \im z > 0\}$. So by the
argument principle~\cite[Thm.~18, p.~152]{Ahlfors1979}, the number of
zeros of $F_{h}$ in the open upper half-plane, counted with multiplicity,
is the integral of $F_{h}'(z)/\bigl(2\pi iF_{h}(z)\bigr)$ over the
positively oriented boundary of this half-disk. This integral is a
continuous function of $h$ with integer values, so it does not depend on
$h$. For $h = 0$ it is equal to $m$. Hence all the zeros of the polynomial
$F_{1} = \phi(w + D)p$ lie in the open upper half-plane.

It remains to let $w$ tend to a real number $t$. As $w$ tends to $t$ from
the upper half-plane, the coefficients of $\phi(w + D)p$ converge to those
of $\phi(t + D)p$, which are real. By Hurwitz's
theorem~\cite[Thm.~2, p.~178]{Ahlfors1979}, $\phi(t + D)p$ is identically
zero or has no zeros in the open lower half-plane. In the second case it
has no zeros in the open upper half-plane either, because it is a real
polynomial, so it has only real zeros. This proves the lemma.
\end{proof}

\begin{remark} \label{rem:translatestest}
  In Lemma~\ref{lem:stripduality} it is not enough to assume that
  $p(x + D)\phi$ is not identically zero and has only real zeros for every
  real $x$, which is the hypothesis for $h = 1$. To see this, let
  $\phi(z) = \cos(z)$ and $p(z) = z^{2} + 2$. Then
  \[
    [p(x + D)\phi](w) = (x^{2} + 1)\cos(w) - 2x\sin(w).
  \]
  For every real $x$ this is a nonzero real multiple of a real translate
  of $\cos(w)$ and hence belongs to $\LPone$ by Lemma~\ref{lem:cosine}.
  However,
  \[
    [\phi(D)p](z) = p(z) - \frac{1}{2}p''(z) = z^{2} + 1,
  \]
  so the conclusion of the lemma fails for $t = 0$. This does not
  contradict the lemma, because its hypothesis fails for $h = 1/\sqrt{2}$.
  In fact, $p_{h}(z) = z^{2} + 2h^{2}$, and for $h = 1/\sqrt{2}$ the
  function $p_{h}(D)\phi = \phi'' + \phi$ vanishes identically.
\end{remark}

By Lemma~\ref{lem:stripduality}, Theorem~\ref{thm:thinstripreality} will
follow once we know that $q(D)\phi$ is not identically zero and has only
real zeros for every nonzero real polynomial $q$ whose conjugate pairs of
zeros have height at most $\kappa_{\phi}/\sqrt{3}$. We will prove more,
namely that $q(D)\phi$ belongs to $\LPone$ and that its Laguerre constant
is at least $\kappa_{\phi}$.

\subsection{Linear factors and a strengthened Laguerre inequality}
\label{subsec:linearfactors}

Let $\phi \in \LPone$ with $\kappa_{\phi} > 0$, and let $a$ be real. We
compare the Laguerre constants of $\phi$ and $\psi = (D - a)\phi$ through
the quotient $W = \phi/\psi$. For real $x$ with $\phi(x)\psi(x) \neq 0$,
the numerator of its derivative is the Laguerre expression of $\phi$,
\[
  \phi'(x)\psi(x) - \phi(x)\psi'(x) = \phi'(x)^{2} - \phi(x)\phi''(x)
  = \kappa_{\phi}(x)^{2}\phi(x)^{2},
\]
so that $W'(x) = \kappa_{\phi}(x)^{2}W(x)^{2}$. On the other hand, the
partial fraction representation of \v{C}ebotarev expresses $W'$ through
the poles of $W$, which are zeros of $\psi$, with residues controlled by
$\kappa_{\phi}$. Comparing the two computations of $W'$ and varying $a$
gives a differential inequality for $\kappa_{\phi}(x)$. We use the
representation in the following form. It is \v{C}ebotarev's
theorem~\cite[Thm.~2, pp.~310--311]{Levin1980} after taking imaginary
parts in Levin's formula (7.05), which we apply to a real translate of
$Q/P$ if the origin is a pole. In Levin's statement, a real meromorphic
function $\psi$ is said to map the upper half-plane onto the upper
half-plane if $\im\psi(z)\im z > 0$ for
$\im z \neq 0$~\cite[Thm.~1, p.~308]{Levin1980}, and the map need not be
surjective. For example, $\tan(z)$ has this property and does not take the
value $i$. A real meromorphic function whose imaginary part is nonnegative
in the upper half-plane has this property or is a real constant, because a
nonconstant analytic function is an open map.

\begin{proposition}[\v{C}ebotarev] \label{prop:partialfractions}
  Let $P \in \LP$, and let $Q$ be a real entire function such that
  $\im\bigl(Q(z)/P(z)\bigr) \geq 0$ for $\im z > 0$. Then the poles
  $\lambda_{k}$ of $Q/P$ are real and simple, and
  \[
    \im\frac{Q(x + iy)}{P(x + iy)}
    = y\Bigl(A + \sum_{k}\frac{A_{k}}{(x - \lambda_{k})^{2} + y^{2}}\Bigr)
  \]
  for every real $x$ and every $y > 0$, where $A \geq 0$, $A_{k} > 0$, and
  $-A_{k}$ is the residue of $Q/P$ at $\lambda_{k}$.
\end{proposition}

To apply the proposition we need the sign of the imaginary part of
$\phi'/\phi$. The function $\phi$ has a zero, by Lemma~\ref{lem:onesided}.
Taking imaginary parts in the logarithmic derivative of
\eqref{eqn:weierstrass} with $\beta = 0$, we therefore obtain
\begin{equation} \label{eqn:imlogderivative}
  \im\frac{\phi'}{\phi}(z)
  = -y\Bigl(\frac{m}{|z|^{2}} + \sum_{k}\frac{1}{|z - \alpha_{k}|^{2}}\Bigr) < 0
\end{equation}
for every $z = x + iy$ with $y > 0$, because
$\im(1/(z - \alpha_{k})) = -y/|z - \alpha_{k}|^{2}$ and the quantity in
parentheses has at least one term. The equality holds for every function
in $\LPone$.

\begin{lemma} \label{lem:quotient}
  Let $\phi \in \LPone$ satisfy $\kappa_{\phi} > 0$, let $a$ be real, and
  let $\psi = \phi' - a\phi$ and $W = \phi/\psi$. Then $\psi \in \LPone$.
  The poles of $W$ are the real points $\lambda_{k}$ with
  $\phi(\lambda_{k}) \neq 0$ and
  $\phi'(\lambda_{k}) = a\phi(\lambda_{k})$. Each $\lambda_{k}$ is a
  simple zero of $\psi$ and a simple pole of $W$, and the residue of $W$
  at $\lambda_{k}$ is $-1/\kappa_{\phi}(\lambda_{k})^{2}$, whose absolute
  value is at most $1/\kappa_{\phi}^{2}$. Furthermore,
  \begin{equation} \label{eqn:quotientformulas}
    \begin{aligned}
      W'(x) & = \sum_{k}\frac{1}{\kappa_{\phi}(\lambda_{k})^{2}(x - \lambda_{k})^{2}}
      \quad\text{and} \\
      \im W(x + iy)
            & = y\sum_{k}\frac{1}{\kappa_{\phi}(\lambda_{k})^{2}\bigl((x - \lambda_{k})^{2} + y^{2}\bigr)}.
    \end{aligned}
  \end{equation}
  The first formula holds for every real $x$ that is not a pole of $W$,
  and the second for every real $x$ and every $y > 0$.
\end{lemma}

\begin{proof}
Since $a$ is real, \eqref{eqn:imlogderivative} shows that $\phi'/\phi - a$
has negative imaginary part in the upper half-plane. So the function
$\psi = (\phi'/\phi - a)\phi$ has no zeros there, and it has none in the
lower half-plane because it is real. Thus $\psi$ is not identically zero
and has only real zeros, and Lemma~\ref{lem:genus}, applied to the
polynomial $z - a$, gives $\psi \in \LPone$. The function
$W = 1/(\phi'/\phi - a)$ is real and meromorphic, and
\[
  \im W(z) = -\frac{\im(\phi'/\phi)(z)}{|(\phi'/\phi)(z) - a|^{2}} > 0
\]
for $\im z > 0$.

At a zero of $\phi$ the function $\phi'/\phi$ has a pole, so $W$ vanishes
there. Hence the poles of $W$ are the zeros $\lambda_{k}$ of $\psi$ with
$\phi(\lambda_{k}) \neq 0$, that is, the points with
$\phi(\lambda_{k}) \neq 0$ and $\phi'(\lambda_{k}) = a\phi(\lambda_{k})$,
and they are real. At such a point the derivative of $\phi'/\phi - a$ is
$-\kappa_{\phi}(\lambda_{k})^{2}$ by \eqref{eqn:kappadef}, and
$\kappa_{\phi}(\lambda_{k}) \geq \kappa_{\phi} > 0$ by
\eqref{eqn:laguerreconstant}. So $\phi'/\phi - a$ has a simple zero at
$\lambda_{k}$. Consequently $\lambda_{k}$ is a simple zero of $\psi$ and a
simple pole of $W$ with residue $-1/\kappa_{\phi}(\lambda_{k})^{2}$.

Next we apply Proposition~\ref{prop:partialfractions} with $\psi$ and
$\phi$ in place of $P$ and $Q$, so that $Q/P = W$. With the residues found
above, the proposition gives the formula for $\im W$ in
\eqref{eqn:quotientformulas} with the additional term $Ay$ on its right
side, where $A \geq 0$. We show that $A = 0$. Let $x$ be real, and let
$y > 0$. Every term of the series is positive, so
$A \leq \im W(x + iy)/y$. Since $a$ is real,
$|W(z)| = 1/|(\phi'/\phi)(z) - a| \leq 1/|\im(\phi'/\phi)(z)|$ for
$\im z > 0$, and \eqref{eqn:imlogderivative} gives
\[
  A \leq \frac{|W(x + iy)|}{y}
  \leq \Bigl(\frac{my^{2}}{x^{2} + y^{2}} + \sum_{k}\frac{y^{2}}{(x - \alpha_{k})^{2} + y^{2}}\Bigr)^{-1}.
\]
The function $\phi$ has infinitely many zeros by Lemma~\ref{lem:onesided}.
Each of the infinitely many terms of the sum tends to $1$ as
$y \to \infty$, so the sum tends to $\infty$. Hence $A = 0$, which proves
the formula for $\im W$. Finally, let $x$ be a real number that is not a
pole of $W$. Since $W(x)$ and $W'(x)$ are real, Taylor's formula shows
that $W'(x)$ is the limit of $\im W(x + iy)/y$ as $y$ decreases to $0$.
Each term of the series for $\im W(x + iy)/y$ increases as $y$ decreases
to $0$, so the monotone convergence theorem gives the formula for $W'$.
This proves \eqref{eqn:quotientformulas}.
\end{proof}

At a real point $x$ with $\phi(x) \neq 0$, the number $\kappa_{\phi}(x)$
is the positive square root of the real analytic function
$-(\phi'/\phi)'(x)$, so $\log\kappa_{\phi}(x)$ is differentiable there. We
state the differential inequality for $\kappa_{\phi}(x)$ as a lower bound
for the Laguerre expression of $\phi$. It improves the lower bound
$\kappa_{\phi}^{2}\phi(x)^{2}$ given by the definition of $\kappa_{\phi}$.

\begin{theorem}[Linear factors and a strengthened Laguerre inequality] \label{thm:laguerreineq}
  Let $\phi \in \LPone$ satisfy $\kappa_{\phi} > 0$. For each real $a$,
  the function $(D - a)\phi$ belongs to $\LPone$ and satisfies
  \[
    \kappa_{(D-a)\phi} \geq \kappa_{\phi}.
  \]
  At every real point $x$ where $\phi(x) \neq 0$ we have
  \begin{equation} \label{eqn:strengthenedlaguerre}
    \phi'(x)^{2} - \phi(x)\phi''(x)
    \geq \Bigl(\kappa_{\phi}^{2}
    + \Bigl(\frac{d}{dx}\log\kappa_{\phi}(x)\Bigr)^{2}\Bigr)\phi(x)^{2}.
  \end{equation}
\end{theorem}

\begin{proof}
Lemma~\ref{lem:quotient} gives $(D - a)\phi \in \LPone$. Let $x$ be real
with $\phi(x) \neq 0$, let $a$ be a real number with
$\phi'(x) \neq a\phi(x)$, and let $\psi = (D - a)\phi$ and
$W = \phi/\psi$, so that $\psi(x) \neq 0$. Differentiating
$W = 1/(\phi'/\phi - a)$ and using \eqref{eqn:kappadef} gives
$W'(x) = \kappa_{\phi}(x)^{2}W(x)^{2}$. Since $\psi = \phi/W$, it follows
that
\[
  \frac{\psi'(x)}{\psi(x)}
  = \frac{\phi'(x)}{\phi(x)} - \frac{W'(x)}{W(x)}
  = \frac{\phi'(x)}{\phi(x)} - \kappa_{\phi}(x)^{2}W(x).
\]
The derivative of $\kappa_{\phi}(x)^{2}$ is
$2\kappa_{\phi}(x)^{2}\frac{d}{dx}\log\kappa_{\phi}(x)$. So
differentiating once more, and using \eqref{eqn:kappadef} for $\psi$ and
for $\phi$ and then the formula for $W'(x)$, we obtain
\begin{equation} \label{eqn:kappalinearfactor}
  \kappa_{\psi}(x)^{2}
  = \kappa_{\phi}(x)^{2}\Bigl(1
  + 2\Bigl(\frac{d}{dx}\log\kappa_{\phi}(x)\Bigr)W(x)
  + \kappa_{\phi}(x)^{2}W(x)^{2}\Bigr).
\end{equation}

We next compare $\kappa_{\psi}(x)^{2}$ with $W'(x)$. By
Lemma~\ref{lem:quotient}, every pole $\lambda_{k}$ of $W$ is a zero of
$\psi$, and $\kappa_{\phi}^{2} \leq \kappa_{\phi}(\lambda_{k})^{2}$. So
\eqref{eqn:quotientformulas}, and then \eqref{eqn:kappadef} for $\psi$,
give
\[
  \kappa_{\phi}^{2}W'(x)
  \leq \sum_{k}\frac{1}{(x - \lambda_{k})^{2}}
  \leq \kappa_{\psi}(x)^{2}.
\]
We substitute $W'(x) = \kappa_{\phi}(x)^{2}W(x)^{2}$ on the left and
\eqref{eqn:kappalinearfactor} on the right, and we divide by
$\kappa_{\phi}(x)^{2}W(x)^{2}$. This gives
\[
  \frac{1}{W(x)^{2}}
  + \frac{2}{W(x)}\,\frac{d}{dx}\log\kappa_{\phi}(x)
  + \kappa_{\phi}(x)^{2} - \kappa_{\phi}^{2} \geq 0.
\]
As $a$ varies over the real numbers with $\phi'(x) \neq a\phi(x)$, the
number $1/W(x) = \phi'(x)/\phi(x) - a$ takes every nonzero real value. So
the quadratic polynomial
$t^{2} + 2t\frac{d}{dx}\log\kappa_{\phi}(x) + \kappa_{\phi}(x)^{2} - \kappa_{\phi}^{2}$
in $t$ is nonnegative for every real $t \neq 0$, and hence for every real
$t$. Its discriminant is therefore not positive, that is,
\[
  \Bigl(\frac{d}{dx}\log\kappa_{\phi}(x)\Bigr)^{2}
  \leq \kappa_{\phi}(x)^{2} - \kappa_{\phi}^{2}.
\]
Multiplying by $\phi(x)^{2}$ and using \eqref{eqn:kappadef} gives
\eqref{eqn:strengthenedlaguerre}.

It remains to compare the Laguerre constants. Completing the square in
$W(x)$ in \eqref{eqn:kappalinearfactor} and using the inequality just
proved, we obtain
\[
  \kappa_{\psi}(x)^{2}
  = \Bigl(\kappa_{\phi}(x)^{2}W(x)
  + \frac{d}{dx}\log\kappa_{\phi}(x)\Bigr)^{2}
  + \kappa_{\phi}(x)^{2}
  - \Bigl(\frac{d}{dx}\log\kappa_{\phi}(x)\Bigr)^{2}
  \geq \kappa_{\phi}^{2}.
\]
Now let $a$ be any real number, and let $\psi = (D - a)\phi$. We have
shown that $\kappa_{\psi}(x) \geq \kappa_{\phi}$ at every real $x$ with
$\phi(x)\psi(x) \neq 0$. At a zero of $\phi$ where $\psi$ is not zero, the
same inequality follows by continuity. Taking the infimum over $x$ gives
$\kappa_{\psi} \geq \kappa_{\phi}$. This completes the proof of
Theorem~\ref{thm:laguerreineq}.
\end{proof}

Equality holds in \eqref{eqn:strengthenedlaguerre} for
$\phi(z) = \cos(az + b)$ with $a \neq 0$, since Lemma~\ref{lem:cosine}
gives $\frac{d}{dx}\log\kappa_{\phi}(x) = a\tan(ax + b)$ and both sides
are equal to $a^{2}$.

We next prepare the treatment of the quadratic factors. In
\S\ref{subsec:quadraticfactors} we compare the zeros of
$\phi'' + s^{2}\phi$ with the zeros of $\phi'$. The comparison accounts in
the sum \eqref{eqn:kappadef} for every zero of $\phi'$, with its
multiplicity, except for one occurrence of a zero of $\phi'$ nearest to
the point $x$. So we need to know how much of the sum \eqref{eqn:kappadef}
remains after the contribution $1/d^{2}$ of a nearest zero, at distance
$d$ from $x$, is removed. The following corollary, which we will apply to
$\phi'$, shows that more than a third of the lower bound
$\kappa_{\phi}^{2}$ remains. This is the source of the constant $1/3$ in
Theorem~\ref{thm:classificationentirefunctions}. To prove the corollary we
use \eqref{eqn:strengthenedlaguerre} and the inequality between the
arithmetic and geometric means to bound the derivative of a function of
$\kappa_{\phi}(t)$ on the interval between $x$ and a nearest zero of
$\phi$.

\begin{corollary} \label{cor:nearestzero}
  Let $\phi \in \LPone$ satisfy $\kappa_{\phi} > 0$, let $x$ be real with
  $\phi(x) \neq 0$, and let $d$ be the distance from $x$ to the nearest
  zero of $\phi$. Then
  \begin{equation} \label{eqn:nearestzero}
    \kappa_{\phi}(x)^{2} - \frac{1}{d^{2}} > \frac{\kappa_{\phi}^{2}}{3}.
  \end{equation}
\end{corollary}

\begin{proof}
Let $\alpha_{0}$ be a zero of $\phi$ with $|x - \alpha_{0}| = d$. The
closed interval with endpoints $\alpha_{0}$ and $x$ contains no other zero
of $\phi$. Since $\kappa_{\phi}(x)^{2} > \kappa_{\phi}^{2}/3$, the
inequality \eqref{eqn:nearestzero} says that
$\bigl(\kappa_{\phi}(x)^{2} - \kappa_{\phi}^{2}/3\bigr)^{-1/2} < d$. So
for the points $t \neq \alpha_{0}$ of this interval we define
\[
  \eta(t) = \Bigl(\kappa_{\phi}(t)^{2}
  - \frac{\kappa_{\phi}^{2}}{3}\Bigr)^{-1/2},
\]
and we define $\eta(\alpha_{0}) = 0$. We will show that $|\eta'(t)| < 1$
for $t \neq \alpha_{0}$. Since $\kappa_{\phi}(t) \geq \kappa_{\phi} > 0$,
the quantity in parentheses is positive. By \eqref{eqn:kappadef},
$\kappa_{\phi}(t)^{2} \geq (t - \alpha_{0})^{-2}$, so $\eta(t) \to 0$ as
$t \to \alpha_{0}$, and $\eta$ is continuous at $\alpha_{0}$.

Let $t \neq \alpha_{0}$ be a point of the interval. The derivative of
$\kappa_{\phi}(t)^{2}$ is
$2\kappa_{\phi}(t)^{2}\frac{d}{dt}\log\kappa_{\phi}(t)$, so
\[
  \eta'(t)^{2}
  = \frac{\kappa_{\phi}(t)^{4}
  \bigl(\frac{d}{dt}\log\kappa_{\phi}(t)\bigr)^{2}}
  {\bigl(\kappa_{\phi}(t)^{2} - \kappa_{\phi}^{2}/3\bigr)^{3}}
  \leq \frac{\kappa_{\phi}(t)^{2} \cdot \kappa_{\phi}(t)^{2} \cdot
  \bigl(\kappa_{\phi}(t)^{2} - \kappa_{\phi}^{2}\bigr)}
  {\bigl(\kappa_{\phi}(t)^{2} - \kappa_{\phi}^{2}/3\bigr)^{3}},
\]
where the inequality is \eqref{eqn:strengthenedlaguerre}, divided by
$\phi(t)^{2}$. The numerator on the right is the product of the three
nonnegative numbers $\kappa_{\phi}(t)^{2}$, $\kappa_{\phi}(t)^{2}$, and
$\kappa_{\phi}(t)^{2} - \kappa_{\phi}^{2}$, and the denominator is the
cube of their arithmetic mean
$\kappa_{\phi}(t)^{2} - \kappa_{\phi}^{2}/3$. These three numbers are not
all equal, because $\kappa_{\phi} > 0$. So the inequality between the
arithmetic and geometric means gives $\eta'(t)^{2} < 1$. By the mean value
theorem,
\[
  \eta(x) = |\eta(x) - \eta(\alpha_{0})| < |x - \alpha_{0}| = d,
\]
which is \eqref{eqn:nearestzero}. This proves the corollary.
\end{proof}

The constant $1/3$ in Corollary~\ref{cor:nearestzero} cannot be improved.
For $\phi(z) = \sin(az)$ with $a > 0$ we have $\kappa_{\phi} = a$ and
$\kappa_{\phi}(x) = a/|\sin(ax)|$ by Lemma~\ref{lem:cosine}, and
$\kappa_{\phi}(x)^{2} - x^{-2}$ tends to $a^{2}/3$ as $x \to 0$, because
$\sin(u) = u - u^{3}/6 + O(u^{5})$ as $u \to 0$.

\subsection{Quadratic factors} \label{subsec:quadraticfactors}

Let $\phi \in \LPone$ satisfy $\kappa_{\phi} > 0$, let $u$ be real, and
let $s \geq 0$. Multiplication by a real exponential reduces every
question about the function $\bigl((D - u)^{2} + s^{2}\bigr)\phi$ to the
case $u = 0$. In fact, let $f(z) = e^{-uz}\phi(z)$. Then
\begin{equation} \label{eqn:exponentialconjugation}
  \bigl((D - u)^{2} + s^{2}\bigr)\phi(z) = e^{uz}(D^{2} + s^{2})f(z).
\end{equation}
By Lemma~\ref{lem:symmetries}(a), the function $f$ belongs to $\LPone$ and
has the Laguerre constant of $\phi$. By \eqref{eqn:exponentialconjugation}
and the same lemma, if $(D^{2} + s^{2})f$ belongs to $\LPone$, then so
does $\bigl((D - u)^{2} + s^{2}\bigr)\phi$, with the same Laguerre
constant. So in the proof of part (a) of the theorem below we may assume
that $u = 0$.

For $0 \leq s < \kappa_{\phi}$ let $\psi = \phi'' + s^{2}\phi$. We compare
$\psi$ with $\phi'$ through the quotient
$\psi/\phi' = \phi''/\phi' + s^{2}\phi/\phi'$. Each pole of $\phi/\phi'$
is a simple zero of $\phi'$, and by Lemma~\ref{lem:quotient} its residue
has absolute value at most $1/\kappa_{\phi}^{2}$. Since
$s < \kappa_{\phi}$, the first term of the quotient therefore dominates
the second at each of these poles. This keeps the zeros of $\psi$ real,
and it places a zero of $\psi$ between consecutive distinct zeros of
$\phi'$. As announced before Corollary~\ref{cor:nearestzero}, the zeros of
$\psi$ then account in the sum \eqref{eqn:kappadef} for all the zeros of
$\phi'$ except one nearest zero, and \eqref{eqn:nearestzero} for $\phi'$
bounds what remains.

\begin{theorem}[Quadratic factors] \label{thm:quadraticbound}
  Let $\phi \in \LPone$ satisfy $\kappa_{\phi} > 0$, let $u$ be real, let
  $0 \leq s < \kappa_{\phi}$, and let
  $\psi = \bigl((D - u)^{2} + s^{2}\bigr)\phi$.
  \begin{enumerate}
    \item[(a)] The function $\psi$ belongs to $\LPone$, and
      $\kappa_{\psi}^{2} \geq \kappa_{\phi}^{2}/3$.
    \item[(b)] If $s \leq \kappa_{\phi}/\sqrt{3}$, then
      $\kappa_{\psi} \geq \kappa_{\phi}$.
  \end{enumerate}
\end{theorem}

Part (a) cannot simply be iterated, because the lower bound for the
Laguerre constant could decrease by a factor $\sqrt{3}$ with each
quadratic factor. Part (b) says that there is no loss at all when the
height $s$ is at most $\kappa_{\phi}/\sqrt{3}$. By part (a), a height
$s < \kappa_{\phi}/\sqrt{3}$ is less than the Laguerre constant left by
any other quadratic factor of height less than $\kappa_{\phi}$. We prove
part (a) first.

\begin{proof}[Proof of Theorem~\ref{thm:quadraticbound}(a)]
As explained before the theorem, we assume that $u = 0$, so that
$\psi = \phi'' + s^{2}\phi$. By Theorem~\ref{thm:laguerreineq}, the
function $\phi'$ belongs to $\LPone$ and satisfies
$\kappa_{\phi'} \geq \kappa_{\phi}$. So the zeros of $\phi'$ are unbounded
above and below by Lemma~\ref{lem:onesided}. Let the numbers $\nu_{j}$ be
the zeros of $\phi'$, repeated according to multiplicity, and let the
numbers $\lambda_{k}$ be the poles of $\phi/\phi'$, as in
Lemma~\ref{lem:quotient} with $a = 0$.

We first show that $\psi \in \LPone$. By \eqref{eqn:imlogderivative} for
$\phi'$ and \eqref{eqn:quotientformulas} with $a = 0$, for $z = x + iy$
with $y > 0$ we have
\[
  -\frac{1}{y}\im\frac{\psi(z)}{\phi'(z)}
  = \sum_{j}\frac{1}{|z - \nu_{j}|^{2}}
  - \sum_{k}
  \frac{s^{2}}{\kappa_{\phi}(\lambda_{k})^{2}|z - \lambda_{k}|^{2}}.
\]
Each $\lambda_{k}$ is a simple zero of $\phi'$ by
Lemma~\ref{lem:quotient}, so it occurs exactly once among the $\nu_{j}$,
and $s < \kappa_{\phi} \leq \kappa_{\phi}(\lambda_{k})$. Thus the right
side is the sum of the terms $|z - \nu_{j}|^{-2}$ for the $\nu_{j}$ that
are not poles of $\phi/\phi'$, and of the terms
$(1 - s^{2}/\kappa_{\phi}(\lambda_{k})^{2})|z - \lambda_{k}|^{-2}$. All
these terms are positive, and $\phi'$ has zeros. So the imaginary part of
$\psi(z)/\phi'(z)$ is negative for $\im z > 0$. Since $\phi'$ has no zeros
in the upper half-plane, the function $\psi$ has none there. It is real,
so it has only real zeros, and it is not identically zero.
Lemma~\ref{lem:genus}, applied to the polynomial $z^{2} + s^{2}$, gives
$\psi \in \LPone$.

We next prove the lower bound for $\kappa_{\psi}$. Let $x$ be real with
$\phi'(x)\psi(x) \neq 0$, and let $d$ be the distance from $x$ to the
nearest zero of $\phi'$. We will show that
\begin{equation} \label{eqn:pairingbound}
  \kappa_{\psi}(x)^{2} \geq \kappa_{\phi'}(x)^{2} - \frac{1}{d^{2}}.
\end{equation}
For this we locate the zeros of $\psi$ relative to those of $\phi'$. Let
$\nu$ be a zero of $\phi'$ of multiplicity $n$. The logarithmic derivative
$\phi''/\phi'$ has residue $n$ at $\nu$. If $\phi(\nu) = 0$, the quotient
$\phi/\phi'$ is regular there. If $\phi(\nu) \neq 0$, then $n = 1$ and
$\phi/\phi'$ has residue $-1/\kappa_{\phi}(\nu)^{2}$ by
Lemma~\ref{lem:quotient}. Consequently $\psi/\phi'$ has a simple pole with
positive residue at $\nu$ in either case, since $s < \kappa_{\phi}$. So
the function $\psi$ has exactly $n - 1$ zeros at $\nu$, counted with
multiplicity. Between consecutive poles the quotient $\psi/\phi'$ goes
from $+\infty$ to $-\infty$, so $\psi$ has a zero in each open interval
between consecutive distinct zeros of $\phi'$.

It follows that every bounded closed real interval that contains $N$ zeros
of $\phi'$, counted with multiplicity, contains at least $N - 1$ zeros of
$\psi$, counted with multiplicity. To see this, suppose that the interval
contains $k \geq 1$ distinct zeros of $\phi'$, with multiplicities
$n_{1}, \ldots, n_{k}$. Then $\psi$ has $n_{j} - 1$ zeros at the $j$th of
these points and at least one zero in each of the $k - 1$ open intervals
between them, and
\[
  \sum_{j = 1}^{k}(n_{j} - 1) + (k - 1) = N - 1.
\]

List the distances from $x$ to the zeros of $\phi'$, repeated according to
multiplicity, as $d_{1} \leq d_{2} \leq \cdots$, so that $d_{1} = d$, and
list the distances from $x$ to the zeros of $\psi$ in the same way as
$e_{1} \leq e_{2} \leq \cdots$. For $j \geq 1$ the interval
$[x - d_{j + 1}, x + d_{j + 1}]$ contains at least $j + 1$ zeros of
$\phi'$, so it contains at least $j$ zeros of $\psi$, and therefore
$e_{j} \leq d_{j + 1}$. Since $\psi$ and $\phi'$ belong to $\LPone$,
\eqref{eqn:kappadef} gives
\[
  \kappa_{\psi}(x)^{2} = \sum_{j \geq 1}\frac{1}{e_{j}^{2}}
  \geq \sum_{j \geq 1}\frac{1}{d_{j + 1}^{2}}
  = \kappa_{\phi'}(x)^{2} - \frac{1}{d^{2}},
\]
which is \eqref{eqn:pairingbound}. Corollary~\ref{cor:nearestzero} for
$\phi'$ and the inequality $\kappa_{\phi'} \geq \kappa_{\phi}$ now give
\[
  \kappa_{\psi}(x)^{2}
  \geq \kappa_{\phi'}(x)^{2} - \frac{1}{d^{2}}
  > \frac{\kappa_{\phi'}^{2}}{3}
  \geq \frac{\kappa_{\phi}^{2}}{3}.
\]
Continuity gives the lower bound $\kappa_{\phi}^{2}/3$ for
$\kappa_{\psi}(x)^{2}$ when $\phi'(x) = 0$ and $\psi(x) \neq 0$. Taking
the infimum over $x$ completes the proof of part (a).
\end{proof}

To prove part (b) we must recover the Laguerre constant of a function from
the reality of the zeros of its images under the quadratic factors. The
quadratic test reads off $\kappa_{\phi}(t)$ from the zeros of
$\phi(t + D)(z^{2} + s^{2})$, and Lemma~\ref{lem:stripduality} lets us
pass from one assertion to the other. This gives the following criterion,
in which membership in $\LP$ includes the requirement that the function is
not identically zero.

\begin{lemma} \label{lem:quadraticcriterion}
  Let $\phi \in \LPone$ and $K > 0$. Then $\kappa_{\phi} \geq K$ if and
  only if $\bigl((D - u)^{2} + s^{2}\bigr)\phi \in \LP$ for every real $u$
  and every $s$ with $0 \leq s < K$.
\end{lemma}

\begin{proof}
The forward implication is Theorem~\ref{thm:quadraticbound}(a).
Conversely, suppose that $\bigl((D - u)^{2} + s^{2}\bigr)\phi \in \LP$ for
every real $u$ and every $s$ with $0 \leq s < K$. Let $0 < s < K$, and let
$p(z) = z^{2} + s^{2}$. In the notation of Lemma~\ref{lem:stripduality} we
have $p_{h}(z) = z^{2} + (hs)^{2}$, so that
\[
  p_{h}(x + D) = (D + x)^{2} + (hs)^{2}
\]
for every real $x$ and every $h$ with $0 \leq h \leq 1$. Since
$0 \leq hs < K$, the function $p_{h}(x + D)\phi$ belongs to $\LP$ by our
assumption, so it is not identically zero and has only real zeros.
Lemma~\ref{lem:stripduality} now shows that $\phi(t + D)p$ has only real
zeros or vanishes identically for every real $t$. If $\phi(t) \neq 0$,
then \eqref{eqn:shiftedoperator}, \eqref{eqn:exponentialshift}, and
\eqref{eqn:quadratictest} give
\[
  [\phi(t + D)p](z)
  = \phi(t)\left[
    \left(z + \frac{\phi'(t)}{\phi(t)}\right)^{2}
    + s^{2} - \kappa_{\phi}(t)^{2}\right],
\]
and this polynomial has only real zeros if and only if
$s \leq \kappa_{\phi}(t)$. Hence $\kappa_{\phi}(t) \geq s$ for every $s$
with $0 < s < K$ and every real $t$ with $\phi(t) \neq 0$, and therefore
$\kappa_{\phi} \geq K$.
\end{proof}

The criterion is uniform in $u$ and $s$. It does not say that a single
quadratic factor of height $s \geq \kappa_{\phi}$ produces nonreal zeros.
For example, $\kappa_{\phi} = 1$ for $\phi(z) = \cos(z)$ by
Lemma~\ref{lem:cosine}, yet
\[
  (D^{2} + s^{2})\cos(z) = (s^{2} - 1)\cos(z)
\]
has only real zeros for every $s > 1$. For $s = 1$ this function is
identically zero, so it does not belong to $\LP$. This is how the
criterion detects that $\kappa_{\phi} < K$ for every $K > 1$. The
quantifier over all the quadratic factors of height less than $K$ is what
the following proof uses, where two quadratic factors are applied in
either order.

\begin{proof}[Proof of Theorem~\ref{thm:quadraticbound}(b)]
Suppose first that $s < \kappa_{\phi}/\sqrt{3}$. To test the function
$\psi$ against a second quadratic factor, we apply that factor to $\phi$
first. This is possible because the two factors commute. Let $u_{1}$ be
real, and let $0 \leq s_{1} < \kappa_{\phi}$. By part (a), the function
$\bigl((D - u_{1})^{2} + s_{1}^{2}\bigr)\phi$ belongs to $\LPone$, and its
Laguerre constant is at least $\kappa_{\phi}/\sqrt{3}$, which is greater
than $s$. Applying part (a) to this function and to the factor
$(D - u)^{2} + s^{2}$, we obtain
\[
  \bigl((D - u_{1})^{2} + s_{1}^{2}\bigr)\psi
  = \bigl((D - u)^{2} + s^{2}\bigr)
  \bigl((D - u_{1})^{2} + s_{1}^{2}\bigr)\phi \in \LPone.
\]
This holds for every real $u_{1}$ and every $s_{1}$ with
$0 \leq s_{1} < \kappa_{\phi}$. Since $\psi \in \LPone$ by part (a),
Lemma~\ref{lem:quadraticcriterion}, applied to $\psi$ with
$K = \kappa_{\phi}$, gives $\kappa_{\psi} \geq \kappa_{\phi}$.

It remains to consider $s = \kappa_{\phi}/\sqrt{3}$. Let $x$ be real. For
$0 \leq s < \kappa_{\phi}/\sqrt{3}$ we have shown that
$\kappa_{\psi} \geq \kappa_{\phi}$, and therefore
\[
  \psi'(x)^{2} - \psi(x)\psi''(x) \geq \kappa_{\phi}^{2}\psi(x)^{2},
\]
because $\kappa_{\psi}(x) \geq \kappa_{\phi}$ if $\psi(x) \neq 0$, and the
right side is $0$ if $\psi(x) = 0$. Since
$\psi = (D - u)^{2}\phi + s^{2}\phi$, both sides of this inequality are
continuous functions of $s$, so the inequality also holds for
$s = \kappa_{\phi}/\sqrt{3}$. For this value of $s$ the function $\psi$
belongs to $\LPone$ by part (a), and the inequality gives
$\kappa_{\psi}(x) \geq \kappa_{\phi}$ at every real $x$ with
$\psi(x) \neq 0$. Hence $\kappa_{\psi} \geq \kappa_{\phi}$.
\end{proof}

\subsection{Proof of Theorem~\ref{thm:thinstripreality}}
\label{subsec:thinstripproof}

We can now prove Theorem~\ref{thm:thinstripreality}. We apply the factors
of the polynomial to $\phi$ one at a time, and we then use
Lemma~\ref{lem:stripduality}.

\begin{proof}[Proof of Theorem~\ref{thm:thinstripreality}]
Let $p \in \mathcal{R}(\kappa_{\phi}/\sqrt{3})$. If $p$ is constant, then
$\phi(D)p = \phi(0)p$, which belongs to $\mathcal{R}(0) \cup \{0\}$. So
let $p$ have degree $m \geq 1$, and for $0 \leq h \leq 1$ let $p_{h}$ be
as in Lemma~\ref{lem:stripduality}. Let $x$ be real, and let
$q(z) = p_{h}(x + z)$, so that $p_{h}(x + D) = q(D)$. The zeros of the
real polynomial $q$ are the zeros of $p$ multiplied by $h$ and translated
by $-x$, so they lie in $S(\kappa_{\phi}/\sqrt{3})$. Thus the operator
$q(D)$ is the product of a nonzero real constant, of linear factors
$D - a$ with $a$ real, and of quadratic factors of height at most
$\kappa_{\phi}/\sqrt{3}$.

We show that $q(D)\phi \in \LPone$. Starting with $\phi$, we apply one
factor at a time. Suppose that the function $\psi$ obtained so far belongs
to $\LPone$ and satisfies $\kappa_{\psi} \geq \kappa_{\phi}$.
Theorem~\ref{thm:laguerreineq} gives the same assertions after a linear
factor. The height $s$ of a quadratic factor satisfies
$s \leq \kappa_{\phi}/\sqrt{3} \leq \kappa_{\psi}/\sqrt{3}$, so
Theorem~\ref{thm:quadraticbound}, applied to $\psi$, gives the same
assertions after a quadratic factor. By Lemma~\ref{lem:symmetries}(a),
multiplication by a nonzero real constant does not affect them. Hence
$q(D)\phi$ belongs to $\LPone$. In particular, the function
$p_{h}(x + D)\phi$ is not identically zero and has only real zeros, for
every real $x$ and every $h$ with $0 \leq h \leq 1$.
Lemma~\ref{lem:stripduality}, with $t = 0$, now shows that $\phi(D)p$ has
only real zeros or vanishes identically. This completes the proof of
Theorem~\ref{thm:thinstripreality}.
\end{proof}

\section{Proof of Theorem~\ref{thm:classificationentirefunctions} and the
constant \texorpdfstring{$\mu_{\phi}$}{mu}} \label{sec:mainproofandmu}

The quadratic test gives the lower bound in
Theorem~\ref{thm:classificationentirefunctions}, by
\eqref{eqn:quadraticlowerbound}. In this section we derive the upper bound
from Theorem~\ref{thm:thinstripreality} by three extensions, in the order
in which they are applied. First, the cosine operators extend
Theorem~\ref{thm:thinstripreality} from one thin strip to every strip
(\S\ref{subsec:everystrip}). Second, the Gaussian operator extends the
resulting bound from the functions in $\LPone$ to every function in $\LP$
(\S\ref{subsec:gaussian}). These two steps concern polynomials only.
Third, a strip bound that holds for the polynomials in $\mathcal{R}(r)$
holds on the natural domain $\LP^{\beta}(r)$
(\S\ref{subsec:naturaldomain}). We then prove
Theorem~\ref{thm:classificationentirefunctions}
(\S\ref{subsec:mainproof}), and we study the constant $\mu_{\phi}$ that
measures the narrowing uniformly in $r$ (\S\ref{subsec:mu}).

\subsection{From a thin strip to every strip} \label{subsec:everystrip}

We first recall the strip bound for the cosine operators.

\begin{proposition}[P\'olya, de Bruijn] \label{prop:cosineoperators}
  Let $a > 0$, let $\theta \in \R$, let $r \geq 0$, and let
  $p \in \mathcal{R}(r)$. Then
  \[
    [\cos(aD + \theta)p](z) = \tfrac{1}{2}\bigl(e^{i\theta}p(z + ia) + e^{-i\theta}p(z - ia)\bigr)
  \]
  belongs to
  $\mathcal{R}\bigl(\sqrt{(r^{2} - a^{2})_{+}}\,\bigr) \cup \{0\}$. If $p$
  has degree $n \geq 1$, then $\cos(aD + \theta)p$ has degree at least
  $n - 1$, and in particular it is not the zero polynomial.
\end{proposition}

P\'olya treated the case of real zeros with $\theta = 0$ in Hilfssatz~II
of~\cite[p.~316]{Polya1926}, and noted there that for polynomials it is a
special case of a theorem of Biehler. De
Bruijn~\cite[Thms.~3 and~5, pp.~201--202]{deBruijn1950} proved the strip
bound for every $\theta$. In these theorems the coefficients
$e^{i\theta}/2$ and $e^{-i\theta}/2$ may be any nonzero complex number and
its conjugate (see also~\cite[Thm.~1.6, p.~182]{BrandenChasse2017}). The
author proved the strip bound with $p$ replaced by any $f \in \LP(r)$ by
comparing the Weierstrass products of $f(z + ia)$ and
$f(z - ia)$~\cite[Lem.~3.3, pp.~6--8]{Cardon2026a}. The strip bound is
also the case $h = e^{i\theta}/2$ of the theorem of Br\"and\'en and Chasse
(Proposition~\ref{prop:bcrepresentation}). For the statement about the
degree, let $c_{n}$ be the leading coefficient of $p$. The coefficient of
$z^{n}$ in $\cos(aD + \theta)p$ is $c_{n}\cos(\theta)$. If
$\cos(\theta) = 0$, then $\sin(\theta) = \pm 1$, and the coefficient of
$z^{n - 1}$ is $-nac_{n}\sin(\theta) \neq 0$.

Suppose that $\phi(D)$ takes every polynomial in $\mathcal{R}(\delta)$ to
a polynomial with only real zeros or to the zero polynomial. If the zeros
of a polynomial lie in a wider strip, we can first apply
$\cos(aD + \theta)$ to bring them into $S(\delta)$. Since this operator
commutes with $\phi(D)$ on polynomials, we need to recognize the strip
that contains the zeros of a polynomial from the reality of the zeros of
its images under the cosine operators. The following converse to
Proposition~\ref{prop:cosineoperators} does this. Its proof uses the
argument of Levin's criterion for real
pairs~\cite[Thms.~4 and~4$'$, pp.~314--315]{Levin1980}. For a related
half-plane criterion, see Br\"and\'en and
Chasse~\cite[Lem.~3.7, p.~194]{BrandenChasse2017}.

\begin{lemma} \label{lem:cosineconverse}
  Let $q$ be a nonconstant real polynomial, and let $a > 0$. Then the
  zeros of $q$ lie in $S(a)$ if and only if $\cos(aD + \theta)q$ has only
  real zeros for every real $\theta$.
\end{lemma}

\begin{proof}
If the zeros of $q$ lie in $S(a)$, then
Proposition~\ref{prop:cosineoperators} with $r = a$ shows that each
polynomial $\cos(aD + \theta)q$ has only real zeros. Conversely, suppose
that $\cos(aD + \theta)q$ has only real zeros for every real $\theta$.
These polynomials are not identically zero, by
Proposition~\ref{prop:cosineoperators}.

We first show that $|q(z + ia)| \neq |q(z - ia)|$ for every nonreal $z$.
Suppose, by way of contradiction, that $|q(z + ia)| = |q(z - ia)|$ for
some nonreal $z$. Then there is a real $\theta$ such that
$e^{i\theta}q(z + ia) + e^{-i\theta}q(z - ia) = 0$. If both values of $q$
are $0$, every $\theta$ has this property, and otherwise we choose
$\theta$ with $e^{2i\theta} = -q(z - ia)/q(z + ia)$, which is possible
because the quotient has absolute value $1$. So the polynomial
$\cos(aD + \theta)q$ vanishes at the nonreal point $z$, which contradicts
the hypothesis.

It follows that the continuous function
$|q(z + ia)|^{2} - |q(z - ia)|^{2}$ has no zeros in the open upper
half-plane, which is connected. So this function has a constant sign
there. To determine the sign, let $Y > 0$ be larger than the imaginary
parts of all the zeros of $q$. For each zero $z_{0}$ of $q$,
\[
  |iY + ia - z_{0}|^{2} - |iY - ia - z_{0}|^{2}
  = 4a(Y - \im z_{0}) > 0.
\]
Multiplying over the zeros of $q$ gives $|q(iY + ia)| > |q(iY - ia)|$.
Hence $|q(z + ia)| > |q(z - ia)|$ for $\im z > 0$, and in particular
$q(z + ia) \neq 0$ for $\im z > 0$. So every zero of $q$ has imaginary
part at most $a$. Since $q$ is real, its zeros are symmetric about the
real axis, and they lie in $S(a)$.
\end{proof}

\begin{theorem}[From a thin strip to every strip] \label{thm:everystrip}
  Let $\phi \in \LP$ and $\delta \geq 0$. Suppose that
  \begin{equation} \label{eqn:thinreal}
    \phi(D)p \in \mathcal{R}(0) \cup \{0\}
    \qquad \text{for every } p \in \mathcal{R}(\delta).
  \end{equation}
  Then
  \[
    \phi(D)p \in \mathcal{R}\bigl(\sqrt{(r^{2} - \delta^{2})_{+}}\,\bigr) \cup \{0\}
  \]
  for every $r > 0$ and every $p \in \mathcal{R}(r)$.
\end{theorem}

\begin{proof}
Let $r > 0$, let $p \in \mathcal{R}(r)$, and write $q = \phi(D)p$. For
$r \leq \delta$ we have $p \in \mathcal{R}(\delta)$, and
\eqref{eqn:thinreal} gives $q \in \mathcal{R}(0) \cup \{0\}$. For
$r > \delta$, let $a = \sqrt{r^{2} - \delta^{2}}$, so that the cosine
operator $\cos(aD + \theta)$ takes $\mathcal{R}(r)$ into
$\mathcal{R}(\delta) \cup \{0\}$ for every real $\theta$
(Proposition~\ref{prop:cosineoperators}). Since the operators commute on
polynomials by \eqref{eqn:operatorproduct}, \eqref{eqn:thinreal} gives
\[
  \cos(aD + \theta)q = \phi(D)[\cos(aD + \theta)p] \in \mathcal{R}(0) \cup \{0\}.
\]
If $q$ is constant, then $q \in \mathcal{R}(a) \cup \{0\}$. If $q$ is not
constant, then the polynomials on the left are nonzero by
Proposition~\ref{prop:cosineoperators}, so they have only real zeros, and
Lemma~\ref{lem:cosineconverse} shows that the zeros of $q$ lie in $S(a)$.
This proves the theorem.
\end{proof}

\subsection{The Gaussian factor} \label{subsec:gaussian}

We next recall the strip bound for the Gaussian operators on polynomials.

\begin{proposition}[de Bruijn, Bleecker and Csordas] \label{prop:gaussianpoly}
  Let $\beta \geq 0$, let $r \geq 0$, and let $p \in \mathcal{R}(r)$. Then
  $e^{-\beta^{2}D^{2}/2}p$ belongs to
  $\mathcal{R}\bigl(\sqrt{(r^{2} - \beta^{2})_{+}}\,\bigr)$.
\end{proposition}

The cases $\beta = 0$ and $p$ constant are trivial. For $\beta > 0$ and a
nonconstant polynomial $p$, the bound for the zeros is the theorem of
Bleecker and Csordas~\cite[Thm.~3.2, p.~191]{BleeckerCsordas2001}, with
$t = \beta^{2}/2$ in their notation. The image is not the zero polynomial,
because the operator $e^{-\beta^{2}D^{2}/2}$ does not change the leading
coefficient of a polynomial. Bleecker and Csordas obtain $e^{-tD^{2}}$ as
the limit of the iterated cosine operators $\cos(\sqrt{2t/N}\,D)^{N}$ as
$N \to \infty$. This is the method by which de
Bruijn~\cite[Thm.~13, p.~205]{deBruijn1950} obtained the Gaussian bound
for Fourier integrals. For a proof on the natural domain by de Bruijn's
method, see~\cite[Lem.~3.4, pp.~8--9]{Cardon2026a}.

Let $\phi \in \LP$ have Gaussian parameter $\beta$, and write
$\phi(z) = e^{-\beta^{2}z^{2}/2}\phi_{1}(z)$ with $\phi_{1} \in \LPone$,
as in Theorem~\ref{thm:classificationentirefunctions}. By
\eqref{eqn:operatorproduct}, for every polynomial $p$ we have
\[
  \phi(D)p = e^{-\beta^{2}D^{2}/2}\bigl[\phi_{1}(D)p\bigr].
\]
So on polynomials the operator $\phi(D)$ is the operator $\phi_{1}(D)$
followed by the Gaussian operator. Let $r \geq 0$ and $\rho \geq 0$, and
suppose that $\phi_{1}(D)p \in \mathcal{R}(\rho) \cup \{0\}$ for every
$p \in \mathcal{R}(r)$. Then Proposition~\ref{prop:gaussianpoly} gives
\begin{equation} \label{eqn:gaussianfactorbound}
  \phi(D)p \in \mathcal{R}\bigl(\sqrt{(\rho^{2} - \beta^{2})_{+}}\,\bigr) \cup \{0\}
  \qquad \text{for every } p \in \mathcal{R}(r).
\end{equation}
Thus the Gaussian factor of $\phi$ contributes its full $\beta^{2}$ to the
upper bound in \eqref{eqn:gaussianfactorbound}, whatever the zeros of
$\phi$ are.

\subsection{From polynomials to the natural domain}
\label{subsec:naturaldomain}

The bounds of \S\ref{subsec:everystrip} and \S\ref{subsec:gaussian}
concern polynomials. We now show that the smallest strip that contains the
zeros of the nonzero images $\phi(D)f$ with $f \in \LP^{\beta}(r)$ is
determined by the polynomials in $\mathcal{R}(r)$. For this we approximate
$f$ by the partial products of its representation
\eqref{eqn:weierstrassextended}, and we need a bound for the growth of
these partial products that does not depend on their length.

\begin{lemma} \label{lem:partialproducts}
  Let $r \geq 0$, and let $f \in \LP(r)$ have Gaussian parameter $\gamma$
  and the representation \eqref{eqn:weierstrassextended}. For $n \geq 1$
  let
  \[
    t_{n} = \alpha + \sum_{|\alpha_{k}| \leq n}\frac{1}{\alpha_{k}}
    \quad\text{and}\quad
    q_{n}(z) = cz^{m}\Bigl(1 - \frac{\gamma^{2}z^{2}}{2n}\Bigr)^{n}
    \prod_{|\alpha_{k}| \leq n}\Bigl(1 - \frac{z}{\alpha_{k}}\Bigr),
  \]
  and let $f_{n}(z) = e^{t_{n}z}q_{n}(z)$. Then $t_{n}$ is real,
  $q_{n} \in \mathcal{R}(r)$, and $f_{n} \to f$ uniformly on compact sets.
  Furthermore, for every $b > \gamma$ there is a constant $C_{b}$ such
  that
  \[
    |f_{n}(z)| \leq C_{b}e^{b^{2}|z|^{2}/2}
    \quad\text{and}\quad
    |f(z)| \leq C_{b}e^{b^{2}|z|^{2}/2}
  \]
  for every $n \geq 1$ and every complex number $z$.
\end{lemma}

\begin{proof}
Conjugate zeros of $f$ occur together and have the same absolute value, so
$t_{n}$ is real and $q_{n}$ is a real polynomial. Each zero of $q_{n}$ is
a zero of $f$ or is real, so $q_{n} \in \mathcal{R}(r)$. We have
\[
  f_{n}(z) = cz^{m}e^{\alpha z}\Bigl(1 - \frac{\gamma^{2}z^{2}}{2n}\Bigr)^{n}
  \prod_{|\alpha_{k}| \leq n}\Bigl(1 - \frac{z}{\alpha_{k}}\Bigr)e^{z/\alpha_{k}}.
\]
The canonical products converge uniformly on compact
sets~\cite[Eq.~(1.15), pp.~7--8]{Levin1980}, as do the Gaussian
approximants $(1 - \gamma^{2}z^{2}/(2n))^{n}$. Thus $f_{n} \to f$
uniformly on compact sets.

Let $b > \gamma$, and choose $M$ so that
$\sum_{|\alpha_{k}| > M}|\alpha_{k}|^{-2} < b^{2} - \gamma^{2}$. The
inequality $|1 - u|^{2} \leq e^{-2\re u + |u|^{2}}$ gives
$|(1 - u)e^{u}| \leq e^{|u|^{2}/2}$ for the factors with
$|\alpha_{k}| > M$. The Gaussian approximants are bounded by
$e^{\gamma^{2}|z|^{2}/2}$. The finitely many remaining factors, together
with $cz^{m}e^{\alpha z}$, are bounded by a polynomial in $|z|$ times a
real exponential in $|z|$, uniformly in $n$. The strict inequality in the
choice of $M$ absorbs this last bound into $C_{b}e^{b^{2}|z|^{2}/2}$ after
multiplication. The bound also holds for $f$ by passage to the limit.
\end{proof}

The partial products $f_{n}$ are polynomials in $\mathcal{R}(r)$
multiplied by real exponentials. The operator $\phi(D)$ acts on such
functions through \eqref{eqn:exponentialshift}. Let $t$ be real, and let
$p \in \mathcal{R}(r)$. The function $e^{tz}p(z)$ belongs to $\LPone(r)$
by Definitions~\ref{def:extendedLPclass} and~\ref{def:domainclasses},
since the finitely many factors of $p$ can be written in the form
\eqref{eqn:weierstrassextended} with their exponential factors absorbed
into a real exponential. By \eqref{eqn:exponentialshift}, the function
$\phi(D)[e^{tz}p(z)]$ and the real polynomial $\phi(t + D)p$ have the same
zeros. Hence, for $\rho \geq 0$,
\begin{equation} \label{eqn:shiftequivalence}
  \phi(D)\bigl[e^{tz}p(z)\bigr] \in \LP(\rho) \cup \{0\}
  \quad\Longleftrightarrow\quad
  \phi(t + D)p \in \mathcal{R}(\rho) \cup \{0\}.
\end{equation}

\begin{theorem}[Polynomial testing] \label{thm:polytesting}
  Let $\phi \in \LP$ have Gaussian parameter $\beta$, and let $r \geq 0$
  and $\rho \geq 0$. The following are equivalent.
  \begin{enumerate}
    \item[(a)] $\phi(D)p \in \mathcal{R}(\rho) \cup \{0\}$ for every
      $p \in \mathcal{R}(r)$.
    \item[(b)] $\phi(t + D)p \in \mathcal{R}(\rho) \cup \{0\}$ for every
      real $t$ and every $p \in \mathcal{R}(r)$.
    \item[(c)] $\phi(D)f \in \LP(\rho) \cup \{0\}$ for every
      $f \in \LP^{\beta}(r)$.
  \end{enumerate}
  In particular, for $r > 0$ the number $\rho_{\phi,\min}(r)$ of
  Definition~\ref{def:basicnotions}(h), which is the smallest number
  $\rho \geq 0$ for which (a) holds, is also the smallest number
  $\rho \geq 0$ for which (c) holds.
\end{theorem}

\begin{proof}
Since each $p \in \mathcal{R}(r)$ has Gaussian parameter $0$ and
$\phi(D)p$ is a polynomial, (c) implies (a). We prove that (b) implies (c)
by approximating $f$ by functions of the form $e^{tz}q(z)$.
Lemma~\ref{lem:exponentiallimit} will then show that (a) implies (b).

Suppose that (b) holds, and let $f \in \LP^{\beta}(r)$ have Gaussian
parameter $\gamma$. Let $f_{n}(z) = e^{t_{n}z}q_{n}(z)$ be the functions
of Lemma~\ref{lem:partialproducts}, in which $t_{n}$ is real and
$q_{n} \in \mathcal{R}(r)$. Then $f_{n} \to f$ uniformly on compact sets,
and for every $b > \gamma$ there is a common bound
$|f_{n}(z)| \leq C_{b}e^{b^{2}|z|^{2}/2}$. Applied to $\phi$, the same
lemma gives $|\phi(w)| \leq C_{a}e^{a^{2}|w|^{2}/2}$ for every
$a > \beta$.

We now use $\beta\gamma < 1$ to choose $a > \beta$ and $b > \gamma$ with
$ab < 1$. For $|z| \leq R$, the common bound holds for $f_{n}(z + \zeta)$
with $|\zeta|$ in the exponent and a constant depending on $R$. To see
this, take $\gamma < b' < b$. Then
$(b')^{2}(R + |\zeta|)^{2} - b^{2}|\zeta|^{2}$ is bounded above. Cauchy's
estimates~\cite[Eq.~(25), p.~122]{Ahlfors1979} on circles of radii
$R_{1},R_{2} > 0$ give
\[
  \frac{|\phi^{(k)}(0)f_{n}^{(k)}(z)|}{k!}
  \leq C_{R}k!\,
  \frac{e^{a^{2}R_{1}^{2}/2}}{R_{1}^{k}}\,
  \frac{e^{b^{2}R_{2}^{2}/2}}{R_{2}^{k}}.
\]
Taking $R_{1} = \sqrt{k}/a$ and $R_{2} = \sqrt{k}/b$ for $k \geq 1$ gives
$C_{R}k!(eab/k)^{k}$. The ratio of successive majorants tends to $ab < 1$.
Since each derivative of $f_{n}$ converges uniformly on compact sets to
the corresponding derivative of $f$, we may pass to the limit in the
series. This is the convergence argument of
Levin~\cite[Eqns.~(9.16)--(9.17), p.~360]{Levin1980}. Thus
$\phi(D)f_{n} \to \phi(D)f$ uniformly on compact sets. By (b) and
\eqref{eqn:shiftequivalence}, each $\phi(D)f_{n}$ belongs to
$\LP(\rho) \cup \{0\}$, which is closed under uniform limits on compact
sets. This proves (c).

Finally, suppose that (a) holds, let $t$ be real, and let
$p \in \mathcal{R}(r)$. For every positive integer $N$ the polynomial
$(1 + tz/N)^{N}p(z)$ belongs to $\mathcal{R}(r)$, so its image under
$\phi(D)$ belongs to $\mathcal{R}(\rho) \cup \{0\}$ by (a). By
Lemma~\ref{lem:exponentiallimit}, these images converge uniformly on
compact sets to $\phi(D)[e^{tz}p(z)]$ as $N \to \infty$. Since
$\LP(\rho) \cup \{0\}$ is closed under uniform limits on compact sets, the
function $\phi(D)[e^{tz}p(z)]$ belongs to $\LP(\rho) \cup \{0\}$, and
\eqref{eqn:shiftequivalence} gives (b). The last assertion follows from
the equivalence of (a) and (c). This proves the theorem.
\end{proof}

\subsection{Proof of Theorem~\ref{thm:classificationentirefunctions}}
\label{subsec:mainproof}

We can now prove Theorem~\ref{thm:classificationentirefunctions}. Each of
the three extensions is used once.

\begin{proof}[Proof of Theorem~\ref{thm:classificationentirefunctions}]
The first assertion is the last assertion of
Theorem~\ref{thm:polytesting}. The lower bound is
\eqref{eqn:quadraticlowerbound}, written with \eqref{eqn:kappasplit}. For
the upper bound we first consider $\phi_{1}$, whose Gaussian parameter is
$0$. We show that
\begin{equation} \label{eqn:genusonebound}
  \phi_{1}(D)p \in \mathcal{R}\Bigl(\sqrt{\bigl(r^{2} - \kappa_{\phi_{1}}^{2}/3\bigr)_{+}}\,\Bigr) \cup \{0\}
\end{equation}
for every $r > 0$ and every $p \in \mathcal{R}(r)$. If
$\kappa_{\phi_{1}} > 0$, then Theorem~\ref{thm:thinstripreality} says that
$\phi_{1}$ satisfies \eqref{eqn:thinreal} with
$\delta = \kappa_{\phi_{1}}/\sqrt{3}$, and Theorem~\ref{thm:everystrip}
gives \eqref{eqn:genusonebound}. If $\kappa_{\phi_{1}} = 0$, then
\eqref{eqn:genusonebound} says that
$\phi_{1}(D)p \in \mathcal{R}(r) \cup \{0\}$, which holds by
Proposition~\ref{prop:operatordomain}(b).

Now let $r > 0$. By \eqref{eqn:genusonebound}, the hypothesis of
\eqref{eqn:gaussianfactorbound} holds with
$\rho^{2} = (r^{2} - \kappa_{\phi_{1}}^{2}/3)_{+}$. Since
$(u_{+} - \beta^{2})_{+} = (u - \beta^{2})_{+}$ for real $u$,
\eqref{eqn:gaussianfactorbound} gives
\[
  \phi(D)p \in \mathcal{R}\Bigl(\sqrt{\bigl(r^{2} - \beta^{2} - \kappa_{\phi_{1}}^{2}/3\bigr)_{+}}\,\Bigr) \cup \{0\}
\]
for every $p \in \mathcal{R}(r)$. By Definition~\ref{def:basicnotions}(h),
$\rho_{\phi,\min}(r)$ is the smallest number $\rho \geq 0$ such that
$\phi(D)p \in \mathcal{R}(\rho) \cup \{0\}$ for every
$p \in \mathcal{R}(r)$. Hence
\[
  \rho_{\phi,\min}(r)
  \leq \sqrt{\Bigl(r^{2} - \beta^{2} - \frac{\kappa_{\phi_{1}}^{2}}{3}\Bigr)_{+}},
\]
which is the upper bound stated in the theorem. If $\kappa_{\phi} > 0$,
the upper bound is less than $r$ for every $r > 0$ by
\eqref{eqn:kappasplit}, and $\phi(D)$ is a CZSDO. If $\kappa_{\phi} = 0$,
the lower bound is $r$, and $\phi(D)$ is not a CZSDO. This completes the
proof of Theorem~\ref{thm:classificationentirefunctions}. The second and
third assertions of this theorem are
Theorem~\ref{thm:classificationpolynomials}, which is therefore proved as
well.
\end{proof}

The same argument applies to any bound for $\phi_{1}$. By
Definition~\ref{def:basicnotions}(h), the hypothesis of
\eqref{eqn:gaussianfactorbound} holds with
$\rho = \rho_{\phi_{1},\min}(r)$, and the conclusion then gives
\[
  \rho_{\phi,\min}(r)^{2}
  \leq \bigl(\rho_{\phi_{1},\min}(r)^{2} - \beta^{2}\bigr)_{+}
\]
for every $\phi \in \LP$ and every $r > 0$.

\subsection{The constant \texorpdfstring{$\mu_{\phi}$}{mu}}
\label{subsec:mu}

The quadratic test subtracts a constant from $r^{2}$ until the zeros reach
the real axis, and both bounds in
Theorem~\ref{thm:classificationentirefunctions} have this form. This
suggests asking for the largest constant that can be subtracted for every
$r$.

\begin{definition} \label{def:mu}
  Let $\phi \in \LP$. We let $\mu_{\phi}$ be the largest number
  $\delta \geq 0$ such that
  \begin{equation} \label{eqn:mucondition}
    \rho_{\phi,\min}(r) \leq \sqrt{(r^{2} - \delta^{2})_{+}}
    \qquad \text{for every } r > 0.
  \end{equation}
\end{definition}

Such a largest number exists. The number $\delta = 0$ satisfies
\eqref{eqn:mucondition}, because $\rho_{\phi,\min}(r) \leq r$. For each
$r$ the right side of \eqref{eqn:mucondition} is a continuous function of
$\delta$ that does not increase with $\delta$. So the numbers
$\delta \geq 0$ that satisfy \eqref{eqn:mucondition} form an interval that
contains $0$ and contains its supremum if the supremum is finite. By
\eqref{eqn:quadraticlowerbound}, each of these numbers satisfies
$\sqrt{(r^{2} - \kappa_{\phi}^{2})_{+}} \leq \sqrt{(r^{2} - \delta^{2})_{+}}$
for every $r > 0$, and taking $r > \max\{\kappa_{\phi}, \delta\}$ gives
$\delta \leq \kappa_{\phi}$. Hence the supremum is finite, and it is the
largest number that satisfies \eqref{eqn:mucondition}. It follows that a
number $\delta \geq 0$ satisfies \eqref{eqn:mucondition} if and only if
$\delta \leq \mu_{\phi}$, and that $0 \leq \mu_{\phi} \leq \kappa_{\phi}$.

The following corollary of Theorems~\ref{thm:everystrip}
and~\ref{thm:polytesting} describes $\mu_{\phi}$ in terms of polynomials
and in terms of one thin strip.

\begin{corollary} \label{cor:mu}
  Let $\phi \in \LP$ have Gaussian parameter $\beta$, and let
  $\delta \geq 0$. The following are equivalent.
  \begin{enumerate}
    \item[(a)] $\delta \leq \mu_{\phi}$.
    \item[(b)]
      $\phi(D)p \in \mathcal{R}\bigl(\sqrt{(r^{2} - \delta^{2})_{+}}\,\bigr) \cup \{0\}$
      for every $r > 0$ and every $p \in \mathcal{R}(r)$.
    \item[(c)] $\phi(D)p \in \mathcal{R}(0) \cup \{0\}$ for every
      $p \in \mathcal{R}(\delta)$.
    \item[(d)] $\phi(D)f \in \LP \cup \{0\}$ for every
      $f \in \LP^{\beta}(\delta)$.
  \end{enumerate}
  In particular,
  \begin{equation} \label{eqn:thininterpretation}
    \mu_{\phi}
    = \max\bigl\{\delta \geq 0 \colon \phi(D)f \in \LP \cup \{0\}
    \text{ for every } f \in \LP^{\beta}(\delta)\bigr\}.
  \end{equation}
\end{corollary}

\begin{proof}
As noted after Definition~\ref{def:mu}, (a) holds if and only if $\delta$
satisfies \eqref{eqn:mucondition}. By
Definition~\ref{def:basicnotions}(h), the inequality in
\eqref{eqn:mucondition} holds for a given $r > 0$ if and only if
$\phi(D)p \in \mathcal{R}\bigl(\sqrt{(r^{2} - \delta^{2})_{+}}\,\bigr) \cup \{0\}$
for every $p \in \mathcal{R}(r)$. So (a) and (b) are equivalent. If (b)
holds and $\delta > 0$, then taking $r = \delta$ gives (c), and for
$\delta = 0$ the statement (c) holds by
Proposition~\ref{prop:operatordomain}(b). Conversely, (c) is the
hypothesis \eqref{eqn:thinreal} of Theorem~\ref{thm:everystrip}, and the
conclusion of that theorem is (b). The equivalence of (c) and (d) is
Theorem~\ref{thm:polytesting} with $r = \delta$ and $\rho = 0$. Finally,
\eqref{eqn:thininterpretation} is the equivalence of (a) and (d).
\end{proof}

We next record a product rule that is used in the examples. Since
Corollary~\ref{cor:mu}(b) concerns polynomials only, the two factors may
have arbitrary Gaussian parameters.

\begin{lemma} \label{lem:productmu}
  Let $\phi$ and $\psi$ be functions in $\LP$. Then
  $\mu_{\phi\psi}^{2} \geq \mu_{\phi}^{2} + \mu_{\psi}^{2}$.
\end{lemma}

\begin{proof}
Let $r > 0$ and $p \in \mathcal{R}(r)$, and let $q = \phi(D)p$. By
Corollary~\ref{cor:mu}(b) for $\phi$, we have
$q \in \mathcal{R}(\rho) \cup \{0\}$ with
$\rho = \sqrt{(r^{2} - \mu_{\phi}^{2})_{+}}$. If $q$ is the zero
polynomial, then so is $\psi(D)q$. Otherwise $\psi(D)q$ belongs to
$\mathcal{R}\bigl(\sqrt{(\rho^{2} - \mu_{\psi}^{2})_{+}}\,\bigr) \cup \{0\}$,
by Corollary~\ref{cor:mu}(b) for $\psi$ when $\rho > 0$ and by
Proposition~\ref{prop:operatordomain}(b) when $\rho = 0$. We have
$(\phi\psi)(D)p = \psi(D)q$ by \eqref{eqn:operatorproduct}, and
$(\rho^{2} - \mu_{\psi}^{2})_{+} = (r^{2} - \mu_{\phi}^{2} - \mu_{\psi}^{2})_{+}$.
So the function $\phi\psi$ satisfies the statement (b) of
Corollary~\ref{cor:mu} with
$\delta^{2} = \mu_{\phi}^{2} + \mu_{\psi}^{2}$, and that corollary gives
$\mu_{\phi\psi}^{2} \geq \mu_{\phi}^{2} + \mu_{\psi}^{2}$.
\end{proof}

For the Gaussian function the two bounds of
Theorem~\ref{thm:classificationentirefunctions} coincide. This gives the
strip bound for the Gaussian operators on the natural domain, with the
exact half-width. The references for this bound were given after
Proposition~\ref{prop:gaussianpoly}.

\begin{corollary} \label{cor:gaussian}
  Let $\beta \geq 0$ and $r > 0$. Then
  \[
    e^{-\beta^{2}D^{2}/2}f
    \in \LP\bigl(\sqrt{(r^{2} - \beta^{2})_{+}}\,\bigr) \cup \{0\}
  \]
  for every $f \in \LP^{\beta}(r)$. Furthermore,
  $\rho_{\phi,\min}(r) = \sqrt{(r^{2} - \beta^{2})_{+}}$ and
  $\mu_{\phi} = \beta$ for $\phi(z) = e^{-\beta^{2}z^{2}/2}$.
\end{corollary}

\begin{proof}
Let $\phi(z) = e^{-\beta^{2}z^{2}/2}$. By \eqref{eqn:kappadef},
$\kappa_{\phi}(x) = \beta$ for every real $x$, so $\kappa_{\phi} = \beta$.
In Theorem~\ref{thm:classificationentirefunctions} we have $\phi_{1} = 1$
and $\kappa_{\phi_{1}} = 0$, so both bounds are equal to
$\sqrt{(r^{2} - \beta^{2})_{+}}$. Hence
$\rho_{\phi,\min}(r) = \sqrt{(r^{2} - \beta^{2})_{+}}$ for every $r > 0$.
This gives the first statement by Theorem~\ref{thm:polytesting}. A number
$\delta \geq 0$ satisfies \eqref{eqn:mucondition} if and only if
$\delta \leq \beta$, so $\mu_{\phi} = \beta$.
\end{proof}

\begin{corollary} \label{cor:mubounds}
  Let $\phi \in \LP$ have Gaussian parameter $\beta$, and write
  $\phi(z) = e^{-\beta^{2}z^{2}/2}\phi_{1}(z)$, where
  $\phi_{1} \in \LPone$. Then
  \[
    \frac{\kappa_{\phi}}{\sqrt{3}}
    \leq \sqrt{\beta^{2} + \frac{\kappa_{\phi_{1}}^{2}}{3}}
    \leq \mu_{\phi} \leq \kappa_{\phi}.
  \]
\end{corollary}

\begin{proof}
The upper bound of Theorem~\ref{thm:classificationentirefunctions} says
that $\delta = \sqrt{\beta^{2} + \kappa_{\phi_{1}}^{2}/3}$ satisfies
\eqref{eqn:mucondition}, which gives the middle inequality. The first
inequality follows from \eqref{eqn:kappasplit} and $\beta^{2} \geq 0$, and
the last was proved after Definition~\ref{def:mu}.
\end{proof}

By Corollary~\ref{cor:mu}, it follows that $\phi(D)f$ has only real zeros
or vanishes identically for every $f \in \LP^{\beta}(\delta)$ with
$0 \leq \delta \leq \sqrt{\beta^{2} + \kappa_{\phi_{1}}^{2}/3}$. Thus the
quadratic test decides whether $\mu_{\phi}$ is positive. How closely
$\kappa_{\phi}$ estimates $\mu_{\phi}$ is a different question, to which
we return in \S\ref{sec:narrowing}.

\section{The condition \texorpdfstring{$\kappa_{\phi} > 0$}{kappa > 0} and
the zeros of \texorpdfstring{$\phi$}{phi}}
\label{sec:kappaandzeros}

What does the condition $\kappa_{\phi} > 0$ say about the zeros of $\phi$?
A Gaussian factor contributes $\beta^{2}$ at every real point. When the
Gaussian parameter is $0$, \eqref{eqn:kappadef} says that every real point
that is not a zero of $\phi$ must be close to enough zeros, counted with
multiplicity. Bounded gaps between the zeros are sufficient
(\S\ref{subsec:boundedgaps}), and positive lower density of the zeros is
necessary (\S\ref{subsec:density}). Neither condition is both necessary
and sufficient. In particular, an example with arbitrarily long gaps and
large multiplicities satisfies $\kappa_{\phi} > 0$
(\S\ref{subsec:multiplicities}). This example gives an operator outside
the class described by the representation of Br\"and\'en and Chasse
(\S\ref{subsec:bcrepresentation}). For the Bessel functions $J_{n}$ we
obtain explicit bounds from their differential equation
(\S\ref{subsec:bessel}).

\subsection{Bounded gaps} \label{subsec:boundedgaps}

We say that the zeros of $\phi$ have \textit{bounded gaps} if there is a
number $L > 0$ such that every closed real interval of length $L$ contains
a zero of $\phi$, and that they have \textit{arbitrarily long gaps}
otherwise. If each closed interval of length $L$ contains a zero, then the
nearest zero to $x$ has distance at most $L/2$, and its contribution to
\eqref{eqn:kappadef} alone is at least $4/L^{2}$. The following theorem
improves this estimate by taking account of all the zeros and their
multiplicities.

\begin{theorem} \label{thm:boundedgaps}
  Let $\phi \in \LP$, write $\phi(z) = e^{-\beta^{2}z^{2}/2}\phi_{1}(z)$
  with $\beta \geq 0$ and $\phi_{1} \in \LPone$, let $L > 0$, and let $N$
  be a positive integer. Suppose that every closed real interval of length
  $L$ contains at least $N$ zeros of $\phi$, counted with multiplicity.
  Then
  \[
    \kappa_{\phi_{1}}^{2} \geq \frac{N\pi^{2}}{L^{2}}.
  \]
  Consequently $\mu_{\phi}^{2} \geq \beta^{2} + N\pi^{2}/(3L^{2})$. In
  particular, if every closed real interval of length $L$ contains a zero
  of $\phi$, then
  \[
    \phi(D)f
    \in \LP\Bigl(\sqrt{\Bigl(r^{2} - \beta^{2} - \frac{\pi^{2}}{3L^{2}}\Bigr)_{+}}\,\Bigr)
    \cup \{0\}
  \]
  for every $r > 0$ and every $f \in \LP^{\beta}(r)$, and $\phi(D)$ is a
  CZSDO. Hence, if $\kappa_{\phi} = 0$, then $\beta = 0$ and the zeros of
  $\phi$ have arbitrarily long gaps.
\end{theorem}

\begin{proof}
The zeros of $\phi_{1}$ are the zeros of $\phi$. Since every closed
interval of length $L$ contains one of them, they are unbounded above and
below. List all the zeros, including any at $0$, with their multiplicities
as a nondecreasing sequence $(x_{j})_{j \in \Z}$. Then
$x_{j + N} - x_{j} \leq L$ for every $j$, because otherwise a closed
interval of length $L$ placed inside the open interval
$(x_{j}, x_{j + N})$ would contain at most the $N - 1$ zeros
$x_{j + 1}, \ldots, x_{j + N - 1}$.

Let $x$ be real with $\phi(x) \neq 0$, and let $i$ be an integer with
$0 \leq i < N$. The zeros $x_{i + kN}$ with $k \in \Z$ form a
nondecreasing sequence, unbounded above and below, in which consecutive
terms differ by at most $L$. Let $a$ and $b$ be the distances from $x$ to
the nearest terms of this sequence to the left and to the right of $x$, so
that $a + b \leq L$. The terms to the left of $x$ are then at distances at
most $a, a + L, a + 2L, \ldots$ from $x$, and the terms to the right at
distances at most $b, b + L, b + 2L, \ldots$. Since $t \mapsto t^{-2}$ is
convex on $(0, \infty)$, we have
\[
  \frac{1}{(a + kL)^{2}} + \frac{1}{(b + kL)^{2}}
  \geq \frac{2}{((a + b)/2 + kL)^{2}}
  \geq \frac{2}{(L/2 + kL)^{2}}
  = \frac{8}{L^{2}} \cdot \frac{1}{(2k + 1)^{2}}
\]
for every integer $k \geq 0$. Summing over $k$ and using
$\sum_{k \geq 0}(2k + 1)^{-2} = \pi^{2}/8$, we find that the zeros in this
sequence contribute at least $\pi^{2}/L^{2}$ to the sum
\eqref{eqn:kappadef} for $\phi_{1}$, in which $\beta = 0$. Adding the
contributions of the $N$ sequences gives
$\kappa_{\phi_{1}}(x)^{2} \geq N\pi^{2}/L^{2}$, and taking the infimum
over $x$ proves the bound for $\kappa_{\phi_{1}}^{2}$.

By Corollary~\ref{cor:mubounds}, we have
$\mu_{\phi}^{2} \geq \beta^{2} + \kappa_{\phi_{1}}^{2}/3 \geq \beta^{2} + N\pi^{2}/(3L^{2})$.
In the case $N = 1$, the number
$\delta = \sqrt{\beta^{2} + \pi^{2}/(3L^{2})}$ therefore satisfies
\eqref{eqn:mucondition}. This gives the strip bound by
Theorem~\ref{thm:polytesting}, and the resulting half-width is smaller
than $r$ for every $r > 0$. Finally, if $\kappa_{\phi} = 0$, then
$\beta = 0$ by \eqref{eqn:kappasplit}. If every closed real interval of
some length $L > 0$ contained a zero, the first part with $N = 1$ would
give $\kappa_{\phi} \geq \kappa_{\phi_{1}} \geq \pi/L > 0$. Hence for
every $L > 0$ some closed real interval of length $L$ contains no zero of
$\phi$. This proves the theorem.
\end{proof}

The bound for $\kappa_{\phi_{1}}^{2}$ in Theorem~\ref{thm:boundedgaps} is
sharp. For $\phi(z) = \cos(\pi z/L)^{N}$ every closed real interval of
length $L$ contains a zero of $\cos(\pi z/L)$, of multiplicity $N$ for
$\phi$, and by Lemma~\ref{lem:cosine} and \eqref{eqn:productkappa},
$\kappa_{\phi}(x)^{2} = N\pi^{2}L^{-2}\sec^{2}(\pi x/L)$, so
$\kappa_{\phi}^{2} = N\pi^{2}/L^{2}$. Also $\mu_{\phi} = \kappa_{\phi}$
for this function. To see this, note that $\mu_{\cos(\pi z/L)} \geq \pi/L$
by Proposition~\ref{prop:cosineoperators} and Corollary~\ref{cor:mu}.
Lemma~\ref{lem:productmu} then gives
$\mu_{\phi}^{2} \geq N\pi^{2}/L^{2} = \kappa_{\phi}^{2}$, while
$\mu_{\phi} \leq \kappa_{\phi}$ by Corollary~\ref{cor:mubounds}.

\subsection{Density of the zeros} \label{subsec:density}

Bounded gaps between the zeros are sufficient for $\kappa_{\phi} > 0$. In
the other direction, the criterion $\kappa_{\phi} > 0$ forces the zeros of
a function with Gaussian parameter $0$ to have positive lower density.
This explains the necessary condition
of~\cite[Thm.~1.6, p.~408]{Cardon2015}. To obtain the best possible bound
for the lower density, we use the following theorem of Ambrus, Ball, and
Erd\'elyi~\cite[Thm.\ and Eq.~(1.9), p.~239]{AmbrusBallErdelyi2013} on
points of the unit circle.

\begin{proposition}[Ambrus-Ball-Erd\'elyi] \label{prop:unitcircle}
  Let $N$ be a positive integer, and let $w_{1}, \ldots, w_{N}$ be complex
  numbers of absolute value $1$, which need not be distinct. Then there is
  a complex number $w$ of absolute value $1$ such that
  \[
    \sum_{j = 1}^{N}\frac{1}{|w - w_{j}|^{2}} \leq \frac{N^{2}}{4}.
  \]
\end{proposition}

\begin{theorem} \label{thm:density}
  Let $\phi \in \LPone$ satisfy $\kappa_{\phi} > 0$, let $\alpha_{k}$ be
  as in \eqref{eqn:weierstrass}, and for $R > 0$ let $n(R)$ be the number
  of zeros of $\phi$ in $[-R, R]$, counted with multiplicity. Then
  \begin{equation} \label{eqn:densityexplicit}
    \kappa_{\phi}^{2}
    \leq \Bigl(\frac{\pi\,n(R)}{2(1 - \varepsilon)R}\Bigr)^{2}
    + \frac{1}{\varepsilon^{2}}\sum_{|\alpha_{k}| > R}\frac{1}{\alpha_{k}^{2}}
  \end{equation}
  for every $R > 0$ and every $\varepsilon$ with $0 < \varepsilon < 1$.
  Consequently
  \[
    \liminf_{R \to \infty}\frac{n(R)}{R} \geq \frac{2}{\pi}\,\kappa_{\phi}.
  \]
  The constant $2/\pi$ cannot be replaced by a larger number.
\end{theorem}

\begin{proof}
We look for a real point at which the zeros of $\phi$ in $[-R, R]$
contribute little to the sum \eqref{eqn:kappadef}, and
Proposition~\ref{prop:unitcircle} provides such a point. Let $R > 0$ and
$0 < \varepsilon < 1$, and let $N = n(R)$. If $N = 0$, then $0$ is not a
zero of $\phi$ and every $\alpha_{k}$ satisfies $|\alpha_{k}| > R$, so
\eqref{eqn:kappadef} with $\beta = 0$ gives
$\kappa_{\phi}^{2} \leq \kappa_{\phi}(0)^{2} = \sum_{|\alpha_{k}| > R}\alpha_{k}^{-2}$,
and \eqref{eqn:densityexplicit} holds.

Suppose that $N \geq 1$. Let $x_{1}, \ldots, x_{N}$ be the zeros of $\phi$
in $[-R, R]$, repeated according to multiplicity, let
$A = (1 - \varepsilon)R$, and let $w_{j} = e^{i\pi x_{j}/A}$ for
$1 \leq j \leq N$. Every complex number of absolute value $1$ has the form
$e^{i\pi x/A}$ with $-A \leq x \leq A$. So by
Proposition~\ref{prop:unitcircle} there is a real number $x$ with
$-A \leq x \leq A$ such that the point $w = e^{i\pi x/A}$ satisfies
\[
  \sum_{j = 1}^{N}\frac{1}{|w - w_{j}|^{2}} \leq \frac{N^{2}}{4}.
\]
In particular, $w \neq w_{j}$ and therefore $x \neq x_{j}$ for every $j$.
For real numbers $u$ and $v$ we have
$|e^{iu} - e^{iv}| = 2|\sin((u - v)/2)| \leq |u - v|$. Hence
$|w - w_{j}| \leq \pi|x - x_{j}|/A$, and
\[
  \sum_{j = 1}^{N}\frac{1}{(x - x_{j})^{2}}
  \leq \frac{\pi^{2}}{A^{2}}\sum_{j = 1}^{N}\frac{1}{|w - w_{j}|^{2}}
  \leq \Bigl(\frac{\pi N}{2A}\Bigr)^{2}.
\]
Every other zero of $\phi$ is a number $\alpha_{k}$ with
$|\alpha_{k}| > R$, and it satisfies
\[
  |x - \alpha_{k}| \geq |\alpha_{k}| - A
  > |\alpha_{k}| - (1 - \varepsilon)|\alpha_{k}|
  = \varepsilon|\alpha_{k}|.
\]
So $x$ is not a zero of $\phi$, and \eqref{eqn:kappadef} with $\beta = 0$
gives
\[
  \kappa_{\phi}^{2} \leq \kappa_{\phi}(x)^{2}
  = \sum_{j = 1}^{N}\frac{1}{(x - x_{j})^{2}}
  + \sum_{|\alpha_{k}| > R}\frac{1}{(x - \alpha_{k})^{2}}
  \leq \Bigl(\frac{\pi N}{2A}\Bigr)^{2}
  + \frac{1}{\varepsilon^{2}}\sum_{|\alpha_{k}| > R}\frac{1}{\alpha_{k}^{2}},
\]
which is \eqref{eqn:densityexplicit}.

The sum on the right side of \eqref{eqn:densityexplicit} tends to $0$ as
$R \to \infty$, because $\sum_{k}\alpha_{k}^{-2} < \infty$. Taking the
lower limit as $R \to \infty$ in \eqref{eqn:densityexplicit}, we obtain
\[
  \liminf_{R \to \infty}\frac{n(R)}{R}
  \geq \frac{2(1 - \varepsilon)}{\pi}\,\kappa_{\phi}
\]
for every $\varepsilon$ with $0 < \varepsilon < 1$, and letting
$\varepsilon$ decrease to $0$ gives the second assertion.

Finally, let $a > 0$ and $\phi(z) = \sin(az)$. Then $\kappa_{\phi} = a$ by
Lemma~\ref{lem:cosine}, and the zeros of $\phi$ are the numbers $k\pi/a$
with $k \in \Z$, all simple. The interval $[-R, R]$ contains those with
$|k| \leq aR/\pi$, so that $n(R)/R$ tends to
$2a/\pi = (2/\pi)\kappa_{\phi}$ as $R \to \infty$. Hence the constant
$2/\pi$ cannot be replaced by a larger number. This proves the theorem.
\end{proof}

Positive lower density is not sufficient for $\kappa_{\phi} > 0$. For
example, the function $\prod_{k \geq 1}(1 + z/k)e^{-z/k}$ belongs to
$\LPone$ by Definition~\ref{def:basicnotions}, and its zeros
$-1, -2, \ldots$ satisfy $n(R)/R \to 1$. Since these zeros are bounded
above, its Laguerre constant is $0$ by Lemma~\ref{lem:onesided}.

Recall that $M_{g}(R) = \max_{|z| = R}|g(z)|$ for an entire function $g$.
We use the following consequence of Jensen's formula. If $g$ is
holomorphic in the disk $|z| \leq eR$ and $|g(0)| = 1$, then $g$ has at
most $\log M_{g}(eR)$ zeros in the disk $|z| < R$
(Levin~\cite[Eq.~(1.27), p.~15]{Levin1980}).

\begin{corollary} \label{cor:slowgrowth}
  Let $\phi \in \LPone$, and let $P$ be an entire function with $P(0) = 1$
  whose zeros are the nonzero zeros of $\phi$, with the same
  multiplicities. If $\log M_{P}(R) = o(R)$ as $R \to \infty$, then
  $\kappa_{\phi} = 0$, and $\phi(D)$ is not a CZSDO. In particular,
  $\phi(D)$ is not a CZSDO if $\phi$ has order less than $1$, or order $1$
  and minimal type.
\end{corollary}

\begin{proof}
Let $m$ be the multiplicity of the zero of $\phi$ at $0$, and let $n(R)$
be as in Theorem~\ref{thm:density}. The nonzero zeros of $\phi$ in
$[-R, R]$ lie in the disk $|z| < 2R$, so this estimate gives
$n(R) \leq m + \log M_{P}(2eR)$. If $\log M_{P}(R) = o(R)$, then
$n(R)/R \to 0$, and Theorem~\ref{thm:density} shows that
$\kappa_{\phi} = 0$. Inequality~\eqref{eqn:quadraticlowerbound} shows that
$\phi(D)$ is not a CZSDO. If $\phi$ has order less than $1$, or order $1$
and minimal type, then $\log M_{\phi}(R) = o(R)$. The function
$P(z) = m!\phi(z)/(\phi^{(m)}(0)z^{m})$ has $P(0) = 1$ and the nonzero
zeros of $\phi$ as its zeros, and
$\log M_{P}(R) \leq \log M_{\phi}(R) + \log(m!/|\phi^{(m)}(0)|)$ for
$R \geq 1$. So the first statement applies.
\end{proof}

The last statement of Corollary~\ref{cor:slowgrowth} is Theorem~1.6(a),(b)
of~\cite[p.~408]{Cardon2015}. Applied to the canonical product
$\prod_{k}(1 - z/\alpha_{k})e^{z/\alpha_{k}}$ in \eqref{eqn:weierstrass},
the first statement also gives the necessary condition stated at the end
of that theorem. The assertion in part~(c) that $e^{\alpha D}$ is not a
CZSDO follows from \eqref{eqn:quadraticlowerbound}, because
$\kappa_{\phi} = 0$ for $\phi(z) = e^{\alpha z}$.

\subsection{Arbitrarily long gaps and multiplicities}
\label{subsec:multiplicities}

To see how $\kappa_{\phi}$ can be positive when the zeros have arbitrarily
long gaps, consider zeros at $\pm k^{2}$. The gap from $k^{2}$ to
$(k+1)^{2}$ has length $2k+1$. At its midpoint a simple zero at $k^{2}$
contributes only $4/(2k+1)^{2}$ to \eqref{eqn:kappadef}. Giving that zero
multiplicity $k^{2}$ makes its contribution tend to $1$ as $k \to \infty$.
These multiplicities still satisfy the convergence condition in
\eqref{eqn:weierstrass}.

\begin{example} \label{ex:longgaps}
  The function
  \[
    \phi(z) = \prod_{k \geq 1}
    \Bigl(1 - \frac{z^{2}}{k^{4}}\Bigr)^{k^{2}}
  \]
  belongs to $\LPone$. Its zeros are $\pm k^{2}$ of multiplicity $k^{2}$,
  they have arbitrarily long gaps, and $\kappa_{\phi} = \pi/2$. Thus
  $\phi(D)$ is a CZSDO. For every $r > 0$ and $f \in \LP(r)$,
  \[
    \phi(D)f \in \LP\Bigl(\sqrt{(r^{2} - \pi^{2}/12)_{+}}\,\Bigr) \cup \{0\}.
  \]
\end{example}

\begin{proof}
Since $1 - z^{2}/k^{4} = (1 - z/k^{2})(1 + z/k^{2})$ and the exponential
factors $e^{z/k^{2}}$ and $e^{-z/k^{2}}$ cancel, the product has the form
\eqref{eqn:weierstrass} with $\beta = 0$. Furthermore,
$\sum_{k}2k^{2}/k^{4} < \infty$, so $\phi \in \LPone$.

We first show directly that $\kappa_{\phi} \geq 1$, which already implies
that $\phi(D)$ is a CZSDO by
Theorem~\ref{thm:classificationentirefunctions}. Let $k \geq 1$ and
$k^{2} < x < (k + 1)^{2}$. The distances from $x$ to the two endpoints of
this interval have the sum $2k + 1 = k + (k + 1)$, so
\[
  x - k^{2} \leq k
  \qquad\text{or}\qquad
  (k + 1)^{2} - x \leq k + 1.
\]
In the first case the zero $k^{2}$, which has multiplicity $k^{2}$,
contributes $k^{2}/(x - k^{2})^{2} \geq 1$ to the sum
\eqref{eqn:kappadef}. In the second case the zero $(k + 1)^{2}$
contributes $(k + 1)^{2}/((k + 1)^{2} - x)^{2} \geq 1$. For $-1 < x < 1$,
one of the zeros $1$ and $-1$ is at distance at most $1$ from $x$, and it
contributes at least $1$. Since $\phi$ is even, the same estimates hold
for $x < -1$. Thus $\kappa_{\phi}(x)^{2} \geq 1$ at every real $x$ that is
not a zero of $\phi$, and $\kappa_{\phi} \geq 1$.

We next compute the exact infimum. Formula~\eqref{eqn:kappadef} gives
\[
  \kappa_{\phi}(x)^{2}
  = \sum_{k \geq 1}k^{2}
  \left(\frac{1}{(x - k^{2})^{2}}
  + \frac{1}{(x + k^{2})^{2}}\right).
\]
This is even and strictly convex on $(-1,1)$, so on that interval it is at
least its value $\pi^{2}/3$ at $0$. For $x > 0$ away from the zeros, let
$u = \sqrt{x}$. The sine product and its value at imaginary
arguments~\cite[\href{https://dlmf.nist.gov/4.22.E1}{Eq.~4.22.1}]{DLMF},
differentiated logarithmically, give
\[
  \frac{\phi'(x)}{\phi(x)}
  = -\frac{\pi u}{2}\bigl(\coth(\pi u) - \cot(\pi u)\bigr).
\]
Differentiating once more, using $d/dx = (2u)^{-1}d/du$, gives
\begin{equation} \label{eqn:longgapskappa}
  \kappa_{\phi}(x)^{2}
  = \frac{\pi}{4u}\bigl(\coth(\pi u) - \cot(\pi u)\bigr)
  + \frac{\pi^{2}}{4}
  \bigl(\csc^{2}(\pi u) - \operatorname{csch}^{2}(\pi u)\bigr).
\end{equation}
The products and their logarithmic derivatives converge uniformly on
compact sets that contain none of their zeros, which justifies these
operations. For $u \geq 1$, completing the square and using
$\coth(\pi u) \geq 1$ and $\sinh(\pi u) \geq \pi u$ gives
\[
  \kappa_{\phi}(x)^{2}
  \geq \frac{\pi^{2}}{4}
  + \frac{\pi^{2}}{4}
  \left(\cot(\pi u) - \frac{1}{2\pi u}\right)^{2}
  + \frac{4\pi u - 5}{16u^{2}}
  > \frac{\pi^{2}}{4}.
\]
Together with evenness and the central-gap estimate, this proves
$\kappa_{\phi}^{2} \geq \pi^{2}/4$. At the points $x = (k + 1/2)^{2}$,
formula~\eqref{eqn:longgapskappa} gives
$\kappa_{\phi}(x)^{2} \to \pi^{2}/4$ as $k \to \infty$. Thus
$\kappa_{\phi} = \pi/2$. Theorem~\ref{thm:classificationentirefunctions},
with $\beta = 0$, proves the stated strip bound and the CZSDO property.
\end{proof}

\subsection{The representation of Br\"and\'en and Chasse and arbitrarily
long gaps}
\label{subsec:bcrepresentation}

We compare Theorem~\ref{thm:classificationentirefunctions} with the
theorem of Br\"and\'en and
Chasse~\cite[Thm.~1.8, p.~182]{BrandenChasse2017}. Their theorem concerns
the following class of functions.

\begin{definition} \label{def:H}
  We write $\mathcal{H}$ for the set of entire functions that are not
  identically zero and are uniform limits on compact sets of polynomials
  whose zeros lie in the closed upper half-plane.
\end{definition}

In Levin's notation~\cite[p.~334]{Levin1980},
$\mathcal{H} = P^{*} \setminus \{0\}$. Br\"and\'en and
Chasse~\cite[p.~180]{BrandenChasse2017} write
$\overline{\mathcal{P}}(H^{*})$ for the corresponding class.

\begin{proposition}[Br\"and\'en-Chasse] \label{prop:bcrepresentation}
  Let $\lambda > 0$, let $h \in \mathcal{H}$, and let
  $\phi(z) = h(z)e^{i\lambda z} + h^{*}(z)e^{-i\lambda z}$. If $r \geq 0$
  and $p \in \mathcal{R}(r)$, then
  $\phi(D)p \in \mathcal{R}\bigl(\sqrt{(r^{2} - \lambda^{2})_{+}}\,\bigr) \cup \{0\}$.
\end{proposition}

Br\"and\'en and Chasse asked two questions about this
theorem~\cite[item~(3), p.~211]{BrandenChasse2017}. The first asks, for a
given $f \in \LP$ of order $1$ and mean type, for a partner $g \in \LP$
such that $(f + ig)(D)$ has the form $2h(D)e^{i\lambda D}$ with
$h \in \mathcal{H}$. The factor $2$ agrees with
$f(z) = h(z)e^{i\lambda z} + h^{*}(z)e^{-i\lambda z}$. The second question
asks whether every operator of order less than $2$ with property~(1) of
strong universal factors has the representation of
Proposition~\ref{prop:bcrepresentation}. Property~(1) concerns the uniform
narrowing of strips. We specify the classes on which we consider this
question in Corollary~\ref{cor:bcquestion}. We return to the first
question in Remark~\ref{rem:dmax}.

In Example~\ref{ex:longgaps} the multiplicities make the Laguerre constant
positive. We will see that the gaps between the distinct zeros preclude
the representation of Proposition~\ref{prop:bcrepresentation}.

\begin{lemma} \label{lem:gapbound}
  Let $\lambda > 0$ and $h \in \mathcal{H}$, and suppose that
  $\phi(z) = h(z)e^{i\lambda z} + h^{*}(z)e^{-i\lambda z}$ is not
  identically zero. Then every open real interval that contains no zero of
  $\phi$ has length at most $\pi/\lambda$. Consequently every closed real
  interval of length $\pi/\lambda$ contains a zero of $\phi$, and the
  zeros of $\phi$ have bounded gaps.
\end{lemma}

\begin{proof}
Let $I$ be an open real interval that contains no zero of $\phi$. For
$x \in I$ let $g(x) = h(x)e^{i\lambda x}$. Since $\phi(x) = 2\re g(x)$,
neither $g$ nor $h$ vanishes on $I$. We show that the argument of $g$
increases at a rate of at least $\lambda$ on $I$.

Choose polynomials $h_{n}$ that converge to $h$ uniformly on compact sets
and whose zeros $\alpha_{n,k}$ lie in the closed upper half-plane. Let
$x \in I$. For all sufficiently large $n$ we have $h_{n}(x) \neq 0$, so
logarithmic differentiation gives
\[
  \im\frac{h_{n}'(x)}{h_{n}(x)}
  = \sum_{k}\frac{\im\alpha_{n,k}}{|x - \alpha_{n,k}|^{2}} \geq 0,
\]
where the zeros are counted with multiplicity. By Cauchy's integral
formula, $h_{n}'(x) \to h'(x)$. Passing to the limit gives
$\im\bigl(h'(x)/h(x)\bigr) \geq 0$.

Since $g$ is continuously differentiable and has no zeros in $I$, there is
a continuously differentiable real function $\vartheta$ on $I$ such that
$g(x) = |g(x)|e^{i\vartheta(x)}$ for $x \in I$. Its derivative is
\[
  \vartheta'(x) = \im\frac{g'(x)}{g(x)}
  = \im\frac{h'(x)}{h(x)} + \lambda \geq \lambda.
\]
On the other hand, $\phi(x) = 2|g(x)|\cos(\vartheta(x))$ is not zero for
$x \in I$. So the continuous function $\vartheta$ takes no value of the
form $\pi/2 + k\pi$ with $k \in \Z$ on the interval $I$, and its values
lie in an open interval of length $\pi$. For $x_{1} < x_{2}$ in $I$ the
mean value theorem therefore gives
\[
  \lambda(x_{2} - x_{1}) \leq \vartheta(x_{2}) - \vartheta(x_{1}) < \pi.
\]
Hence the length of $I$ is at most $\pi/\lambda$.

Now let $J$ be a closed real interval of length $\pi/\lambda$, and
suppose, by way of contradiction, that $J$ contains no zero of $\phi$. The
zeros of $\phi$ have no finite limit point, so some open interval that
contains $J$, and is therefore longer than $\pi/\lambda$, contains no zero
of $\phi$. This contradicts the first assertion. This proves the lemma.
\end{proof}

The bound $\pi/\lambda$ is attained for $\phi(z) = \cos(\lambda z)$, for
which $h = 1/2$. The representation of
Proposition~\ref{prop:bcrepresentation} also gives the following bounds
for the constants $\mu_{\phi}$ and $\kappa_{\phi}$.

\begin{corollary} \label{cor:bcbounds}
  Let $\lambda > 0$ and $h \in \mathcal{H}$, and suppose that
  $\phi(z) = h(z)e^{i\lambda z} + h^{*}(z)e^{-i\lambda z}$ is not
  identically zero. Then $\phi \in \LP$, and
  $\lambda \leq \mu_{\phi} \leq \kappa_{\phi}$.
\end{corollary}

\begin{proof}
By Proposition~\ref{prop:bcrepresentation}, the operator $\phi(D)$ narrows
every strip uniformly on real polynomials. Since $\phi$ is a nonzero real
entire function, Corollary~\ref{cor:realseries} gives $\phi \in \LP$. The
bound in Proposition~\ref{prop:bcrepresentation} now gives
$\lambda \leq \mu_{\phi}$ by Corollary~\ref{cor:mu}, and
$\mu_{\phi} \leq \kappa_{\phi}$ by Corollary~\ref{cor:mubounds}.
\end{proof}

We now show that the function of Example~\ref{ex:longgaps} has order less
than $2$ and fails to have the representation of
Proposition~\ref{prop:bcrepresentation}.

\begin{theorem} \label{thm:bcquestion}
  Let $\phi(z) = \prod_{k \geq 1} (1 - z^{2}/k^{4})^{k^{2}}$ as in
  Example~\ref{ex:longgaps}.
  \begin{enumerate}
    \item[(a)] The function $\phi$ has order $3/2$.
    \item[(b)] The function $\phi$ has no representation
      $\phi(z) = h(z)e^{i\lambda z} + h^{*}(z)e^{-i\lambda z}$ with
      $\lambda > 0$ and $h \in \mathcal{H}$.
  \end{enumerate}
\end{theorem}

\begin{proof}
We first prove (a). The zeros of $\phi$ are the numbers $\pm k^{2}$ with
$k \geq 1$, each of multiplicity $k^{2}$. For $\sigma > 0$, the sum
$\sum_{j}|\alpha_{j}|^{-\sigma}$ over the zeros $\alpha_{j}$ of $\phi$,
repeated according to multiplicity, is $2\sum_{k \geq 1}k^{2 - 2\sigma}$,
which converges if and only if $\sigma > 3/2$. So the convergence exponent
of the zeros is $3/2$, and their canonical product has genus
$1$~\cite[pp.~8--9]{Levin1980}. This canonical product is $\phi$, because
the factors $(1 - z/k^{2})e^{z/k^{2}}$ and $(1 + z/k^{2})e^{-z/k^{2}}$
that belong to the zeros $k^{2}$ and $-k^{2}$ have the product
$1 - z^{2}/k^{4}$. For canonical products the order is equal to the
convergence exponent of the zeros~\cite[Thm.~7, p.~16]{Levin1980}. Thus
$\phi$ has order $3/2$. This proves (a).

To prove (b), suppose, by way of contradiction, that $\phi$ has such a
representation with some $\lambda > 0$ and some $h \in \mathcal{H}$. For
every $k \geq 1$ the open interval $(k^{2}, (k + 1)^{2})$ contains no zero
of $\phi$, and its length is $2k + 1$. So Lemma~\ref{lem:gapbound} gives
$2k + 1 \leq \pi/\lambda$ for every $k \geq 1$, which is impossible. This
proves (b).
\end{proof}

For Fourier integrals the operator $\phi(D)$ corresponds to multiplying
the kernel $F(t)$ by $\phi(it)$, since $D^{j}e^{izt} = (it)^{j}e^{izt}$.
Before proving the strip bound in this setting, we specify the hypotheses
on $F$. In property~(1) of Br\"and\'en and
Chasse~\cite[pp.~178--179]{BrandenChasse2017}, the kernel $F$ is a real
entire function of order less than $2$. In the definition of a strong
universal factor, de
Bruijn~\cite[Eq.~(1.4), p.~197, and property~$(\alpha)$, p.~199]{deBruijn1950}
imposes the symmetry and decay conditions in part~(b) below. Under these
hypotheses it is the Fourier transform $f$ that is real entire of order
less than $2$. For example, the kernel $F(t) = e^{-t^{4}}$ satisfies de
Bruijn's hypotheses and has order $4$.

\begin{corollary} \label{cor:bcquestion}
  Let $\phi$ be as in Theorem~\ref{thm:bcquestion}. For $r > 0$ let
  $\rho = \sqrt{(r^{2} - \pi^{2}/12)_{+}}$.
  \begin{enumerate}
    \item[(a)] If $p \in \mathcal{R}(r)$, then
      $\phi(D)p \in \mathcal{R}(\rho) \cup \{0\}$. If $f \in \LP(r)$, then
      $\phi(D)f \in \LP(\rho) \cup \{0\}$.
    \item[(b)] Let $F$ be an integrable complex-valued function on $\R$
      that is nonzero on a set of positive measure. Suppose that
      $F(-t) = \overline{F(t)}$ for every real $t$ and that
      $F(t) = O(e^{-|t|^{b}})$ as $t \to \pm\infty$ for some $b > 2$. If
      the zeros of
      \[
        f(z) = \int_{-\infty}^{\infty}F(t)e^{izt}\,dt
      \]
      lie in $S(r)$, then
      \[
        [\phi(D)f](z) = \int_{-\infty}^{\infty}\phi(it)F(t)e^{izt}\,dt
      \]
      and $\phi(D)f \in \LP(\rho)$. In particular, $\phi(D)f$ is not
      identically zero.
  \end{enumerate}
\end{corollary}

\begin{proof}
Example~\ref{ex:longgaps} gives the assertion for $\LP(r)$. The assertion
for polynomials follows because $\mathcal{R}(r) \subseteq \LP(r)$ and a
polynomial that belongs to $\LP(\rho)$ belongs to $\mathcal{R}(\rho)$
(\S\ref{subsec:representations}). For a polynomial $p$ the image is never
the zero polynomial, because $\phi(0) = 1$ and so $\phi(D)p$ has the same
leading coefficient as $p$. For $\LP(r)$ the zero function must be
allowed, since $\phi(D)e^{z} = \phi(1)e^{z} = 0$.

Under the hypotheses of (b), $f$ is real entire of order less than $2$ by
de Bruijn's theorem~\cite[Thm.~10, p.~204]{deBruijn1950}. By the
uniqueness theorem for Fourier
transforms~\cite[Thm.~9.12, p.~185]{Rudin1987}, $f$ is not identically
zero. Since $f$ has genus at most $1$~\cite[Thm.~13, p.~24]{Levin1980} and
its zeros lie in $S(r)$, we have $f \in \LPone(r)$. Hence
$\phi(D)f \in \LP(\rho) \cup \{0\}$ by (a).

Write $\phi(z) = \sum_{j \geq 0}c_{j}z^{j}$. The product for $\phi$ gives
\[
  |\phi(w)| \leq \prod_{k \geq 1}
  \Bigl(1 + \frac{|w|^{2}}{k^{4}}\Bigr)^{k^{2}}
  \leq \exp\Bigl(|w|^{2}\sum_{k \geq 1}\frac{1}{k^{2}}\Bigr)
  = e^{\pi^{2}|w|^{2}/6}.
\]
For $t \neq 0$, Cauchy's estimate~\cite[Eq.~(25), p.~122]{Ahlfors1979} on
the circle $|w| = 2|t|$ gives
$|c_{j}| \leq (2|t|)^{-j}e^{2\pi^{2}t^{2}/3}$. Thus
\[
  \sum_{j \geq 0}|c_{j}||t|^{j} \leq 2e^{2\pi^{2}t^{2}/3}
\]
for all real $t$, including $t = 0$ since $c_{0} = 1$. For each $R > 0$
the function $2e^{2\pi^{2}t^{2}/3 + R|t|}|F(t)|$ is integrable because
$b > 2$. For $|z| \leq R$ it dominates the sum of the absolute values of
the terms $c_{j}(it)^{j}F(t)e^{izt}$. The functions
$|t|^{j}e^{R|t|}|F(t)|$ are also integrable. We may therefore
differentiate under the integral sign and sum there to obtain
\[
  [\phi(D)f](z) = \sum_{j \geq 0}c_{j}f^{(j)}(z)
  = \int_{-\infty}^{\infty}\phi(it)F(t)e^{izt}\,dt.
\]
Since $\phi(it) = \prod_{k \geq 1}(1 + t^{2}/k^{4})^{k^{2}} \geq 1$, the
integrable function $\phi(it)F(t)$ is nonzero on a set of positive
measure. The uniqueness theorem now shows that $\phi(D)f$ is not
identically zero. This proves the corollary.
\end{proof}

Since $\rho < r$, the zeros of every nonzero image in
Corollary~\ref{cor:bcquestion} lie in the open strip
$|\im z| < (r + \rho)/2$. Thus for each of the three classes in the
corollary, uniform narrowing does not imply the representation of
Proposition~\ref{prop:bcrepresentation}, even for a function of order
$3/2$. The question for the kernel class specified by Br\"and\'en and
Chasse~\cite[p.~179]{BrandenChasse2017} is separate.

\begin{remark} \label{rem:dmax}
  A function $\phi \in \LP$ has a partner as in the first question of
  Br\"and\'en and Chasse, with $\lambda > 0$, if and only if its zeros
  have bounded gaps~\cite[p.~3]{Cardon2026b}. Let $L_{\phi}$ be the
  supremum of the lengths of the open real intervals on which $\phi$ has
  no zeros. By~\cite[Thms.~1.3 and~1.4, p.~2]{Cardon2026b}, the
  representation of Proposition~\ref{prop:bcrepresentation} exists for a
  given $\lambda > 0$ if and only if $\lambda \leq d_{\max}(\phi)$, where
  $d_{\max}(\phi)$ depends only on the distinct zeros of $\phi$. In
  particular, neither their multiplicities nor the Gaussian factor affects
  $d_{\max}(\phi)$. This number is positive if and only if
  $L_{\phi} < \infty$, in which case
  \[
    \frac{\pi}{2L_{\phi}} \leq d_{\max}(\phi) \leq \frac{\pi}{L_{\phi}}.
  \]
  Both constants are sharp. Lemma~\ref{lem:gapbound} gives the upper
  bound. The lower bound requires the construction of a representation.

  Write $\phi(z) = e^{-\beta^{2}z^{2}/2}\phi_{1}(z)$ as in
  Theorem~\ref{thm:classificationentirefunctions}. We compare two bounds
  for $\mu_{\phi}$. The first follows from the strip bound for polynomials
  in~\cite[Cor.~1.6, p.~4]{Cardon2026b} by Corollary~\ref{cor:mu}. The
  second is Corollary~\ref{cor:mubounds}. We have
  \[
    \mu_{\phi}^{2} \geq \beta^{2} + d_{\max}(\phi)^{2}
    \quad\text{and}\quad
    \mu_{\phi}^{2} \geq \beta^{2} + \frac{\kappa_{\phi_{1}}^{2}}{3}.
  \]
  When $d_{\max}(\phi) = 0$, the first inequality follows from the second.
  If all we know about the zeros is that $L_{\phi} \leq L$, the first
  bound gives $\mu_{\phi}^{2} \geq \beta^{2} + \pi^{2}/(4L^{2})$, and
  Theorem~\ref{thm:boundedgaps} gives
  $\mu_{\phi}^{2} \geq \beta^{2} + \pi^{2}/(3L^{2})$.

  Either bound can be the better one. In Example~\ref{ex:longgaps} we have
  $d_{\max}(\phi) = 0$ by Theorem~\ref{thm:bcquestion}(b), but the
  multiplicities give $\kappa_{\phi}^{2}/3 = \pi^{2}/12$. For
  $\phi(z) = \cos(z)$, the choice $h = 1/2$ gives $\lambda = 1$, and
  Lemma~\ref{lem:gapbound} excludes a larger exponent. Thus
  $d_{\max}(\phi) = 1$, and the first bound gives the exact value
  $\mu_{\phi} = 1$ since $\mu_{\phi} \leq \kappa_{\phi} = 1$. The second
  gives only $\mu_{\phi}^{2} \geq 1/3$.
\end{remark}

\subsection{Bessel functions} \label{subsec:bessel}

For an integer $n \geq 0$, the Bessel function of the first kind of order
$n$ is defined by the convergent power series
\[
  J_{n}(z) =
  \sum_{k \geq 0}\frac{(-1)^{k}(z/2)^{2k + n}}{k!\,(n + k)!}
\]
(see~\cite[\href{https://dlmf.nist.gov/10.2.E2}{Eq.~10.2.2}]{DLMF}). Its
positive zeros form an increasing sequence
$0 < j_{n,1} < j_{n,2} < \cdots$, and
\begin{equation} \label{eqn:besselproduct}
  J_{n}(z) = \frac{(z/2)^{n}}{n!}\prod_{k \geq 1}\Bigl(1 - \frac{z^{2}}{j_{n,k}^{2}}\Bigr)
\end{equation}
(see~\cite[\href{https://dlmf.nist.gov/10.21.E15}{Eq.~10.21.15}]{DLMF}).

Br\"and\'en and Chasse proved that
$\rho_{J_{0},\min}(r) \leq \sqrt{(r^{2} - 1/4)_{+}}$ for every
$r > 0$~\cite[Thm.~1.11, p.~183, and Eq.~(3.8), p.~201]{BrandenChasse2017}.
They noted that their method does not decide whether $J_{1}(D)$ and
$J_{2}(D)$ narrow strips. For each fixed $n \geq 0$,
\[
  j_{n,k} = (k + n/2 - 1/4)\pi + O_{n}(k^{-1})
\]
as $k \to \infty$,
by~\cite[\href{https://dlmf.nist.gov/10.21.E19}{Eq.~10.21.19}]{DLMF}. Thus
the gaps between successive positive zeros tend to $\pi$, and symmetry
gives bounded gaps on the whole real axis. So
Theorem~\ref{thm:boundedgaps} already shows that $J_{n}(D)$ is a CZSDO.
Here we use Bessel's equation to compute $\kappa_{J_{0}}^{2}$ and give an
explicit lower bound for $\kappa_{J_{n}}^{2}$ when $n \geq 1$.

\begin{theorem} \label{thm:bessel}
  For every integer $n \geq 0$, the Bessel function $J_{n}$ belongs to
  $\LPone$. At every real $x \neq 0$ with $J_{n}(x) \neq 0$,
  \begin{equation} \label{eqn:besselkappa}
    \kappa_{J_{n}}(x)^{2}
    = \left(\frac{J_{n}'(x)}{J_{n}(x)} + \frac{1}{2x}\right)^{2}
    + 1 - \frac{4n^{2} + 1}{4x^{2}}.
  \end{equation}
  In particular,
  \[
    \kappa_{J_{0}}^{2} = \frac{1}{2}
    \quad\text{and}\quad
    \kappa_{J_{n}}^{2} \geq \frac{4n}{(2n + 1)^{2}}
  \]
  for every $n \geq 1$. Consequently every $J_{n}(D)$ is a CZSDO. For
  every $r > 0$,
  \[
    \sqrt{(r^{2} - 1/2)_{+}}
    \leq \rho_{J_{0},\min}(r)
    \leq \sqrt{(r^{2} - 1/4)_{+}},
  \]
  and, for $n \geq 1$,
  \[
    \sqrt{(r^{2} - \kappa_{J_{n}}^{2})_{+}}
    \leq \rho_{J_{n},\min}(r)
    \leq \sqrt{\Bigl(r^{2} - \frac{4n}{3(2n + 1)^{2}}\Bigr)_{+}}.
  \]
\end{theorem}

\begin{proof}
For a small positive $x$, all factors in \eqref{eqn:besselproduct} lie in
$(0,1)$ and their product is positive. Hence
$\sum_{k}j_{n,k}^{-2} < \infty$. Pairing the factors at $j_{n,k}$ and
$-j_{n,k}$ cancels their linear exponentials. Thus
\eqref{eqn:besselproduct} is a representation of the form
\eqref{eqn:weierstrass} with Gaussian parameter $0$, and
$J_{n} \in \LPone$.

Bessel's
equation~\cite[\href{https://dlmf.nist.gov/10.2.E1}{Eq.~10.2.1}]{DLMF}
gives
\[
  \frac{J_{n}''(x)}{J_{n}(x)}
  = -\frac{J_{n}'(x)}{xJ_{n}(x)} - 1 + \frac{n^{2}}{x^{2}}.
\]
Substituting into \eqref{eqn:kappadef} and completing the square proves
\eqref{eqn:besselkappa}.

Suppose $n \geq 1$. The zero of multiplicity $n$ at the origin gives
$\kappa_{J_{n}}(x)^{2} \geq n/x^{2}$. If $0 < |x| \leq n + 1/2$, this is
at least $4n/(2n + 1)^{2}$. If $|x| \geq n + 1/2$, then
\eqref{eqn:besselkappa} gives
\[
  \kappa_{J_{n}}(x)^{2}
  \geq 1 - \frac{4n^{2} + 1}{4x^{2}}
  \geq \frac{4n}{(2n + 1)^{2}}.
\]

For $n = 0$, the alternating series for $J_{0}$ has decreasing terms when
$|x| < 2$, so $J_{0}(x) \geq 1 - x^{2}/4 > 0$ there. Thus
$j_{0,1} \geq 2$. For $|x| < j_{0,1}$, convexity of $t \mapsto t^{-2}$ on
$(0,\infty)$ and \eqref{eqn:besselproduct} give
\[
  \kappa_{J_{0}}(x)^{2}
  = \sum_{k \geq 1}
  \left(\frac{1}{(j_{0,k} - x)^{2}}
  + \frac{1}{(j_{0,k} + x)^{2}}\right)
  \geq \sum_{k \geq 1}\frac{2}{j_{0,k}^{2}}
  = \kappa_{J_{0}}(0)^{2} = \frac{1}{2}.
\]
The last value follows from the power series. For $|x| > j_{0,1}$ with
$J_{0}(x) \neq 0$, \eqref{eqn:besselkappa} gives
$\kappa_{J_{0}}(x)^{2} \geq 1 - 1/(4x^{2}) \geq 15/16$. Hence the infimum
is $1/2$, attained at $0$.

Theorem~\ref{thm:classificationentirefunctions} now shows that every
$J_{n}(D)$ is a CZSDO and gives the stated bounds for $n \geq 1$. For
$n = 0$ it gives
\[
  \sqrt{(r^{2} - 1/2)_{+}} \leq \rho_{J_{0},\min}(r)
  \leq \sqrt{(r^{2} - 1/6)_{+}}.
\]
To improve the upper bound, we use the representation
$J_{0}(z) = h(z)e^{iz/2} + h^{*}(z)e^{-iz/2}$ with $h \in \mathcal{H}$
given by Br\"and\'en and Chasse~\cite[pp.~200--201]{BrandenChasse2017}.
For the unbounded weight $g(t) = 2/(\pi\sqrt{1 - t^{2}})$ in their
equation~(3.8), we apply their proof of Theorem~1.11 to
$g_{m} = \min\{g,m\}$ with $g_{m}(1) = m$. Since $g_{m} \to g$ in
$L^{1}(0,1)$, the functions
$h_{m}(z) = \frac{1}{2}\int_{0}^{1}e^{iz(t - 1/2)}g_{m}(t)\,dt$
in $\mathcal{H}$ converge uniformly on compact sets to $h$, given by
the same integral with $g$ in place of $g_{m}$. Thus $h(0) = 1/2$ and
$h \in \mathcal{H}$.
Corollary~\ref{cor:bcbounds} gives $\mu_{J_{0}} \geq 1/2$, so
\eqref{eqn:mucondition} gives the stated upper bound. This proves the
theorem.
\end{proof}

Since $J_{0}$ has Gaussian parameter $0$, its natural domain for $S(r)$ is
$\LP(r)$. Thus we recover the bound of Br\"and\'en and
Chasse~\cite[Thm.~4.7, p.~205]{BrandenChasse2017} on the full class,
\[
  J_{0}(D)f \in \LP\bigl(\sqrt{(r^{2} - 1/4)_{+}}\,\bigr) \cup \{0\}
  \qquad\text{for every } f \in \LP(r).
\]
The lower bound comes from a single polynomial. Since $\kappa_{J_{0}}(x)$
attains its infimum at $0$, the quadratic test of
\S\ref{subsec:quadratictest} gives
\[
  J_{0}(D)[z^{2} + r^{2}] = z^{2} + r^{2} - \frac{1}{2},
\]
whose zeros are $\pm i\sqrt{r^{2} - 1/2}$ when $r^{2} > 1/2$. Consequently
$1/4 \leq \mu_{J_{0}}^{2} \leq 1/2$. The quadratic test does not always
give the exact half-width (Example~\ref{ex:cosplusconstant}). We do not
know whether $\mu_{J_{0}}^{2} = 1/2$, that is, whether
$\rho_{J_{0},\min}(r) = \sqrt{(r^{2} - 1/2)_{+}}$ for every $r > 0$. This
is a case of Question~\ref{que:equality}. Br\"and\'en and Chasse obtain
the bound $\sqrt{(r^{2} - 1/4)_{+}}$ for $J_{0}(D)$ from a theorem on the
functions $\int_{0}^{1}\cos(\lambda zt)g(t)\,dt$ in which $g$ is
nonnegative and nondecreasing, where the bound is
$\sqrt{(r^{2} - \lambda^{2}/4)_{+}}$~\cite[Thm.~1.11, p.~183]{BrandenChasse2017}.
For $g = 1$ the function is $\sin(\lambda z)/(\lambda z)$, and the exact
half-width is then $\sqrt{(r^{2} - \lambda^{2}/3)_{+}}$
(\S\ref{subsec:cosines}). They suggest that a better bound may hold in
other cases of their theorem as well.

\section{The amount of narrowing} \label{sec:narrowing}

Theorem~\ref{thm:classificationentirefunctions} decides which operators
are CZSDOs, and Corollary~\ref{cor:mubounds} places the constant
$\mu_{\phi}$ between $\sqrt{\beta^{2} + \kappa_{\phi_{1}}^{2}/3}$ and
$\kappa_{\phi}$. In this section we show that these bounds behave
correctly under dilation, which proves a conjecture
of~\cite[Conj.~5.7, p.~421]{Cardon2015} in the form stated
in~\cite[Conj.~5.7, p.~18]{Cardon2026a}. We then show that $\mu_{\phi}$
can be strictly smaller than $\kappa_{\phi}$, and we pose two questions.
Finally, we show that $\mu_{\phi} = \kappa_{\phi}$ for products of cosines
$\cos(a_{k}z)$.

\subsection{Scaled operators} \label{subsec:scaledoperators}

Let $\phi \in \LP$ and $a > 0$. The $k$th derivative of the function
$\phi(az)$ at $0$ is $a^{k}\phi^{(k)}(0)$, so this function defines the
operator $\phi(aD)$. The following lemma describes the effect of this
dilation, and of the other three operations of Lemma~\ref{lem:symmetries},
on the numbers $\rho_{\phi,\min}(r)$ and $\mu_{\phi}$.

\begin{lemma} \label{lem:scaling}
  Let $\phi \in \LP$, let $A$ be a nonzero real number, let $b$ and $t$ be
  real, let $a > 0$, and let $\psi(z) = Ae^{bz}\phi(az + t)$. Then
  $\psi \in \LP$,
  \[
    \rho_{\psi,\min}(r) = a\,\rho_{\phi,\min}(r/a)
  \]
  for every $r > 0$, and
  \begin{equation} \label{eqn:musymmetries}
    \mu_{\psi} = a\mu_{\phi}.
  \end{equation}
\end{lemma}

\begin{proof}
The function $\psi$ is obtained from $\phi$ by a real translation, a
dilation, multiplication by $e^{bz}$, and multiplication by $A$, and each
of these operations preserves $\LP$ by Lemma~\ref{lem:symmetries}. We show
that the three operations other than the dilation do not change
$\rho_{\phi,\min}(r)$, and that the dilation replaces it by
$a\,\rho_{\phi,\min}(r/a)$. By Definition~\ref{def:basicnotions}(h), the
number $\rho_{\phi,\min}(r)$ is the smallest number $\rho \geq 0$ such
that $\phi(D)p \in \mathcal{R}(\rho) \cup \{0\}$ for every
$p \in \mathcal{R}(r)$. Let $r > 0$ and $\rho \geq 0$.

First, the function $A\phi(z)$ defines the operator $A\phi(D)$, and a
nonzero real multiple of $\phi(D)p$ has the same zeros as $\phi(D)p$.
Second, by \eqref{eqn:operatorproduct} and Taylor's formula, the function
$e^{bz}\phi(z)$ defines the operator that takes a polynomial $p$ to
$e^{bD}[\phi(D)p]$, which is the polynomial $[\phi(D)p](z + b)$, and a
real translation does not change the imaginary parts of the zeros. Third,
the $k$th derivative of $\phi(z + t)$ at $0$ is $\phi^{(k)}(t)$, so this
function defines the operator $\phi(t + D)$ of
\eqref{eqn:shiftedoperator}. If
$\phi(D)p \in \mathcal{R}(\rho) \cup \{0\}$ for every
$p \in \mathcal{R}(r)$, then the equivalence of (a) and (b) in
Theorem~\ref{thm:polytesting} shows that
$\phi(t + D)p \in \mathcal{R}(\rho) \cup \{0\}$ for every
$p \in \mathcal{R}(r)$. The converse follows by applying this statement to
the function $\phi(z + t)$ and the number $-t$.

Finally, for a polynomial $p$ let $q(z) = p(z/a)$. Since
$q^{(k)}(z) = a^{-k}p^{(k)}(z/a)$, we have
\[
  [\phi(aD)q](z) = [\phi(D)p](z/a).
\]
The map $p \mapsto q$ takes $\mathcal{R}(r/a)$ onto $\mathcal{R}(r)$, and
the zeros of $\phi(aD)q$ are the zeros of $\phi(D)p$ multiplied by $a$. So
we have $\phi(D)p \in \mathcal{R}(\rho) \cup \{0\}$ for every
$p \in \mathcal{R}(r/a)$ if and only if
$\phi(aD)q \in \mathcal{R}(a\rho) \cup \{0\}$ for every
$q \in \mathcal{R}(r)$. The smallest such number $\rho$ is
$\rho_{\phi,\min}(r/a)$, so the smallest half-width that the function
$\phi(az)$ gives for the strip $S(r)$ is $a\,\rho_{\phi,\min}(r/a)$.
Applying these four statements in turn to the functions $\phi(z)$,
$\phi(z + t)$, $\phi(az + t)$, and $e^{bz}\phi(az + t)$, we obtain the
formula for $\rho_{\psi,\min}(r)$.

Now let $\delta \geq 0$. Since
\[
  a\sqrt{\bigl((r/a)^{2} - \delta^{2}\bigr)_{+}} = \sqrt{\bigl(r^{2} - (a\delta)^{2}\bigr)_{+}},
\]
the formula for $\rho_{\psi,\min}(r)$ shows that $\delta$ satisfies
\eqref{eqn:mucondition} for $\phi$ if and only if $a\delta$ satisfies
\eqref{eqn:mucondition} for $\psi$. Taking the largest such numbers gives
\eqref{eqn:musymmetries}. This proves the lemma.
\end{proof}

Thus $\mu_{\phi}$ is unchanged by multiplication by a nonzero real number,
by multiplication by $e^{bz}$, and by real translation, and it is
homogeneous of degree $1$ under dilation. Lemma~\ref{lem:symmetries} shows
that $\kappa_{\phi}$ has the same properties.

Conjecture~5.7 of~\cite[p.~421]{Cardon2015}, in the form stated
in~\cite[Conj.~5.7, p.~18]{Cardon2026a}, concerns, for $r > 0$ and
$a > 0$, the smallest number $r_{a}' \geq 0$ such that
$\phi(aD)f \in \LP(r_{a}') \cup \{0\}$ for every $f \in \LPone(r)$. The
conjecture asserts that if $\phi(D)$ is a CZSDO, then there are positive
constants $b_{\phi} \geq c_{\phi}$, depending only on $\phi$, such that
\[
  \sqrt{(r^{2} - b_{\phi}a^{2})_{+}} \leq r_{a}'
  \leq \sqrt{(r^{2} - c_{\phi}a^{2})_{+}}
\]
for all $r > 0$ and $a > 0$.

\begin{corollary} \label{cor:conjecture}
  Let $\phi \in \LP$ have Gaussian parameter $\beta$, write
  $\phi(z) = e^{-\beta^{2}z^{2}/2}\phi_{1}(z)$ with $\phi_{1} \in \LPone$,
  and suppose that $\phi(D)$ is a CZSDO. Then $\kappa_{\phi} > 0$. For
  every $r > 0$ and $a > 0$, the smallest number $\rho \geq 0$ such that
  $\phi(aD)f \in \LP(\rho) \cup \{0\}$ for every $f \in \LPone(r)$ exists
  and is equal to $a\,\rho_{\phi,\min}(r/a)$, and
  \[
    \sqrt{\bigl(r^{2} - (\beta^{2} + \kappa_{\phi_{1}}^{2})a^{2}\bigr)_{+}}
    \leq a\,\rho_{\phi,\min}(r/a)
    \leq \sqrt{\Bigl(r^{2} -
      \Bigl(\beta^{2} + \frac{\kappa_{\phi_{1}}^{2}}{3}\Bigr)a^{2}\Bigr)_{+}}.
  \]
  In particular, Conjecture~5.7 of~\cite[p.~421]{Cardon2015}, in the form
  stated in~\cite[Conj.~5.7, p.~18]{Cardon2026a}, is true, with
  $r_{a}' = a\,\rho_{\phi,\min}(r/a)$,
  $b_{\phi} = \beta^{2} + \kappa_{\phi_{1}}^{2}$, and
  $c_{\phi} = \beta^{2} + \kappa_{\phi_{1}}^{2}/3$, which satisfy
  $b_{\phi} \geq c_{\phi} > 0$.
\end{corollary}

\begin{proof}
Theorem~\ref{thm:classificationentirefunctions} gives $\kappa_{\phi} > 0$.
Let $r > 0$ and $a > 0$, and let $\psi(z) = \phi(az)$, so that
$\psi(D) = \phi(aD)$. The function $\psi$ has Gaussian parameter $a\beta$,
by Lemma~\ref{lem:symmetries}(b). Since
\[
  \mathcal{R}(r) \subseteq \LPone(r) \subseteq \LP^{a\beta}(r),
\]
Theorem~\ref{thm:polytesting}, applied to $\psi$, shows that the same
numbers $\rho \geq 0$ satisfy $\psi(D)f \in \LP(\rho) \cup \{0\}$ for
every $f$ in each of these three classes. So the smallest such number
$\rho$ for the class $\LPone(r)$ exists, and it is
$\rho_{\psi,\min}(r) = a\,\rho_{\phi,\min}(r/a)$ by
Lemma~\ref{lem:scaling}. Multiplying the bounds of
Theorem~\ref{thm:classificationentirefunctions} for
$\rho_{\phi,\min}(r/a)$ by $a$ gives both bounds. Finally,
$b_{\phi} = \kappa_{\phi}^{2}$ by \eqref{eqn:kappasplit}, so
$0 < b_{\phi}/3 \leq c_{\phi} \leq b_{\phi}$.
\end{proof}

\subsection{Repeated conjugate pairs} \label{subsec:repeated}

The quadratic test uses a single conjugate pair of zeros. A repeated pair
can give a larger lower bound for $\rho_{\phi,\min}(r)$, and then
$\mu_{\phi} < \kappa_{\phi}$. The lower bound in the following example is
de Bruijn's bound for two cosine
factors~\cite[Thm.~5, pp.~201--202]{deBruijn1950}. The polynomials
$(z^{2} + r^{2})^{n}$, in which one conjugate pair is repeated, show that
this bound cannot be increased.

\begin{example} \label{ex:cosplusconstant}
  Let $0 < \theta < \pi/2$ and
  $\phi_{\theta}(z) = \cos(z) + \cos(\theta)$. Then
  \[
    \mu_{\phi_{\theta}}^{2} = \frac{1}{2}
    < \frac{1}{1 + \cos(\theta)} = \kappa_{\phi_{\theta}}^{2}.
  \]
\end{example}

\begin{proof}
The identity
\[
  \phi_{\theta}(z)
  = 2\cos\Bigl(\frac{z + \theta}{2}\Bigr)\cos\Bigl(\frac{z - \theta}{2}\Bigr)
\]
writes $\phi_{\theta}$ as a product of two functions in $\LP$ by
Lemma~\ref{lem:cosine}, so $\phi_{\theta} \in \LP$. At a real $x$ with
$\phi_{\theta}(x) \neq 0$,
\[
  \kappa_{\phi_{\theta}}(x)^{2}
  = \frac{\phi_{\theta}'(x)^{2} - \phi_{\theta}(x)\phi_{\theta}''(x)}{\phi_{\theta}(x)^{2}}
  = \frac{\sin^{2}(x) + \cos(x)\bigl(\cos(x) + \cos(\theta)\bigr)}{\bigl(\cos(x) + \cos(\theta)\bigr)^{2}}
  = \frac{1 + \cos(\theta)\cos(x)}{\bigl(\cos(x) + \cos(\theta)\bigr)^{2}}.
\]
We have
\[
  \begin{aligned}
     & \bigl(1 + \cos(\theta)\cos(x)\bigr)\bigl(1 + \cos(\theta)\bigr) - \bigl(\cos(x) + \cos(\theta)\bigr)^{2} \\
     & \qquad = \bigl(1 - \cos(x)\bigr)\bigl(1 + \cos(x) + \cos(\theta) - \cos^{2}(\theta)\bigr) \geq 0,
  \end{aligned}
\]
because $-1 \leq \cos(x) \leq 1$ and $0 \leq \cos(\theta) \leq 1$. Hence
$\kappa_{\phi_{\theta}}(x)^{2} \geq 1/(1 + \cos(\theta))$, with equality
at $x = 0$, and $\kappa_{\phi_{\theta}}^{2} = 1/(1 + \cos(\theta))$.

For the lower bound, let $\psi_{1}(z) = \cos((z + \theta)/2)$ and
$\psi_{2}(z) = \cos((z - \theta)/2)$, so that
$\phi_{\theta} = 2\psi_{1}\psi_{2}$. The operators $\psi_{1}(D)$ and
$\psi_{2}(D)$ are the operators $\cos(aD \pm \theta/2)$ of
Proposition~\ref{prop:cosineoperators} with $a = 1/2$, so
$\mu_{\psi_{1}} \geq 1/2$ and $\mu_{\psi_{2}} \geq 1/2$ by
Corollary~\ref{cor:mu}. Lemmas~\ref{lem:productmu} and~\ref{lem:scaling}
give
$\mu_{\phi_{\theta}}^{2} = \mu_{\psi_{1}\psi_{2}}^{2} \geq 1/4 + 1/4 = 1/2$.

Suppose, by way of contradiction, that $\mu_{\phi_{\theta}} > 1/\sqrt{2}$,
and choose $r$ with $1/\sqrt{2} < r < \min\{\mu_{\phi_{\theta}},1\}$. For
an odd positive integer $n$, let $p_{n}(z) = (z^{2} + r^{2})^{n}$. The
zeros of $p_{n}$ lie on the boundary of $S(r)$. Taylor's formula gives
\[
  [\phi_{\theta}(D)p_{n}](z)
  = \frac{p_{n}(z + i) + p_{n}(z - i)}{2} + \cos(\theta)p_{n}(z).
\]
At $0$ and $ir$, respectively, its values are
\[
  [\phi_{\theta}(D)p_{n}](0)
  = \cos(\theta)r^{2n} - (1 - r^{2})^{n}
  \quad\text{and}\quad
  [\phi_{\theta}(D)p_{n}](ir)
  = \frac{(-1 - 2r)^{n} + (-1 + 2r)^{n}}{2}.
\]
The first is positive for all sufficiently large odd $n$, since
$(1 - r^{2})/r^{2} < 1$. The second is negative for every odd $n$, since
$0 < 2r - 1 < 2r + 1$. The polynomial $\phi_{\theta}(D)p_{n}$ is real and
even. Its restriction to $z = iy$ is therefore real and continuous for
real $y$, and it has a zero with $0 < y < r$. This is a contradiction,
because $r < \mu_{\phi_{\theta}}$ and Corollary~\ref{cor:mu} require the
nonzero polynomial $\phi_{\theta}(D)p_{n}$ to have only real zeros. Thus
$\mu_{\phi_{\theta}} \leq 1/\sqrt{2}$, which proves the equality.
\end{proof}

The example separates two questions. Whether $\phi(D)$ is a CZSDO is
decided by $\kappa_{\phi}$, through the quadratic test. How much $\phi(D)$
narrows every strip is measured by $\mu_{\phi}$, and repeated conjugate
pairs can make $\mu_{\phi}$ smaller than $\kappa_{\phi}$. The example also
shows that $\mu_{\phi}$ need not vary continuously when $\phi$ varies
continuously in the topology of uniform convergence on compact sets. For
every $\theta$ with $0 < \theta < \pi/2$ we have
$\mu_{\phi_{\theta}} = 1/\sqrt{2}$, whereas $\mu_{\cos(z)} = 1$ by
Proposition~\ref{prop:cosineoperators}, Corollary~\ref{cor:mu},
Lemma~\ref{lem:cosine}, and Corollary~\ref{cor:mubounds}. For a given $r$
with $1/\sqrt{2} < r < 1$, the degree needed to make
$\cos(\theta)r^{2n} > (1 - r^{2})^{n}$ tends to infinity as $\theta$ tends
to $\pi/2$. In this family the value of $\mu_{\phi}$ at the limit function
$\cos(z)$ is larger than the values along the family.
Lemma~\ref{lem:semicontinuous} shows that a jump in the other direction is
impossible.

The representation of Proposition~\ref{prop:bcrepresentation} gives less
for $\phi_{\theta}$. The function
$h(z) = e^{i\theta/2}\cos((z - \theta)/2)$ belongs to $\mathcal{H}$,
because it is a nonzero constant multiple of a function in $\LP$, and
\[
  h(z)e^{iz/2} + h^{*}(z)e^{-iz/2}
  = 2\cos\Bigl(\frac{z - \theta}{2}\Bigr)\cos\Bigl(\frac{z + \theta}{2}\Bigr)
  = \phi_{\theta}(z).
\]
So Corollary~\ref{cor:bcbounds} gives $\mu_{\phi_{\theta}} \geq 1/2$. The
open interval $(\theta - \pi, \pi - \theta)$ contains no zero of
$\phi_{\theta}$, so Lemma~\ref{lem:gapbound} shows that every
representation of this kind has an exponent
$\lambda \leq \pi/(2(\pi - \theta))$. In fact, the exponent $1/2$ is the
largest possible, that is, $d_{\max}(\phi_{\theta}) = 1/2$ in the notation
of Remark~\ref{rem:dmax}. This follows
from~\cite[Ex.~5.5, p.~26]{Cardon2026b}, where the function is
$\frac{1}{2}\phi_{\theta}(2z + \theta)$ and the largest exponent is $1$.
Thus the representation gives only $\mu_{\phi_{\theta}}^{2} \geq 1/4$,
whereas $\mu_{\phi_{\theta}}^{2} = 1/2$.

\subsection{Questions} \label{subsec:questions}

Example~\ref{ex:cosplusconstant} raises two questions. How far can
$\mu_{\phi}$ fall below $\kappa_{\phi}$, and for which functions does the
quadratic test give the exact strip bound? The two bounds in
Corollary~\ref{cor:mubounds} leave both questions open.

\begin{question} \label{que:universal}
  What is the largest constant $C$ such that
  $\mu_{\phi}^{2} \geq C\kappa_{\phi}^{2}$ for every $\phi \in \LPone$?
\end{question}

This constant is the infimum of $\mu_{\phi}^{2}/\kappa_{\phi}^{2}$ over
the functions $\phi \in \LPone$ with $\kappa_{\phi} > 0$.
Corollary~\ref{cor:mubounds} gives $C \geq 1/3$. The cosine factors in
Example~\ref{ex:cosplusconstant} have Gaussian parameter $0$, so
$\phi_{\theta}(z) = \cos(z) + \cos(\theta)$ belongs to $\LPone$. For
$0 < \theta < \pi/2$,
\[
  \frac{\mu_{\phi_{\theta}}^{2}}{\kappa_{\phi_{\theta}}^{2}}
  = \frac{1 + \cos(\theta)}{2},
\]
and this ratio tends to $1/2$ as $\theta$ increases to $\pi/2$. It follows
that $1/3 \leq C \leq 1/2$. The same $C$ is optimal for $\LP$. For
$\phi(z) = e^{-\beta^{2}z^{2}/2}\phi_{1}(z)$, Lemma~\ref{lem:productmu},
Corollary~\ref{cor:gaussian}, and \eqref{eqn:kappasplit} give
\[
  \mu_{\phi}^{2}
  \geq \beta^{2} + \mu_{\phi_{1}}^{2}
  \geq \beta^{2} + C\kappa_{\phi_{1}}^{2}
  \geq C\kappa_{\phi}^{2},
\]
since $C \leq 1$. By the case $\beta = 0$, the constant $C$ in the middle
bound $\mu_{\phi}^{2} \geq \beta^{2} + C\kappa_{\phi_{1}}^{2}$ cannot be
replaced by a larger number.

\begin{question} \label{que:equality}
  Which functions $\phi \in \LP$ satisfy $\mu_{\phi} = \kappa_{\phi}$?
\end{question}

Equality holds automatically when $\kappa_{\phi} = 0$. For positive
$\kappa_{\phi}$, the question asks when the quadratic test gives the exact
value of $\rho_{\phi,\min}(r)$ for every $r$. In fact, equality is
equivalent to
\[
  \rho_{\phi,\min}(r)
  = \sqrt{(r^{2} - \kappa_{\phi}^{2})_{+}}
  \qquad \text{for every } r > 0.
\]
If $\mu_{\phi} = \kappa_{\phi}$, then \eqref{eqn:quadraticlowerbound} and
\eqref{eqn:mucondition} with $\delta = \mu_{\phi}$ give matching lower and
upper bounds. Conversely, the displayed formula says that
$\delta = \kappa_{\phi}$ satisfies \eqref{eqn:mucondition}, so that
$\mu_{\phi} \geq \kappa_{\phi}$, and $\mu_{\phi} \leq \kappa_{\phi}$ gives
equality. The cosine and Gaussian functions satisfy this condition, as do
the powers $\cos(\pi z/L)^{N}$ in \S\ref{subsec:boundedgaps}. So does the
function $\sin(az)/z$ with $a > 0$. In \S\ref{subsec:cosines} we show that
$\mu_{\phi} = \kappa_{\phi}$ for every product of cosines $\cos(a_{k}z)$
and a Gaussian factor. Each of the functions named above is such a
product, up to a real translation and a constant factor.

\subsection{Products of cosines} \label{subsec:cosines}

In this subsection we show that $\mu_{\phi} = \kappa_{\phi}$ for every
product of cosines $\cos(a_{k}z)$ and a Gaussian factor, finite or
infinite (Corollary~\ref{cor:cosines}). A real translation and
multiplication by a nonzero real constant change neither $\mu_{\phi}$ nor
$\kappa_{\phi}$ (Lemmas~\ref{lem:symmetries} and~\ref{lem:scaling}), so
the equality holds for all the functions named after
Question~\ref{que:equality}. To pass from finite products to infinite
products, we need the following lemma. It says that $\mu_{\phi}$ is upper
semicontinuous with respect to uniform convergence on compact sets.

\begin{lemma} \label{lem:semicontinuous}
  Let $\phi$ and $\psi_{1}, \psi_{2}, \ldots$ be functions in $\LP$ such
  that $\psi_{n} \to \phi$ uniformly on compact sets. If $\delta \geq 0$
  and $\delta \leq \mu_{\psi_{n}}$ for infinitely many $n$, then
  $\delta \leq \mu_{\phi}$. Consequently
  \[
    \limsup_{n \to \infty}\mu_{\psi_{n}} \leq \mu_{\phi}.
  \]
\end{lemma}

\begin{proof}
Let $\delta \geq 0$, suppose that $\delta \leq \mu_{\psi_{n}}$ for
infinitely many $n$, and let $p \in \mathcal{R}(\delta)$. Since
$\psi_{n} \to \phi$ uniformly on compact sets, we have
$\psi_{n}^{(k)}(0) \to \phi^{(k)}(0)$ for every
$k \geq 0$~\cite[Thm.~1, p.~176]{Ahlfors1979}. So the coefficients of the
polynomials $\psi_{n}(D)p = \sum_{k}\psi_{n}^{(k)}(0)p^{(k)}/k!$ converge
to the coefficients of $\phi(D)p$. For infinitely many $n$ we have
$\psi_{n}(D)p \in \mathcal{R}(0) \cup \{0\}$ by Corollary~\ref{cor:mu},
and the set $\mathcal{R}(0) \cup \{0\}$ is closed under this limit by
Hurwitz's theorem~\cite[Thm.~2, p.~178]{Ahlfors1979}. Hence
$\phi(D)p \in \mathcal{R}(0) \cup \{0\}$ for every
$p \in \mathcal{R}(\delta)$. This is statement (c) of
Corollary~\ref{cor:mu} for $\phi$, and that corollary gives
$\delta \leq \mu_{\phi}$.

For the last assertion, suppose, by way of contradiction, that
$\limsup_{n \to \infty}\mu_{\psi_{n}} > \mu_{\phi}$, and choose a number
$\delta$ with
$\mu_{\phi} < \delta < \limsup_{n \to \infty}\mu_{\psi_{n}}$. Then
$\delta \leq \mu_{\psi_{n}}$ for infinitely many $n$, and the first
assertion gives $\delta \leq \mu_{\phi}$, which is a contradiction. This
proves the lemma.
\end{proof}

The inequality in Lemma~\ref{lem:semicontinuous} can be strict, as the
family of Example~\ref{ex:cosplusconstant} shows. The lemma gives a
closure property that bears on Question~\ref{que:equality}. Let $\phi$ and
the functions $\psi_{n}$ be as in the lemma. If
$\mu_{\psi_{n}} = \kappa_{\psi_{n}}$ for every $n$ and
$\kappa_{\psi_{n}} \to \kappa_{\phi}$, then $\mu_{\phi} = \kappa_{\phi}$,
because
\[
  \kappa_{\phi} = \lim_{n \to \infty}\mu_{\psi_{n}} \leq \mu_{\phi}
  \leq \kappa_{\phi}
\]
by Lemma~\ref{lem:semicontinuous} and Corollary~\ref{cor:mubounds}.

\begin{corollary} \label{cor:cosines}
  Let $\beta \geq 0$, let $a_{1}, a_{2}, \ldots$ be real numbers with
  $\sum_{k = 1}^{\infty}a_{k}^{2} < \infty$, and let
  \[
    \phi(z) = e^{-\beta^{2}z^{2}/2}\prod_{k = 1}^{\infty}\cos(a_{k}z).
  \]
  Then the product converges uniformly on compact sets, $\phi \in \LP$,
  and
  \[
    \mu_{\phi}^{2} = \kappa_{\phi}^{2}
    = \beta^{2} + \sum_{k = 1}^{\infty}a_{k}^{2}.
  \]
  Consequently
  \[
    \rho_{\phi,\min}(r)
    = \sqrt{\Bigl(r^{2} - \beta^{2} - \sum_{k = 1}^{\infty}a_{k}^{2}\Bigr)_{+}}
  \]
  for every $r > 0$.
\end{corollary}

\begin{proof}
For $n \geq 0$ let
\[
  \psi_{n}(z) = e^{-\beta^{2}z^{2}/2}\prod_{k = 1}^{n}\cos(a_{k}z).
\]
The function $\psi_{0}(z) = e^{-\beta^{2}z^{2}/2}$ belongs to $\LP$. Each
factor $\cos(a_{k}z)$ belongs to $\LP$, by Lemma~\ref{lem:cosine} when
$a_{k} \neq 0$ and because it is the constant $1$ when $a_{k} = 0$. Since
$\LP$ is closed under multiplication (\S\ref{subsec:representations}),
each $\psi_{n}$ belongs to $\LP$.

We first show that the product converges. Since $a_{k} \to 0$, there is a
largest number $A$ among the numbers $|a_{k}|$. Comparing power series, we
have
\[
  |\cos(w) - 1| \leq \cosh(|w|) - 1 \leq \tfrac{1}{2}|w|^{2}\cosh(|w|)
\]
for every complex number $w$. So for $R > 0$ and $|z| \leq R$,
\[
  |\cos(a_{k}z) - 1| \leq \tfrac{1}{2}a_{k}^{2}R^{2}\cosh(AR),
\]
and the series $\sum_{k}|\cos(a_{k}z) - 1|$ converges uniformly on compact
sets. Hence the product converges uniformly on compact
sets~\cite[Thm.~15.4, p.~299]{Rudin1987}. Thus $\psi_{n} \to \phi$
uniformly on compact sets, and $\phi$ is an entire function with
$\phi(0) = 1$. A uniform limit on compact sets of functions in $\LP$ that
is not identically zero belongs to $\LP$ (\S\ref{subsec:representations}).
So $\phi \in \LP$.

Next we prove that
\begin{equation} \label{eqn:cosinelower}
  \mu_{\phi}^{2} \geq \beta^{2} + \sum_{k = 1}^{\infty}a_{k}^{2}.
\end{equation}
By Proposition~\ref{prop:cosineoperators} with $a = |a_{k}|$ and
$\theta = 0$ and by Corollary~\ref{cor:mu}, we have
$\mu_{\cos(a_{k}z)} \geq |a_{k}|$ for every $k$ with $a_{k} \neq 0$. For
$a_{k} = 0$ the inequality holds because $\mu_{1} \geq 0$. By
Corollary~\ref{cor:gaussian}, $\mu_{\psi_{0}} = \beta$. Applying
Lemma~\ref{lem:productmu} $n$ times, we obtain
\[
  \mu_{\psi_{n}}^{2} \geq \beta^{2} + \sum_{k = 1}^{n}a_{k}^{2}
\]
for every $n \geq 0$. Let $m \geq 0$, and let $\delta \geq 0$ be the
number with $\delta^{2} = \beta^{2} + \sum_{k = 1}^{m}a_{k}^{2}$. Then
$\delta \leq \mu_{\psi_{n}}$ for every $n \geq m$, and
Lemma~\ref{lem:semicontinuous} gives $\delta \leq \mu_{\phi}$. Letting
$m \to \infty$, we obtain \eqref{eqn:cosinelower}.

For the upper bound, we have $\mu_{\phi} \leq \kappa_{\phi}$ by
Corollary~\ref{cor:mubounds}, and $\kappa_{\phi} \leq \kappa_{\phi}(0)$
because $\phi(0) \neq 0$. By \eqref{eqn:kappadef},
\eqref{eqn:productkappa}, and Lemma~\ref{lem:cosine}, we have
$\kappa_{\psi_{n}}(0)^{2} = \beta^{2} + \sum_{k = 1}^{n}a_{k}^{2}$. The
derivatives of $\psi_{n}$ at $0$ converge to those of
$\phi$~\cite[Thm.~1, p.~176]{Ahlfors1979}, so the quotient in
\eqref{eqn:kappadef} gives
\[
  \kappa_{\phi}(0)^{2} = \lim_{n \to \infty}\kappa_{\psi_{n}}(0)^{2}
  = \beta^{2} + \sum_{k = 1}^{\infty}a_{k}^{2}.
\]
Thus
\[
  \beta^{2} + \sum_{k = 1}^{\infty}a_{k}^{2}
  \leq \mu_{\phi}^{2} \leq \kappa_{\phi}^{2} \leq \kappa_{\phi}(0)^{2}
  = \beta^{2} + \sum_{k = 1}^{\infty}a_{k}^{2},
\]
and equality holds throughout. The formula for $\rho_{\phi,\min}(r)$
follows from $\mu_{\phi} = \kappa_{\phi}$ by the equivalence proved after
Question~\ref{que:equality}. This proves the corollary.
\end{proof}

A finite product is the case in which $a_{k} = 0$ for all sufficiently
large $k$. So Corollary~\ref{cor:cosines} gives
$\mu_{\phi} = \kappa_{\phi}$ for $\cos(az)$, for the Gaussian function,
for the powers $\cos(\pi z/L)^{N}$ of \S\ref{subsec:boundedgaps}, and for
every product $\cos(az)\cos(bz)$ with $a$ and $b$ real. In the corollary
the functions $\kappa_{\cos(a_{k}z)}(x)$ with $a_{k} \neq 0$ all attain
their smallest value at the same point $x = 0$. The function
$\cos(z) + \cos(\theta)$ of Example~\ref{ex:cosplusconstant} is a constant
multiple of a product of two cosines that are translated in opposite
directions. The corollary does not apply to it, and
$\mu_{\phi} < \kappa_{\phi}$ for this function.

Now let $a > 0$, and let $a_{k} = a/2^{k}$ for $k \geq 1$. The identity
$\sin(2w) = 2\sin(w)\cos(w)$ gives
\[
  \sin(az) = 2^{n}\sin(az/2^{n})\prod_{k = 1}^{n}\cos(az/2^{k})
\]
for every $n \geq 1$, and $2^{n}\sin(az/2^{n}) \to az$ as $n \to \infty$.
So for $\beta = 0$ the function of Corollary~\ref{cor:cosines} is
$\sin(az)/(az)$, and $\sum_{k = 1}^{\infty}a_{k}^{2} = a^{2}/3$.
Multiplication by the constant $a$ does not change the numbers
$\rho_{\phi,\min}(r)$, $\mu_{\phi}$, and $\kappa_{\phi}$
(Lemmas~\ref{lem:symmetries} and~\ref{lem:scaling}). Hence the function
$\phi(z) = \sin(az)/z$ satisfies
\[
  \mu_{\phi}^{2} = \kappa_{\phi}^{2} = \frac{a^{2}}{3}
  \qquad \text{and} \qquad
  \rho_{\phi,\min}(r) = \sqrt{(r^{2} - a^{2}/3)_{+}}
  \quad \text{for every } r > 0.
\]
The upper bound for $\rho_{\phi,\min}(r)$ is the strip bound of
Br\"and\'en and Chasse~\cite[Prop.~3.19, p.~201]{BrandenChasse2017}, who
obtain it from the same product and describe it as sharp. The lower bound
\eqref{eqn:quadraticlowerbound} shows that it is exact for every $r$.

For $\phi(z) = \sin(az)/z$ the two general lower bounds for $\mu_{\phi}$
that are compared in Remark~\ref{rem:dmax} are both strict.
Corollary~\ref{cor:mubounds} gives $\mu_{\phi}^{2} \geq a^{2}/9$. The
function $h(z) = \sin(az/2)/z$ belongs to $\LP$, hence to $\mathcal{H}$,
and
\[
  \frac{\sin(az)}{z} = h(z)e^{iaz/2} + h^{*}(z)e^{-iaz/2},
\]
so Corollary~\ref{cor:bcbounds} gives $\mu_{\phi}^{2} \geq a^{2}/4$.
Lemma~\ref{lem:gapbound} excludes an exponent larger than $a/2$ in such a
representation, because the open interval $(-\pi/a, \pi/a)$ contains no
zero of $\phi$. The exact value is $\mu_{\phi}^{2} = a^{2}/3$.

\section*{Use of artificial intelligence}

In preparing this paper the author used ChatGPT (OpenAI) and Claude
(Anthropic) to revise parts of the text, to eliminate typographical errors,
to review the mathematical arguments, and to check the
citations against the sources. The author checked and edited everything
that these tools produced, verified every statement and every proof, and
is responsible for the whole content of the paper.


\begin{thebibliography}{99}

  \bibitem{Ahlfors1979} Lars V. Ahlfors, \emph{Complex analysis}, third
  ed., McGraw-Hill, New York, 1979.

  \bibitem{AmbrusBallErdelyi2013} Gergely Ambrus, Keith M. Ball, and
  Tam\'as Erd\'elyi, \emph{Chebyshev constants for the unit circle}, Bull.
  Lond. Math. Soc. \textbf{45} (2013), 236--248.

  \bibitem{Benz1934} Eduard Benz, \emph{\"Uber lineare, verschiebungstreue
  Funktionaloperationen und die Nullstellen ganzer Funktionen}, Comment.
  Math. Helv. \textbf{7} (1934), 243--289.

  \bibitem{BleeckerCsordas2001} David Bleecker and George Csordas,
  \emph{Hermite expansions and the distribution of zeros of entire
  functions}, Acta Sci. Math. (Szeged) \textbf{67} (2001), 177--196.

  \bibitem{BorceaBranden2009} Julius Borcea and Petter Br\"and\'en,
  \emph{P\'olya--Schur master theorems for circular domains and their
  boundaries}, Ann. of Math. (2) \textbf{170} (2009), 465--492.

  \bibitem{BBCV2007} Julius Borcea, Petter Br\"{a}nd\'{e}n, George
  Csordas, and Victor Vinnikov (organizers), \emph{P\'{o}lya-Schur-Lax
  problems: hyperbolicity and stability preservers}, workshop summary,
  18~pp., American Institute of Mathematics, May~28--June~1, 2007,
  \url{https://aimath.org/workshops/polyaschurlax/}.

  \bibitem{BrandenChasse2017} Petter Br\"and\'en and Matthew Chasse,
  \emph{Classification theorems for operators preserving zeros in a
  strip}, J. Anal. Math. \textbf{132} (2017), 177--215.

  \bibitem{Cardon2015} David A. Cardon, \emph{Complex zero strip
  decreasing operators}, J. Math. Anal. Appl. \textbf{426} (2015),
  406--422.

  \bibitem{Cardon2026a} David A. Cardon, \emph{Complex zero strip
  decreasing operators},
  \href{https://arxiv.org/abs/1401.0237v3}{arXiv:1401.0237v3}, 2026.

  \bibitem{Cardon2026b} David A. Cardon, \emph{Positive defect for entire
  functions with a prescribed Laguerre-P\'olya real part},
  \href{https://arxiv.org/abs/2612.00388v1}{arXiv:2612.00388v1}, 2026.

  \bibitem{CardonForgacs2018} David A. Cardon, Tam\'as Forg\'acs, Andrzej
  Piotrowski, Evan Sorensen, and Jason C. White, \emph{On zero-sector
  reducing operators}, J. Math. Anal. Appl. \textbf{468} (2018), 480--490.

  \bibitem{CravenCsordas1989} Thomas Craven and George Csordas,
  \emph{Jensen polynomials and the Tur\'an and Laguerre inequalities},
  Pacific J. Math. \textbf{136} (1989), no.~2, 241--260.

  \bibitem{CravenCsordas1994} Thomas Craven and George Csordas,
  \emph{Differential operators of infinite order and the distribution of
  zeros of entire functions}, J. Math. Anal. Appl. \textbf{186} (1994),
  799--820.

  \bibitem{CravenCsordas2004} Thomas Craven and George Csordas,
  \href{https://doi.org/10.1007/1-4020-7951-6_6}{\emph{Composition
  theorems, multiplier sequences and complex zero decreasing sequences}},
  in \emph{Value distribution theory and related topics} (G. Barsegian, I.
  Laine, and C.~C. Yang, eds.), Adv. Complex Anal. Appl., vol.~3, Kluwer
  Acad. Publ., Boston, MA, 2004, pp.~131--166.

  \bibitem{CsordasSmithVarga1992} George Csordas, Wayne Smith, and Richard
  S. Varga, \emph{Level sets of real entire functions and the Laguerre
  inequalities}, Analysis \textbf{12} (1992), 377--402.

  \bibitem{CsordasVarga1990} George Csordas and Richard S. Varga,
  \emph{Necessary and sufficient conditions and the Riemann hypothesis},
  Adv. Appl. Math. \textbf{11} (1990), 328--357.

  \bibitem{deBruijn1950} Nicolaas Govert de Bruijn, \emph{The roots of
  trigonometric integrals}, Duke Math. J. \textbf{17} (1950), 197--226.

  \bibitem{Korevaar1951} Jacob Korevaar, \emph{The zeros of approximating
  polynomials and the canonical representation of an entire function},
  Duke Math. J. \textbf{18} (1951), 573--592.

  \bibitem{Levin1980} Boris Ja. Levin, \emph{Distribution of zeros of
  entire functions}, revised ed., Translations of Mathematical Monographs,
  vol.~5, American Mathematical Society, Providence, RI, 1980.

  \bibitem{Newman1976} Charles M. Newman, \emph{Fourier transforms with
  only real zeros}, Proc. Amer. Math. Soc. \textbf{61} (1976), 245--251.

  \bibitem{DLMF} \emph{NIST Digital Library of Mathematical Functions},
  \url{https://dlmf.nist.gov/}, Release 1.2.8 of 2026-09-15, Frank W. J.
  Olver, Adri B. Olde Daalhuis, Daniel W. Lozier, Barry I. Schneider,
  Ronald F. Boisvert, Charles W. Clark, Bruce R. Miller, Bonita V.
  Saunders, Howard S. Cohl, and Marjorie A. McClain, eds.

  \bibitem{PlattTrudgian2021} Dave Platt and Tim Trudgian, \emph{The
  Riemann hypothesis is true up to $3 \cdot 10^{12}$}, Bull. Lond. Math.
  Soc. \textbf{53} (2021), 792--797.

  \bibitem{Polya1926} George P\'olya, \emph{Bemerkung \"uber die
  Integraldarstellung der Riemannschen $\xi$-Funktion}, Acta Math.
  \textbf{48} (1926), 305--317.

  \bibitem{Polya1926b} George P\'olya, \emph{Sur les op\'erations
  fonctionnelles lin\'eaires \'echangeables avec la d\'erivation et sur
  les z\'eros des polynomes}, C. R. Acad. Sci. Paris \textbf{183} (1926),
  413--414.

  \bibitem{Rudin1987} Walter Rudin, \emph{Real and complex analysis},
  third ed., McGraw-Hill, New York, 1987.

\end{thebibliography}
\end{document}